\documentclass[11pt,a4paper]{article}

\usepackage[utf8]{inputenc}
\usepackage[T1]{fontenc}
\usepackage{amsmath,amssymb,amsthm}
\usepackage{hyperref}
\usepackage{tikz}   
\usepackage{geometry}
\usepackage{mathtools}
\usepackage{authblk}
\usepackage{caption}

\DeclareMathOperator{\ad}{ad}

\usetikzlibrary{arrows.meta, positioning}

\newtheorem{theorem}{Theorem}[section]
\newtheorem{lemma}[theorem]{Lemma}
\newtheorem{proposition}[theorem]{Proposition}
\newtheorem{corollary}[theorem]{Corollary}
\theoremstyle{definition}
\newtheorem{definition}[theorem]{Definition}
\theoremstyle{remark}
\newtheorem{remark}[theorem]{Remark}
\newtheorem{example}[theorem]{Example}
\newtheorem{assumption}[theorem]{Assumption}
\newtheorem*{mainthm}{Theorem A}
\newtheorem*{mainthmB}{Theorem B}
\newtheorem*{mainthmC}{Corollary C}

\newcommand{\F}{\mathbb{F}}
\DeclareMathOperator{\Aut}{Aut}

\title{The lattice of ideals of 3-generated primitive
	axial algebras of Jordan type $\frac{1}{2}$}

\author[1,*]{Karwan Radha Abdalla}
\author[2]{Sanhan M. S. Khasraw}
\author[3]{Sergey Shpectorov}

\affil[1]{Department of Mathematics, College of Science,
	University of Sulaimani, Sulaimani, Kurdistan Region, Iraq\\
	\texttt{karwan.abdalla@univsul.edu.iq}}

\affil[2]{Department of Mathematics, College of Education,
	Salahaddin University-Erbil, Erbil, Kurdistan Region, Iraq\\
	\texttt{sanhan.khasraw@su.edu.krd}}

\affil[3]{School of Mathematics, University of Birmingham,
	Birmingham B15 2TT, United Kingdom\\
	\texttt{s.shpectorov@bham.ac.uk}}

\affil[*]{Corresponding author}

\date{}

\begin{document}
	
	\maketitle
	\begin{abstract}
		Every primitive axial algebra of Jordan type $\frac12$
		generated by three axes is a quotient of a $9$-dimensional
		universal algebra $A(\alpha,\beta,\gamma,\psi)$ by an ideal
		contained in its radical. We determine the complete lattice
		of ideals of $A(\alpha,\beta,\gamma,\psi)$ for all parameter
		values over every field of characteristic different from $2$,
		and hence all $3$-generated algebras of this type with given
		values of the Frobenius form on the generators.
		
		When the generating triple contains a toric line $B$,
		our main tool is the Peirce module $W=B^\perp$.
		The identity of $B$ induces a decomposition
		$W=D_0\oplus D_1\oplus U$, which allows us to classify
		its $B$-submodules and determine which are ideals.
		The ideal lattice depends on the vanishing of
		$\Theta=\alpha+\beta+\gamma-2\psi-1$ and
		$\Sigma=\alpha\beta\gamma-\psi^2$, on whether
		$\beta=\gamma=\psi=0$, and on whether $\psi^2-\alpha\beta\gamma$
		is a square in the ground field when $\Theta=0\ne\Sigma$.
		
		Of the seven non-simple algebras whose generating triple is
		not toric, four acquire a toric triple after a Miyamoto
		involution, and the remaining three contain no toric line.
		Their lattices contain families of ideals parametrized
		by projective lines and planes, as well as ideals of
		dimension $7$ and ideals incomparable with the radical.
		Explicit computations are confirmed symbolically in GAP.
	\end{abstract}

	\medskip
	
	\section{Introduction}\label{sec:intro}
	
	Axial algebras were introduced by Hall, Rehren and Shpectorov
	\cite{hall2015universal,hall2015primitive} as a broad generalization of
	the Majorana algebras of Ivanov \cite{ivanov2009monster}, whose
	motivating example is the Griess algebra of the Monster sporadic group.
	An axial algebra is a commutative, in general nonassociative, algebra
	generated by idempotents, called axes, whose adjoint operators are
	semisimple and whose eigenvectors multiply according to a prescribed
	fusion law. For a survey of the theory we refer to
	\cite{mcinroy2025survey}.
	
	The simplest nonassociative fusion laws are those of Jordan type
	\(\eta\), in which every axis has eigenvalues \(1\), \(0\) and \(\eta\).
	For \(\eta=\tfrac12\), this is the Peirce decomposition of an
	idempotent in a Jordan algebra, so Jordan algebras generated by
	idempotents are examples \cite{jacobson1968}. For \(\eta\neq\frac12\),
	every primitive axial algebra of Jordan type \(\eta\) is a quotient of a
	Matsuo algebra \cite{matsuo2003,hall2015primitive,hall2018miyamoto}; the
	case \(\eta=\frac12\) is considerably richer.
	
	Two-generated primitive axial algebras of Jordan type are classified in
	\cite{hall2015primitive}; compare the analogous results for Majorana
	algebras \cite{ivanov2010s4}. For three generators, Gorshkov and
	Staroletov \cite{gorshkov2020primitive} showed that every primitive
	axial algebra of Jordan type \(\frac12\) generated by three axes
	\(a,b,c\) is a quotient of a \(9\)-dimensional universal algebra
	\(A=A(\alpha,\beta,\gamma,\psi)\), where
	\[
	\alpha=(a,b),\qquad \beta=(b,c),\qquad \gamma=(a,c),\qquad
	\psi=(a,bc)
	\]
	are values of the Frobenius form. They proved that \(A\) is a Jordan
	algebra, and that it is simple if and only if
	\[
	\Theta:=\alpha+\beta+\gamma-2\psi-1\neq0
	\qquad\text{and}\qquad
	\Sigma:=\alpha\beta\gamma-\psi^2\neq0 .
	\]
	Bildanov and Gorshkov \cite{bildanov2025three} then determined, over a
	quadratically closed field and for all parameter values, the radical of
	\(A\) and the semisimple quotient by it. The radical of a primitive
	axial algebra, the largest ideal containing no generating axis, was
	introduced in \cite{khasraw2020structure} and is studied further in
	\cite{mamontov2026radicals}. Related structural work on these algebras
	concerns their solid lines, that is, \(2\)-generated subalgebras all of
	whose primitive idempotents are axes
	\cite{gorshkov2024solid,desmet2024solidlines}.
	
\subsection{Main results}
	
	Bildanov and Gorshkov determine the two ends of the lattice of ideals of
	\(A\): the radical \(A^\perp\) and the semisimple quotient \(A/A^\perp\),
	over a quadratically closed field of characteristic different from \(2\)
	and \(3\) \cite[Table~1 and Theorem~2.1]{bildanov2025three}. In this paper
	we determine everything in between: the \emph{complete lattice of ideals}
	of \(A\), for all values of the parameters, over an arbitrary field of
	characteristic different from \(2\), including characteristic \(3\). This
	is the natural object, because the ideals of \(A\) inside \(A^\perp\) are
	exactly the kernels of the maps from \(A\) onto \(3\)-generated algebras
	with the same parameters (Corollary~C below). The lattice contains ideals
	strictly inside \(A^\perp\), and for some parameter values infinite
	families of them, indexed by \(\mathbb P^1(\mathbb F)\) and, for
	\((1,1,1,1)\), by \(\mathbb P^2(\mathbb F)\); no description of the radical
	alone can see these. The methods depend on whether the generating triple is \emph{toric},
	that is, whether two of its axes, say \(a\) and \(b\), span a
	\emph{toric line}: \((a,b)\notin\{0,1\}\). Equivalently, \(B=\langle\!\langle a,b\rangle\!\rangle\)
	is a \(3\)-dimensional simple subalgebra (Section~\ref{subsec:hypothesis}).
	
	\emph{Algebras with a toric line.} Our main tool is the orthogonal
	complement \(W=B^\perp\), a \(6\)-dimensional \(B\)-module that we call the
	\emph{Peirce module}. The identity element \(1_B\) of \(B\) splits it as
	\[
	W=D_0\oplus D_1\oplus U,
	\]
	according to the eigenvalues \(0\), \(1\) and \(\frac12\) of \(1_B\),
	and the \(B\)-submodules of \(W\) are the sums of \(D_0\), \(D_1\) and a
	submodule of \(U\), the latter being \(0\), \(U\), or a member of a
	family \(M_{[x:y]}\) indexed by the projective line
	(Theorem~\ref{thm:complete-B-submodule-classification}). A subspace of
	\(A\) is an ideal as soon as it is stable under the generating axes
	(Proposition~\ref{lem:ideal-criterion}; this holds in every primitive axial algebra of Jordan type \(\frac12\)), so it remains to determine which of
	these submodules are stable under multiplication by \(c\). Together
	with the single ideal not contained in \(W\), this yields a list of all
	ideals by type (Theorem~\ref{thm:complete-ideal-classification}).
	Theorem~\ref{thm:main} then describes, for each algebra \(A\), its
	complete lattice of ideals. In summary:
	\begin{itemize}
		\item If \(\Theta\Sigma\neq0\), then \(A\) is simple
		\cite{gorshkov2020primitive}.
		\item If \(\Sigma=0\neq\Theta\) and \((\beta,\gamma,\psi)\neq0\), then
		\(A\) has a unique nonzero proper ideal, of dimension \(3\).
		\item If \(\beta=\gamma=\psi=0\), then, besides the radical of
		dimension \(5\) and a \(1\)-dimensional ideal, \(A\) has a family of
		\(3\)-dimensional ideals indexed by \(\mathbb P^1(\mathbb F)\), and two
		ideals, of dimensions \(6\) and \(8\), that properly contain the
		radical.
		\item If \(\Theta=0\neq\Sigma\), then \(A\) has ideals of dimensions
		\(1\) and \(5\), and either two or no ideals of dimension \(3\),
		according to whether \(\psi^2-\alpha\beta\gamma\) is a square in
		\(\mathbb F\).
		\item If \(\Theta=\Sigma=0\), then \(A\) has exactly seven nonzero proper
		ideals, of dimensions \(1,2,3,3,4,5,6\).
	\end{itemize}
	In all these cases, each ideal is either contained in the radical or
	contains it, and the nonzero proper ideals have dimensions in
	\(\{1,2,3,4,5,6,8\}\).
	
	The conditions also have an intrinsic meaning in terms of the
	\(B\)-component \(c_B\) of \(c\): \(\Theta=0\) if and only if
	\((1_B,c)=1\), and \(\Theta=\Sigma=0\) if and only if \(c_B\) is a
	primitive idempotent of \(B\) (Lemma~\ref{lem:intrinsic}). Moreover, and perhaps most strikingly, the lattice depends on the
	arithmetic of the ground field: by Example~\ref{ex:square-class}, there
	is an algebra over \(\mathbb Q\) with exactly two nonzero proper ideals,
	which acquires two further ideals over \(\mathbb Q(\sqrt{953})\). This
	phenomenon is invisible over a quadratically closed field, and so is
	not detected by the description of the radical in
	\cite{bildanov2025three}. The invariant that controls it, the square
	class of \(\psi^2-\alpha\beta\gamma\), is the same one that determines
	the isomorphism type of the simple algebras \(A\)
	\cite[Theorem~2]{gorshkov2020primitive} (Remark~\ref{rem:square-class}). Our results agree with those of
	\cite{bildanov2025three} on the radical in every case with a toric line
	(Section~\ref{subsec:comparison}).
	
	\emph{Algebras without a toric line.} If \(\alpha,\beta,\gamma\in\{0,1\}\),
	then up to permutation exactly seven of the algebras are not simple
	(Proposition~\ref{prop:seven}). For four of them, a Miyamoto involution
	produces another generating triple that is toric, so the
	results above apply (Corollary~\ref{cor:hidden}). The remaining
	algebras, \((0,0,0,0)\), \((0,0,1,0)\) and \((1,1,1,1)\), together with
	\((0,1,1,0)\) and \((1,1,1,-1)\) in characteristic \(3\), are treated
	directly in Section~\ref{sec:no-toric} (Theorems~\ref{thm:0000},
	\ref{thm:0010}, \ref{thm:1111} and~\ref{thm:irreducible}). The tools are
	elementary: an ideal containing no generating axis lies in the radical,
	an ideal containing an axis \(x\) contains every axis \(y\) with
	\((x,y)\neq0\), and minimal ideals can be found through filtrations on
	whose factors the axes act by scalars. For \((0,0,0,0)\), \((0,0,1,0)\)
	and \((1,1,1,1)\), the radical has dimension \(6\), \(7\) and \(8\), and
	the lattices contain families of ideals parametrized by
	\(\mathbb P^1(\mathbb F)\) and, for \((1,1,1,1)\), by
	\(\mathbb P^2(\mathbb F)\); over a field with \(q\) elements they have
	\(3q+25\), \(7q+22\) and \(2q^2+6q+12\) ideals. In contrast with the toric
	case, all three have ideals of dimension \(7\), the first two have ideals
	that neither contain the radical nor are contained in it, and the
	description is the same over every field of characteristic different
	from \(2\).
	
	Together, these results determine the lattice of ideals of
	\(A(\alpha,\beta,\gamma,\psi)\) for all parameter values:
	
	\begin{mainthm}
		Let \(\mathbb F\) be a field of characteristic different from \(2\), and
		let \(A=A(\alpha,\beta,\gamma,\psi)\).
		\begin{enumerate}
			\item[\textup{(i)}] If one of \(\alpha,\beta,\gamma\) lies outside
			\(\{0,1\}\), the lattice of ideals of \(A\) is given by
			Theorem~\ref{thm:main} and Proposition~\ref{rem:descent}.
			\item[\textup{(ii)}] If \(\alpha,\beta,\gamma\in\{0,1\}\) and \(A\) is not
			simple, then, up to permutation, \((\alpha,\beta,\gamma,\psi)\) is one of
			seven quadruples (Proposition~\ref{prop:seven}). Four of them,
			\((0,0,0,-\frac12)\), \((0,1,1,\frac12)\), \((0,1,1,0)\) and
			\((1,1,1,-1)\), have another generating triple that is toric, and
			their lattices are given by Corollary~\ref{cor:hidden} and
			Theorem~\ref{thm:irreducible}. The remaining three, \((0,0,0,0)\),
			\((0,0,1,0)\) and \((1,1,1,1)\), are treated in
			Theorems~\ref{thm:0000}, \ref{thm:0010} and~\ref{thm:1111}.
		\end{enumerate}
	\end{mainthm}
	
	The dividing line between the two methods is intrinsic: it is determined
	by the semisimple quotient alone.
	
	\begin{mainthmB}
		Let \(A=A(\alpha,\beta,\gamma,\psi)\) over a field of characteristic
		different from \(2\). Then \(A\) contains a toric line if and only if
		\(A/A^\perp\) is not isomorphic to \(\mathbb F^n\) for any \(n\). If
		moreover \(A\) is not simple, it has a toric generating triple (Corollary~\ref{cor:characterisation}).
	\end{mainthmB}
	
	\noindent
	In particular, \(A(0,0,0,0)\), \(A(0,0,1,0)\) and \(A(1,1,1,1)\) contain no
	toric line at all (Proposition~\ref{prop:no-toric}): there is no
	\(3\)-dimensional simple subalgebra to split off, so a different approach is
	needed for them, and not merely convenient.
	
	Finally, the universal property of \(A\) turns the lattice of ideals into
	a classification of algebras.
	
	\begin{mainthmC}
		The ideals of \(A=A(\alpha,\beta,\gamma,\psi)\) contained in \(A^\perp\)
		correspond bijectively to the \(3\)-generated primitive axial algebras of
		Jordan type \(\frac12\) with parameters \((\alpha,\beta,\gamma,\psi)\),
		taken together with their generating triple
		(Corollary~\ref{cor:algebras}). Over \(\mathbb F_q\), their number ranges
		from \(1\) for simple \(A\) to \(2q^2+6q+11\) for \((1,1,1,1)\)
		(Remark~\ref{rem:algebras}).
	\end{mainthmC}
	
	\noindent
	We also determine the blocks of \(A\), that is, the ideals generated by
	single axes \cite{mamontov2026radicals}: they correspond to the simple
	summands of \(A/A^\perp\), and a block fails to contain \(A^\perp\) only for the three blocks of
	\((0,0,0,0)\) and for the block \(I_b\) of \((0,0,1,0)\) (Proposition~\ref{prop:blocks}). In
	particular, the domination relation between blocks is symmetric for all
	these algebras, which answers \cite[Question~9.3]{mamontov2026radicals}
	for this class. A summary of all cases is given in
	Theorem~\ref{thm:summary}.

	\subsection{Computer calculations}
	
	Many of our arguments are structural and involve no computation. This
	applies in particular to Proposition~\ref{lem:ideal-criterion}, the
	classification of the \(B\)-submodules of the Peirce module
	(Theorem~\ref{thm:complete-B-submodule-classification}),
	Proposition~\ref{prop:ideals-outside-W}, the Miyamoto reduction of
	Lemma~\ref{lem:change-triple}, the general tools of
	Section~\ref{subsec:tools}, Lemma~\ref{lem:Fn},
	Corollary~\ref{cor:characterisation} and Lemma~\ref{lem:blocks-summands}.
	Other steps are explicit linear algebra in the \(9\)-dimensional algebra
	\(A(\alpha,\beta,\gamma,\psi)\): substitutions into its multiplication
	table, comparisons of coordinates, and ranks of explicit matrices. These
	were carried out by hand and confirmed symbolically in GAP~\cite{gap},
	with the parameters treated as indeterminates, or over the prime field
	where a positive characteristic is concerned. Each such step is marked
	by a footnote pointing to the relevant file at
	\url{https://github.com/karwanabdalla-math/3-generated-axial-algebras-ideals}.
	The code checks the displayed identities; it does not verify the proofs.
	All computations rest on the multiplication table and the Gram matrix of
	\cite{gorshkov2020primitive}; our transcription of both agrees entry by
	entry with the independent construction of Bildanov and Gorshkov (see the
	footnote to Table~\ref{tab:axes}). Finally, the numbers of ideals over
	small finite fields stated in Section~\ref{sec:no-toric} were confirmed
	by a direct enumeration with the MeatAxe; this enumeration is not used in
	any proof.
	
	\subsection{Organization}
	
	Section~\ref{sec:preliminaries} collects the background on axial
	algebras, Frobenius forms and radicals, describes the universal algebra,
	and introduces the standing hypothesis and the toric description of
	\(B\). Section~\ref{sec:module} determines the \(B\)-module structure of
	the Peirce module, classifies its submodules, and determines all ideals
	of \(A\) when the generating triple is toric.
	Section~\ref{sec:main-theorem} gives an intrinsic form of the
	conditions, proves the main theorem for this case, and compares it with
	the literature.Section~\ref{sec:hidden} shows that for four algebras whose
	generating triple is not toric, another generating triple is toric. Section~\ref{sec:no-toric} treats the remaining algebras,
	which contain no toric line at all, and Section~\ref{sec:summary}
	summarizes the results and poses some questions.

	\section{Preliminaries and setup}\label{sec:preliminaries}
	
	\subsection{Axial algebras and Frobenius forms}\label{subsec:axial-frobenius}
	
	Throughout, \(\mathbb F\) is a field of characteristic different from \(2\),
	and all algebras are commutative, not necessarily associative,
	\(\mathbb F\)-algebras.
	
	\begin{definition}
		Let \(A\) be an algebra and \(a\in A\). The \emph{adjoint operator}
		associated with \(a\) is \(\ad_a:A\to A\), \(x\mapsto ax\).
		For \(\lambda\in\mathbb F\), write
		\(A_\lambda(a)=\{x\in A\mid ax=\lambda x\}\).
	\end{definition}
	
	\begin{definition}
		Let \(\Lambda\subseteq\mathbb F\). A \emph{fusion law} on \(\Lambda\)
		is a map \(\star:\Lambda\times\Lambda\to 2^\Lambda\).
	\end{definition}
	
	\begin{definition}
		Let \(A\) be an algebra equipped with a fusion law
		\((\Lambda,\star)\). A nonzero idempotent \(a\in A\) is called an
		\emph{axis} if \(\ad_a\) is semisimple, its spectrum is contained in
		\(\Lambda\), and
		\[
		A_\lambda(a)A_\mu(a)\subseteq
		\bigoplus_{\nu\in\lambda\star\mu}A_\nu(a)
		\qquad(\lambda,\mu\in\Lambda).
		\]
	\end{definition}
	
	\begin{definition}
		An algebra \(A\) is an \emph{axial algebra} for the fusion law
		\((\Lambda,\star)\) if it is generated by a set \(X\) of axes for
		that fusion law.
	\end{definition}
	
	\begin{definition}
		An axis \(a\) is \emph{primitive} if \(A_1(a)=\mathbb Fa\).
		An axial algebra generated by primitive axes is called a
		\emph{primitive axial algebra}.
	\end{definition}
	
	\begin{definition}
		The \emph{Jordan fusion law} \(\mathcal J(\tfrac12)\) is the fusion law
		on \(\Lambda=\{1,0,\tfrac12\}\) given by
		\[
		\begin{array}{c|ccc}
			\star & 1 & 0 & \tfrac12 \\ \hline
			1 & 1 & \emptyset & \tfrac12 \\
			0 & \emptyset & 0 & \tfrac12 \\
			\tfrac12 & \tfrac12 & \tfrac12 & 1,0
		\end{array}.
		\]
		An axis for \(\mathcal J(\tfrac12)\) is called an axis of
		\emph{Jordan type \(\tfrac12\)}, and an axial algebra generated by
		such axes is called an \emph{axial algebra of Jordan type \(\tfrac12\)}.
	\end{definition}
	
	Thus every axis \(a\) of Jordan type \(\tfrac12\) gives the Peirce
	decomposition
	\[
	A=A_1(a)\oplus A_0(a)\oplus A_{\frac12}(a).
	\]
	
	The Jordan fusion law is \(\mathbb Z/2\mathbb Z\)-graded, with
	\(\{1,0\}\) as the even part and \(\{\tfrac12\}\) as the odd part.
	Consequently, for every axis \(x\) of Jordan type \(\tfrac12\), the
	linear map \(\tau_x\colon A\to A\) acting as the identity on
	\(A_1(x)\oplus A_0(x)\) and as \(-1\) on \(A_{\frac12}(x)\) is an
	automorphism of \(A\) \cite[Proposition~2.1 and Section~2.2]{hall2015primitive}.
	It is called the \emph{Miyamoto involution} of \(x\). For a set \(X\)
	of axes, the \emph{closure} \([X]\) is the smallest set of axes
	containing \(X\) and invariant under \(\tau_y\) for every \(y\in[X]\);
	see \cite[Section~1]{hall2015primitive}.
	
	Throughout the paper, \(A\) denotes a primitive axial algebra of
	Jordan type \(\tfrac12\) with generating set of axes \(X\).
	
	\begin{definition}
		A fusion law \((\Lambda,\star)\) is called \emph{Seress} if
		\(0,1\in\Lambda\) and
		\[
		0\star\lambda,\;1\star\lambda\subseteq\{\lambda\}
		\qquad(\lambda\in\Lambda).
		\]
	\end{definition}
	
	By its table, the Jordan fusion law \(\mathcal J(\tfrac12)\) is Seress.
	
	\begin{lemma}[Seress Lemma]\label{lem:seress}
		Let \(A\) be an axial algebra and let \(a\in A\) be an axis for a
		Seress fusion law. Then \(a\) associates with
		\(A_1(a)\oplus A_0(a)\); that is,
		\[
		a(vw)=(av)w
		\]
		for all \(v\in A\) and \(w\in A_1(a)\oplus A_0(a)\).
	\end{lemma}
	
	\begin{proof}
		See \cite[Proposition~3.9]{hall2015universal}.
	\end{proof}
	
	\begin{definition}\label{def:frobenius-form}
		A bilinear form \((\cdot,\cdot):A\times A\to\mathbb F\) is called a
		\emph{Frobenius form} if
		\[
		(xy,z)=(x,yz)
		\qquad (x,y,z\in A).
		\]
		It is \emph{normalized} if \((a,a)=1\) for every \(a\in X\).
	\end{definition}
	
	\begin{proposition}\label{prop:frobenius-basic}
		The algebra \(A\) admits a unique normalized Frobenius form
		\((\cdot,\cdot)\). This form is symmetric, invariant under
		\(\operatorname{Aut}(A)\), and satisfies
		\[
		(a,x)=\varphi_a(x)\qquad(a\in X,\ x\in A),
		\]
		where \(\varphi_a(x)a\) is the projection of \(x\) onto \(A_1(a)\).
		Moreover, every multiplication operator \(\ad_x\), \(x\in A\), is
		self-adjoint. Consequently, for every axis \(a\), eigenspaces of
		\(\ad_a\) corresponding to distinct eigenvalues are orthogonal.
	\end{proposition}
	
	\begin{proof}
		The first two sentences are
		\cite[Theorem~4.1 and Lemma~4.3]{hall2018frobenius}. For
		\(x,y,z\in A\), commutativity and the Frobenius property give
		\[
		(\ad_x y,z)=(xy,z)=(yx,z)=(y,xz)=(y,\ad_x z),
		\]
		so \(\ad_x\) is self-adjoint. If \(u\in A_\lambda(a)\) and
		\(v\in A_\mu(a)\) with \(\lambda\neq\mu\), then
		\(\lambda(u,v)=(au,v)=(u,av)=\mu(u,v)\), so \((u,v)=0\).
	\end{proof}
	
	\begin{definition}\label{def:frobenius-radical}
		The \emph{Frobenius radical} of \(A\) is
		\[
		A^\perp:=\{x\in A\mid (x,A)=0\}.
		\]
	\end{definition}
	
	\begin{lemma}\label{lem:frobenius-radical-ideal}
		The Frobenius radical \(A^\perp\) is an ideal of \(A\).
	\end{lemma}
	
	\begin{proof}
		If \(x\in A^\perp\) and \(y,z\in A\), then
		\((zx,y)=(xz,y)=(x,zy)=0\). Hence \(zx\in A^\perp\) for every
		\(z\in A\), so \(A^\perp\lhd A\).
	\end{proof}
	
	\begin{definition}\label{def:axial-radical}
		The \emph{radical} \(R(A)\) of \(A\) is the largest ideal of \(A\)
		containing no axis of \(X\) \cite{khasraw2020structure}.
		For \(x\in X\), the \emph{block} \(I_x\) is the ideal of \(A\)
		generated by \(x\), that is, the smallest ideal of \(A\) containing \(x\)
		\cite[Definition~3.1]{mamontov2026radicals}. Since \(\sum_{x\in X}I_x\)
		is an ideal containing \(X\), we have \(A=\sum_{x\in X}I_x\)
		\cite[Lemma~3.2]{mamontov2026radicals}.
	\end{definition}
	
	\begin{lemma}\label{lem:R-equals-perp}
		\(R(A)=A^\perp\).
	\end{lemma}
	
	\begin{proof}
		Since \((x,x)=1\) for every \(x\in X\), this follows from
		\cite[Proposition~2.7]{hall2015primitive}; see also
		\cite[Lemma~2.10]{mamontov2026radicals}.
	\end{proof}
	
	\begin{lemma}\label{lem:comparable}
		Suppose that \(R(A)\subseteq I_x\) for every \(x\in X\). Then every
		ideal \(I\) of \(A\) satisfies \(I\subseteq R(A)\) or
		\(R(A)\subseteq I\).
	\end{lemma}
	
	\begin{proof}
		If \(I\) contains no axis of \(X\), then neither does \(I+R(A)\).
		Indeed, let \(x\in X\) and suppose \(x=i+r\) with \(i\in I\) and \(r\in R(A)\).
		Since \(\ad_x\) is semisimple, every component of a vector with respect to
		\(x\) is a polynomial in \(\ad_x\) applied to that vector. As \(I\) and
		\(R(A)\) are ideals, the components of \(i\) and \(r\) with respect to \(x\)
		lie in \(I\) and \(R(A)\) respectively. Taking the \(1\)-components of
		\(x=i+r\) therefore gives \(x=i_1+r_1\) with \(i_1\in I\) and
		\(r_1\in R(A)\cap A_1(x)\). Since \(x\) is primitive, \(A_1(x)=\mathbb Fx\),
		so \(r_1=\lambda x\) for some \(\lambda\in\mathbb F\). If \(\lambda\neq 0\),
		then \(x\in R(A)\), which is impossible because \(R(A)\) contains no axis of
		\(X\). Hence \(\lambda=0\), and \(x=i_1\in I\).
		Thus \(I+R(A)\) is an ideal containing no axis of \(X\), and maximality of
		\(R(A)\) gives \(I+R(A)\subseteq R(A)\), that is, \(I\subseteq R(A)\).
		Otherwise \(I\) contains some \(x\in X\), and then
		\(R(A)\subseteq I_x\subseteq I\).
	\end{proof}
	
	The following elementary consequence of the Frobenius property will be
	used repeatedly. For a subspace \(B\leq A\), write
	\(B^\perp=\{x\in A\mid (x,B)=0\}\).
	
	\begin{lemma}\label{lem:orthogonal-complement-B-module}
		Let \(B\leq A\) be a subalgebra such that the restriction of the
		Frobenius form to \(B\) is nondegenerate. Then
		\[
		A=B\oplus B^\perp
		\qquad\text{and}\qquad
		BB^\perp\subseteq B^\perp.
		\]
		In particular, \(B^\perp\) is invariant under multiplication by
		elements of \(B\).
	\end{lemma}
	
	\begin{proof}
		Since the restriction of the form to \(B\) is nondegenerate,
		\(B\cap B^\perp=0\). Moreover, for each \(x\in A\), nondegeneracy on
		the finite-dimensional space \(B\) gives \(b\in B\) such that
		\((x-b,B)=0\). Hence \(x-b\in B^\perp\), and therefore
		\(A=B\oplus B^\perp\).
		
		If \(b,b'\in B\) and \(w\in B^\perp\), then
		\[
		(bw,b')=(w,bb')=0,
		\]
		since \(bb'\in B\). Thus \(bw\in B^\perp\).
	\end{proof}
	
	\subsection{The universal algebra and lines}\label{subsec:universal}
	
	We now specialize to the three-generated case, \(X=\{a,b,c\}\).
	Set
	\[
	p:=a(bc),\qquad q:=b(ac),\qquad r:=c(ab).
	\]
	By \cite[Theorem~1 and Proposition~5]{gorshkov2020primitive}, every
	primitive axial algebra of Jordan type \(\tfrac12\) generated by
	\(a,b,c\) is spanned by
	\[
	a,\ b,\ c,\ ab,\ ac,\ bc,\ p,\ q,\ r
	\]
	and is a quotient of the universal algebra
	\(A(\alpha,\beta,\gamma,\psi)\), whose multiplication is given in
	\cite[Table~1]{gorshkov2020primitive}. For every
	\((\alpha,\beta,\gamma,\psi)\in\mathbb F^4\), the algebra
	\(A(\alpha,\beta,\gamma,\psi)\) is \(9\)-dimensional with the basis
	above, it is a primitive axial algebra of Jordan type \(\tfrac12\)
	generated by \(a,b,c\), and its structure constants are polynomial in
	the parameters \cite[Proposition~3]{gorshkov2020primitive}. Moreover,
	it is a Jordan algebra \cite[Proposition~4]{gorshkov2020primitive}.
	
	Throughout the paper, \(A=A(\alpha,\beta,\gamma,\psi)\). By
	\cite[Proposition~6]{gorshkov2020primitive}, its normalized Frobenius
	form satisfies
	\[
	\alpha=(a,b),\qquad
	\beta=(b,c),\qquad
	\gamma=(a,c),\qquad
	\psi=(a,bc).
	\]

	By the Frobenius property and commutativity,
	\[
	\psi=(a,bc)=(ab,c)=(b,ac)=(c,ab).
	\]
	Thus \(\psi\) is invariant under permutations of \(a,b,c\), whereas
	\(\alpha,\beta,\gamma\) are permuted accordingly. Set
	\[
	\Theta:=\alpha+\beta+\gamma-2\psi-1,
	\qquad
	\Sigma:=\alpha\beta\gamma-\psi^2 .
	\]
	
	\begin{proposition}\label{prop:simplicity}
		The following are equivalent:
		\begin{enumerate}
			\item[(i)] \(A\) is simple;
			\item[(ii)] \(A^\perp=0\);
			\item[(iii)] \(\Theta\neq0\) and \(\Sigma\neq0\).
		\end{enumerate}
	\end{proposition}
	
	\begin{proof}
		The Gram matrix of the basis of \(A\) has determinant
		\(\frac1{1024}\Sigma^3\Theta^6\)
		\cite[Proposition~7]{gorshkov2020primitive}, so (ii) and (iii) are
		equivalent. If (iii) holds, then \(A\) is simple by
		\cite[Theorem~2]{gorshkov2020primitive}. Conversely, if
		\(A^\perp\neq0\), then \(A^\perp\) is a nonzero ideal by
		Lemma~\ref{lem:frobenius-radical-ideal}, and it is proper because
		\((a,a)=1\). Hence (i) implies (ii).
	\end{proof}
	
	\begin{remark}
		Proposition~\ref{prop:simplicity} is due to Gorshkov and Staroletov
		\cite{gorshkov2020primitive}, and holds over every field of
		characteristic different from \(2\). The radical \(R(A)=A^\perp\) is
		described explicitly for all parameter values in
		\cite[Table~1]{bildanov2025three}. The contribution of the present
		paper is the description of all ideals of \(A\).
	\end{remark}

	For later use, we record the action of the generating axes on the basis
	of \(A\) in Table~\ref{tab:axes}, taken from
	\cite[Table~1]{gorshkov2020primitive}.\footnote{The transcription of
		\cite[Tables~1 and~5]{gorshkov2020primitive} is checked by verifying the
		Frobenius property \((e_ie_j,e_k)=(e_i,e_je_k)\) for all basis vectors,
		symbolically in the parameters; see
		\url{https://github.com/karwanabdalla-math/3-generated-axial-algebras-ideals/blob/main/check_main.g}.
		Both tables also agree entry by entry with the independent
		construction in the public notebook of Bildanov and Gorshkov,
		\url{https://github.com/RavilBildanov/3gen-axial-algebras}; see
		\url{https://github.com/karwanabdalla-math/3-generated-axial-algebras-ideals/blob/main/check_Table1_vs_BG.g}.}
	
	\begin{table}[ht]
		\centering
		\renewcommand{\arraystretch}{1.3}
		\begin{tabular}{c|ccc}
			\(y\) & \(ay\) & \(by\) & \(cy\)\\ \hline
			\(a\) & \(a\) & \(ab\) & \(ac\)\\
			\(b\) & \(ab\) & \(b\) & \(bc\)\\
			\(c\) & \(ac\) & \(bc\) & \(c\)\\
			\(ab\) & \(\frac12(\alpha a+ab)\) & \(\frac12(\alpha b+ab)\) & \(r\)\\
			\(ac\) & \(\frac12(\gamma a+ac)\) & \(q\) & \(\frac12(\gamma c+ac)\)\\
			\(bc\) & \(p\) & \(\frac12(\beta b+bc)\) & \(\frac12(\beta c+bc)\)\\
			\(p\) & \(\frac12(\psi a+p)\) & \(\frac14(\psi b+\beta ab+\alpha bc+p+q-r)\)
			& \(\frac14(\psi c+\beta ac+\gamma bc+p-q+r)\)\\
			\(q\) & \(\frac14(\psi a+\gamma ab+\alpha ac+p+q-r)\) & \(\frac12(\psi b+q)\)
			& \(\frac14(\psi c+\beta ac+\gamma bc-p+q+r)\)\\
			\(r\) & \(\frac14(\psi a+\gamma ab+\alpha ac+p-q+r)\)
			& \(\frac14(\psi b+\beta ab+\alpha bc-p+q+r)\) & \(\frac12(\psi c+r)\)
		\end{tabular}
		\caption{Multiplication by the generating axes in
			\(A(\alpha,\beta,\gamma,\psi)\) \cite[Table~1]{gorshkov2020primitive}.}
		\label{tab:axes}
	\end{table}
	
	A \emph{line} of \(A\) is a subalgebra
	\(\langle\!\langle x,y\rangle\!\rangle\) generated by two axes \(x,y\in A\).
	It is \emph{toric} if \((x,y)\notin\{0,1\}\). By
	\cite[Lemma~1.11]{bildanov2025three}, a line is toric if and only if it
	is \(3\)-dimensional and simple, in which case it is isomorphic to
	\(\mathrm{JForm}_2(\mathbb F)\). A generating triple of axes of \(A\) is \emph{toric} if two of its axes
	span a toric line.

	\subsection{The standing hypothesis}\label{subsec:hypothesis}
	
	\begin{assumption}[Standing hypothesis]\label{ass:H1}
		The generating triple \((a,b,c)\) of \(A\) is toric;
		after relabelling the generators, we assume that
		\[
		B:=\langle\!\langle a,b\rangle\!\rangle
		\quad\text{is a toric line, that is,}\quad
		\alpha=(a,b)\notin\{0,1\}.
		\]
	\end{assumption}
	
	\begin{remark}\label{rem:H1-invariant}
		Assumption~\ref{ass:H1} is a property of the algebra together with
		its generating triple, and it is preserved by isomorphisms: an
		isomorphism maps a generating triple of axes to a generating triple
		of axes and, by the uniqueness in
		Proposition~\ref{prop:frobenius-basic}, preserves the normalized
		Frobenius form. Compare the remark in the introduction of
		\cite{bildanov2025three} on the dependence of the parameters on the
		choice of generators.
	\end{remark}
	
	\begin{remark}\label{rem:permutation}
		The universal algebra \(A(\alpha,\beta,\gamma,\psi)\) is symmetric
		under permutations of the generators: a permutation of \(a,b,c\)
		permutes \(\alpha,\beta,\gamma\) and the elements \(ab,ac,bc,p,q,r\)
		accordingly, and fixes \(\psi\). This follows from
		\cite[Table~1]{gorshkov2020primitive}, and we have verified it by
		computer calculations in GAP~\cite{gap}\footnote{The computer
			calculations can be found in
			\url{https://github.com/karwanabdalla-math/3-generated-axial-algebras-ideals/blob/main/check_permutation_symmetry.g}.}.
		Hence, if the toric line of Assumption~\ref{ass:H1} is
		\(\langle\!\langle a,c\rangle\!\rangle\) or
		\(\langle\!\langle b,c\rangle\!\rangle\) instead of
		\(\langle\!\langle a,b\rangle\!\rangle\), all results of Sections~\ref{sec:module} and~\ref{sec:main-theorem} hold after applying the corresponding permutation. If several of the
		three lines are toric, each choice yields a description of the same set
		of ideals of \(A\), in different coordinates.
	\end{remark}
	
	\begin{proposition}\label{prop:toric-B}
		Under Assumption~\ref{ass:H1}, the line \(B\) is \(3\)-dimensional and
		simple, and the restriction of the Frobenius form to \(B\) is
		nondegenerate. Consequently,
		\[
		A=B\oplus B^\perp,
		\qquad
		\dim B^\perp=6,
		\qquad
		BB^\perp\subseteq B^\perp.
		\]
		Moreover, \(B\) is solid: every primitive idempotent of \(B\) is an
		axis of Jordan type \(\tfrac12\) of \(A\).
	\end{proposition}
	
	\begin{proof}
		By \cite[Lemma~1.11(6)]{bildanov2025three}, \(B\) is
		\(3\)-dimensional and simple. The radical of the restricted form is an
		ideal of \(B\); since \(B\) is simple, it is \(0\) or \(B\), and the
		latter is impossible because \((a,a)=1\). Hence the restricted form is
		nondegenerate, and Lemma~\ref{lem:orthogonal-complement-B-module} gives
		\(A=B\oplus B^\perp\) and \(BB^\perp\subseteq B^\perp\). Since
		\(\dim A=9\) and \(\dim B=3\), we have \(\dim B^\perp=6\).
		Finally, \(A\) is a Jordan algebra
		\cite[Proposition~4]{gorshkov2020primitive}, and every
		\(2\)-generated subalgebra of a Jordan algebra is solid
		\cite[Proposition~2.8]{desmet2024solidlines}.
	\end{proof}
	
	\subsection{The toric line \(B\)}\label{subsec:toric-B}
	
	\begin{remark}[Extension of scalars]\label{rem:splitting}
		The explicit description of \(B\) below requires the polynomial
		\(u^2-(4\alpha-2)u+1\) to split. If it does not split over
		\(\mathbb F\), we pass to its splitting field \(\mathbb F'\) and to
		\(A'=A\otimes_{\mathbb F}\mathbb F'\). This does not affect
		Proposition~\ref{prop:simplicity}, which holds over every field, nor
		the radical, since \((A')^\perp=A^\perp\otimes_{\mathbb F}\mathbb F'\)
		(the dimension of \(A^\perp\) is the corank of the Gram matrix).
		The description of the remaining ideals is obtained over
		\(\mathbb F'\); the ideals defined over \(\mathbb F\) are determined in Proposition~\ref{rem:descent}.
	\end{remark}
	
	\begin{proposition}\label{prop:toric-basis-B}
		After extending scalars as in Remark~\ref{rem:splitting}, there is a
		basis \(\{s,1_B,t\}\) of \(B\), where \(1_B\) is the identity element
		of \(B\), such that
		\[
		s^2=t^2=0,
		\qquad
		st=\frac18\,1_B,
		\qquad
		\operatorname{Gram}_{(s,1_B,t)}
		=
		\begin{pmatrix}
			0 & 0 & \frac14\\
			0 & 2 & 0\\
			\frac14 & 0 & 0
		\end{pmatrix}.
		\]
		Moreover, the idempotents of \(B\) other than \(0\) and \(1_B\) are
		exactly the primitive idempotents, and each has a unique expression
		\[
		d_\xi
		=
		\xi s+\frac12\,1_B+\xi^{-1}t,
		\qquad
		\xi\in\mathbb F^\times.
		\]
	\end{proposition}
	
	\begin{proof}
		This is the toric description of \(B\) in
		\cite[Lemmas~3.7 and~3.8]{gorshkov2024solid}; see also
		\cite[Lemmas~3.2 and~3.4]{desmet2024solidlines}. Uniqueness of
		\(\xi\) follows by comparing \(s\)-coordinates.
		For the second claim, write \(x=\lambda s+\mu 1_B+\nu t\); then
		\(x^2=(\mu^2+\frac14\lambda\nu)1_B+2\mu\lambda s+2\mu\nu t\). If
		\(x^2=x\) and \((\lambda,\nu)\neq0\), then \(\mu=\frac12\) and
		\(\lambda\nu=1\), so \(x=d_\lambda\); otherwise \(x\in\{0,1_B\}\).
	\end{proof}
	
	\begin{remark}\label{rem:toric-generating}
		Every primitive idempotent \(d_\xi\) of \(B\) is an axis of \(A\)
		(Proposition~\ref{prop:toric-B}), and every pair of them with
		\(\xi\neq\pm\eta\) generates \(A\) together with \(c\). Indeed, by the Gram
		matrix in Proposition~\ref{prop:toric-basis-B},
		\[
		(d_\xi,d_\eta)=\frac{(\xi+\eta)^2}{4\xi\eta},
		\]
		which is \(0\) only for \(\eta=-\xi\) and \(1\) only for \(\eta=\xi\). Hence
		for \(\xi\neq\pm\eta\) the line \(\langle\!\langle d_\xi,d_\eta\rangle\!\rangle\)
		is toric, so it is \(3\)-dimensional
		\cite[Lemma~1.11]{bildanov2025three} and therefore equal to \(B\); then
		\(\langle\!\langle d_\xi,d_\eta,c\rangle\!\rangle\supseteq
		\langle\!\langle B,c\rangle\!\rangle=A\). For \(\eta=-\xi\) the pair is not
		toric: \(d_\xi d_{-\xi}=0\) and \(d_\xi+d_{-\xi}=1_B\).
	\end{remark}
	
	Although \(1_B\) is the identity element of \(B\), it need not act as
	the identity on \(A\). Its action on \(B^\perp\) is therefore an
	essential part of the \(B\)-module structure and will be determined
	below.

	\section{Ideals of \texorpdfstring{\(A\)}{A}}\label{sec:module}
	
	Retain the standing assumptions and notation of
	Section~\ref{sec:preliminaries}, and set
	\[
	W:=B^\perp.
	\]
	By Proposition~\ref{prop:toric-B},
	\[
	A=B\oplus W,
	\qquad
	\dim W=6,
	\qquad
	BW\subseteq W.
	\]
	Thus \(W\) is a \(B\)-module under multiplication. We refer to \(W\) as
	the \emph{Peirce module} associated with \(B\); this terminology is
	justified in Section~\ref{subsec:B-module-structure} by the action of
	the idempotent \(1_B\).
	
	For the reader's convenience, Table~\ref{tab:notation} lists the notation
	used in Sections~\ref{sec:module} and~\ref{sec:main-theorem}.
	
	\begin{table}[ht]
		\centering
		\small
		\renewcommand{\arraystretch}{1.2}
		\begin{tabular}{lp{0.62\textwidth}l}
			\hline
			symbol & meaning & defined in\\ \hline
			\(\alpha,\beta,\gamma,\psi\) & \((a,b),(b,c),(a,c),(a,bc)\) &
			Section~\ref{subsec:universal}\\
			\(\Theta,\ \Sigma\) & \(\alpha+\beta+\gamma-2\psi-1,\ \alpha\beta\gamma-\psi^2\) &
			Section~\ref{subsec:universal}\\
			\(B\) & the toric line \(\langle\!\langle a,b\rangle\!\rangle\) &
			Assumption~\ref{ass:H1}\\
			\(s,1_B,t;\ d_\xi\) & toric basis of \(B\); its primitive idempotents
			\(\xi s+\frac12 1_B+\xi^{-1}t\) & Proposition~\ref{prop:toric-basis-B}\\
			\(\zeta\) & normalization \(a=d_1\), \(b=d_{\zeta^{-1}}\), so
			\(\alpha=(\zeta+1)^2/(4\zeta)\) & Section~\ref{subsec:B-module-structure}\\
			\(k,\ \mu,\ \nu\) & \(2/(\alpha-1)\), \(-(\zeta+1)/4\), \(-(\zeta+1)/(4\zeta)\) &
			Section~\ref{subsec:B-module-structure}\\
			\(W\) & the Peirce module \(B^\perp\), with \(A=B\oplus W\) &
			Section~\ref{sec:module}\\
			\(e_1,\dots,e_6\) & the basis \(\mathcal E\) of \(W\): the
			\(W\)-components of \(c,bc,ac,p,q,r\) & Section~\ref{subsec:B-module-structure}\\
			\(\omega,\ \chi,\ D\) & \(\ad_s|_W\), \(\ad_t|_W\), \(\ker\omega\cap\ker\chi\) &
			Section~\ref{subsec:B-module-structure}\\
			\(X,\ Y\) & \(\operatorname{im}\omega\), \(\operatorname{im}\chi\), with bases
			\(u_1,u_2\) and \(v_1,v_2\) & Section~\ref{subsec:B-module-structure}\\
			\(f_1,f_2;\ g\) & basis of \(D\); \(g=f_1+kf_2\) &
			Lemma~\ref{lem:D-basis}\\
			\(D_0,\ D_1,\ U\) & \(\F g\), \(\F f_2\), \(X\oplus Y\): the \(0\)-, \(1\)- and
			\(\frac12\)-eigenspaces of \(1_B\) on \(W\) &
			Proposition~\ref{thm:1B-eigenspace-decomposition}\\
			\(M_{[x:y]}\) & \(\langle xu_1+yu_2,\ xv_1+yv_2\rangle\), \([x:y]\in\mathbb P^1(\F)\) &
			Section~\ref{subsec:B-submodule-classification}\\
			\(C_B,\ C_W\) & the \(B\)- and \(W\)-components of \(w\mapsto cw\) on \(W\) &
			Section~\ref{subsec:third-generator-action}\\
			\(c_B,\ N,\ P\) & the \(B\)-component of \(c\); \((1_B,c)\); \((s,c)(t,c)\) &
			Remark~\ref{rem:cB-toric}, Section~\ref{subsec:intrinsic}\\
			\(h\) & \(y(\zeta-1)-x\) & Section~\ref{subsec:ideals-in-W}\\
			\(Q\) & the binary quadratic form governing \(D_0\oplus M_{[x:y]}\) &
			Proposition~\ref{prop:L-one-D0-ideal}\\
			\(\Phi,\ \ell\) & linear forms on \(W\) cutting out \(D_0\oplus U\) and \(U\) &
			Lemmas~\ref{lem:CB-Theta-zero}, \ref{lem:coordinate-equations-U}\\
			\(J\) & \(\langle a,b,ab,ac,bc,p,q,r\rangle\) &
			Section~\ref{subsec:ideals-outside-W}\\
			\(\xi\) & in case \textup{(S4)}, \(c_B=d_\xi\) & Theorem~\ref{thm:main}\\
			\(\sigma,\ \phi\) & the Galois automorphism; the semilinear map
			\(4\omega\sigma|_X\) & Proposition~\ref{rem:descent}\\
			\hline
		\end{tabular}
		\caption{Notation of Sections~\ref{sec:module} and~\ref{sec:main-theorem}.
			Section~\ref{sec:no-toric} uses its own local notation.}
		\label{tab:notation}
	\end{table}
	
	\subsection{The \texorpdfstring{\(B\)}{B}-module structure of
		\texorpdfstring{\(W\)}{W}}\label{subsec:B-module-structure}
	
	Since \(BB\subseteq B\), the quotient space \(A/B\) inherits a
	\(B\)-module structure given by
	\[
	b\cdot(x+B):=bx+B
	\qquad
	(b\in B,\ x\in A).
	\]
	
	\begin{lemma}\label{lem:perp-quotient}
		The map
		\[
		\varphi\colon W\longrightarrow A/B,
		\qquad
		u\longmapsto u+B,
		\]
		is an isomorphism of \(B\)-modules.
	\end{lemma}
	
	\begin{proof}
		Since \(A=B\oplus W\), we have
		\[
		W\cap B=0
		\qquad\text{and}\qquad
		W+B=A.
		\]
		By the Second Isomorphism Theorem for modules,
		\[
		W/(W\cap B)\cong(W+B)/B,
		\]
		and hence \(W\cong A/B\), the isomorphism being
		\(\varphi\colon u\mapsto u+B\). For \(b\in B\) and \(u\in W\),
		\[
		\varphi(bu)=bu+B=b\cdot(u+B)=b\cdot\varphi(u),
		\]
		so \(\varphi\) is \(B\)-linear.
	\end{proof}
	
	Thus the \(B\)-action on \(W\) may be computed modulo \(B\) using the
	multiplication table of \(A\). This identification is one of
	\(B\)-modules only: since \(B\) need not be an ideal of \(A\),
	multiplication by elements outside \(B\), in particular by \(c\), does
	not in general descend to \(A/B\).
	
	Let \(\pi_W\colon A\to W\) be the projection associated with
	\(A=B\oplus W\), and write \(x^\circ:=\pi_W(x)\) for \(x\in A\).
	Since \(B=\operatorname{Span}_{\mathbb F}\{a,b,ab\}\), the images
	\[
	c+B,\quad bc+B,\quad ac+B,\quad p+B,\quad q+B,\quad r+B
	\]
	form a basis of \(A/B\). Under the isomorphism of
	Lemma~\ref{lem:perp-quotient}, they correspond to the ordered basis
	\(\mathcal E=(e_1,\dots,e_6)\) of \(W\), where
	\[
	e_1=c^\circ,\quad
	e_2=(bc)^\circ,\quad
	e_3=(ac)^\circ,\quad
	e_4=p^\circ,\quad
	e_5=q^\circ,\quad
	e_6=r^\circ.
	\]
	We use \(\mathcal E\) throughout as the coordinate basis of \(W\).
	
	Let \(\{s,1_B,t\}\) be the toric basis of \(B\) from
	Proposition~\ref{prop:toric-basis-B}, and define
	\[
	\omega:=\ad_s|_W,
	\qquad
	\chi:=\ad_t|_W,
	\qquad
	D:=\ker\omega\cap\ker\chi.
	\]
	The matrices of \(\omega\) and \(\chi\) are computed in
	\cite[Lemma~4.3]{gorshkov2024solid}. In particular,
	\(\omega^2=\chi^2=0\),
	\[
	\dim\operatorname{im}\omega
	=
	\dim D
	=
	\dim\operatorname{im}\chi
	=
	2,
	\qquad
	W
	=
	\operatorname{im}\omega
	\oplus
	D
	\oplus
	\operatorname{im}\chi,
	\]
	and the two outer summands are interchanged by \(\omega\) and
	\(\chi\), with the composition relations of
	\cite[Lemma~4.6]{gorshkov2024solid}.
	
	At this stage the displayed decomposition is one of vector spaces.
	Since \(B=\operatorname{Span}_{\mathbb F}\{s,1_B,t\}\), the actions of
	\(s\) and \(t\) are encoded by \(\omega\) and \(\chi\). It remains to
	determine the action of \(1_B\), which will reveal the \(B\)-submodule
	structure of \(W\).
	
	\subsubsection{Normalization}
	
	By Proposition~\ref{prop:toric-basis-B}, the axes \(a\) and \(b\) are
	primitive idempotents of \(B\), so \(a=d_{\xi_a}\) and \(b=d_{\xi_b}\)
	for some \(\xi_a,\xi_b\in\mathbb F^\times\). Replacing \((s,t)\) by
	\((\xi_a s,\xi_a^{-1}t)\), which preserves all relations in
	Proposition~\ref{prop:toric-basis-B}, we may assume \(a=d_1\). We then
	define \(\zeta\in\mathbb F^\times\) by
	\[
	b=d_{\zeta^{-1}}.
	\]
	The Gram matrix in Proposition~\ref{prop:toric-basis-B} gives
	\((d_\xi,d_\eta)=(\xi+\eta)^2/(4\xi\eta)\), hence
	\[
	\alpha=(a,b)=\frac{(\zeta+1)^2}{4\zeta},
	\qquad
	\alpha-1=\frac{(\zeta-1)^2}{4\zeta}.
	\]
	Thus \(\zeta\) is a root of \(u^2-(4\alpha-2)u+1\), and
	\(\alpha\notin\{0,1\}\) gives \(\zeta\neq\pm1\). We fix this
	normalization throughout. Set
	\[
	k:=\frac{2}{\alpha-1},
	\qquad
	\mu:=-\frac{\zeta+1}{4},
	\qquad
	\nu:=-\frac{\zeta+1}{4\zeta}.
	\]
	
	\subsubsection{The action of \(1_B\)}
	
	Define
	\[
	f_1:=e_1+ke_2+ke_3-2ke_4-2ke_5,
	\qquad
	f_2:=e_4+e_5-e_6.
	\]
	
	\begin{lemma}\label{lem:D-basis}
		The vectors \(f_1,f_2\) form a basis of \(D=\ker\omega\cap\ker\chi\),
		and
		\[
		1_Bf_1=-kf_2,
		\qquad
		1_Bf_2=f_2.
		\]
		Consequently, \(D=\mathbb F(f_1+kf_2)\oplus\mathbb Ff_2\) is the
		eigenspace decomposition of \(\ad_{1_B}|_D\), with eigenvalues
		\(0\) and \(1\), respectively.
	\end{lemma}
	
	\begin{proof}
		Substitution into the matrices of \(\omega\) and \(\chi\) from
		\cite[Lemma~4.3]{gorshkov2024solid} gives
		\(\omega(f_i)=\chi(f_i)=0\) for \(i=1,2\), so \(f_1,f_2\in D\). They
		are linearly independent, since the \(e_1\)-coefficient of \(f_1\) is
		\(1\) while that of \(f_2\) is \(0\). As \(\dim D=2\), they form a
		basis of \(D\).
		
		Since \(sD=tD=0\) and \(a=d_1=s+\frac12\,1_B+t\), we have
		\(au=\frac12\,1_Bu\) for \(u\in D\). The multiplication table
		\cite[Table~1]{gorshkov2020primitive}, written in the basis
		\(\mathcal E\), gives
		\[
		af_1=-\frac{k}{2}f_2,
		\qquad
		af_2=\frac12f_2,
		\]
		hence \(1_Bf_1=-kf_2\) and \(1_Bf_2=f_2\). In particular
		\(1_B(f_1+kf_2)=0\).
	\end{proof}
	
	Set \(X:=\operatorname{im}\omega\) and \(Y:=\operatorname{im}\chi\).
	By \cite[Lemma~4.6]{gorshkov2024solid},
	\[
	\omega(\chi(x))=\tfrac1{16}x\quad(x\in X),
	\qquad
	\chi(\omega(y))=\tfrac1{16}y\quad(y\in Y),
	\]
	so \(\chi|_X\colon X\to Y\) is an isomorphism with inverse
	\(16\,\omega|_Y\). From the matrix of \(\omega\) in
	\cite[Lemma~4.3]{gorshkov2024solid}, the vectors
	\[
	u_1:=\nu e_2+\mu e_3+e_6,
	\qquad
	u_2:=-(\mu-\nu)e_2-\zeta e_4-e_5+e_6
	\]
	form a basis of \(X\). Define
	\[
	\begin{aligned}
		v_1&:=-\tfrac14e_2-\tfrac14e_3
		+\tfrac1{\zeta+1}e_4+\tfrac{\zeta}{\zeta+1}e_5,\\
		v_2&:=\tfrac{\zeta-1}{4}e_2
		+\tfrac1{\zeta+1}e_4+\tfrac{\zeta}{\zeta+1}e_5
		-\tfrac{\zeta}{\zeta+1}e_6.
	\end{aligned}
	\]
	A direct computation gives \(\chi(u_i)=\nu v_i\) for \(i=1,2\). Since
	\(\nu\neq0\) and \(\chi|_X\) is an isomorphism, \(v_1,v_2\) form a
	basis of \(Y\).
	
	\begin{proposition}\label{thm:1B-eigenspace-decomposition}
		Set
		\[
		D_0:=\mathbb F(f_1+kf_2),
		\qquad
		D_1:=\mathbb Ff_2,
		\qquad
		U:=X\oplus Y.
		\]
		Then \(W=D_0\oplus D_1\oplus U\) is the eigenspace decomposition of
		\(\ad_{1_B}|_W\):
		\[
		W_0(1_B)=D_0,
		\qquad
		W_1(1_B)=D_1,
		\qquad
		W_{\frac12}(1_B)=U.
		\]
	\end{proposition}
	
	\begin{proof}
		By Lemma~\ref{lem:D-basis}, \(D=D_0\oplus D_1\), where \(1_B\) acts
		with eigenvalues \(0\) and \(1\), respectively. By
		\cite[Lemma~4.6]{gorshkov2024solid}, \(1_Bu=\frac12u\) for
		\(u\in X\oplus Y\). The result follows from
		\(W=X\oplus D\oplus Y\).
	\end{proof}
	
	\begin{remark}\label{rem:peirce-module}
		The decomposition \(W=X\oplus D\oplus Y\) and the action of \(1_B\)
		on \(X\oplus Y\) are due to \cite[Section~4]{gorshkov2024solid}; the
		splitting \(D=D_0\oplus D_1\) is new. Since \(1_B\) is an idempotent,
		Proposition~\ref{thm:1B-eigenspace-decomposition} is the Peirce
		decomposition of \(W\) relative to \(1_B\), which justifies the term
		\emph{Peirce module}. Note that \(1_B\) is not primitive in \(A\):
		since \(B\subseteq A_1(1_B)\) and \(W_1(1_B)=D_1\), we have
		\(A_1(1_B)=B\oplus D_1\), of dimension \(4\).
	\end{remark}

	\subsection{Ideals contained in the Peirce module}
	\label{subsec:ideals-quotients}
	
	We first classify the ideals of \(A\) contained in \(W=B^\perp\).
	The Frobenius radical is a natural example: every element of
	\(A^\perp\) is orthogonal to \(B\), so \(A^\perp\subseteq W\).
	
	The following lemma reduces ideality to invariance under the
	generating axes.
	
	\begin{proposition}\label{lem:ideal-criterion}
		Let \(A\) be a primitive axial algebra of Jordan type \(\frac12\) generated
		by a set \(\mathcal G\) of axes. A subspace \(I\) of \(A\) is an ideal if and
		only if \(xI\subseteq I\) for every \(x\in\mathcal G\).
	\end{proposition}
	
	\begin{proof}
		One direction is clear. Conversely, let \(x\in\mathcal G\) and \(u\in I\).
		Since \(\ad_x\) is semisimple, each eigencomponent of \(u\) with
		respect to \(x\) is a polynomial in \(\ad_x\) applied to \(u\), and so
		lies in \(I\). Hence \(\tau_x(I)=I\), where \(\tau_x\) is the
		Miyamoto involution of \(x\). Let
		\[
		N:=\{y\in A\mid yI\subseteq I\}.
		\]
		If \(y\in N\) and \(u\in I\), then \(\tau_x(u)\in I\), so
		\(y\,\tau_x(u)\in I\), and applying \(\tau_x\) gives
		\[
		\tau_x(y)\,u=\tau_x\bigl(y\,\tau_x(u)\bigr)\in I .
		\]
		Hence \(\tau_x(y)\in N\). Thus \(N\) is invariant under the group
		\(G:=\langle\tau_x\mid x\in\mathcal G\rangle\leq\Aut(A)\), and since
		\(\mathcal G\subseteq N\), also
		\(\mathcal G^G:=\{g(x)\mid g\in G,\ x\in\mathcal G\}\subseteq N\).
		For \(g\in\Aut(A)\) and an axis \(x\), the element \(g(x)\) is an axis
		with \(\tau_{g(x)}=g\,\tau_x\,g^{-1}\), since \(g\) maps the eigenspaces
		of \(\ad_x\) onto those of \(\ad_{g(x)}\). Hence \(\mathcal G^G\) is
		invariant under \(\tau_y\) for every \(y\in\mathcal G^G\), so
		\([\mathcal G]\subseteq\mathcal G^G\subseteq N\). The closure
		\([\mathcal G]\) spans \(A\) by \cite[Corollary~1.2]{hall2015primitive}.
		As \(N\) is a subspace, \(N=A\), and \(I\) is an ideal.
	\end{proof}
	
	We apply Proposition~\ref{lem:ideal-criterion} to \(A=A(\alpha,\beta,\gamma,\psi)\)
	with \(\mathcal G=\{a,b,c\}\).
	
	Since \(B=\langle\!\langle a,b\rangle\!\rangle\), we obtain the
	following.
	
	\begin{corollary}\label{cor:ideal-in-W}
		A subspace \(I\subseteq W\) is an ideal of \(A\) if and only if it is
		a \(B\)-submodule of \(W\) and \(cI\subseteq I\).
	\end{corollary}
	
	This leads to the following strategy. We first classify all
	\(B\)-submodules of \(W\), and then determine which of them are stable
	under multiplication by \(c\). After completing the classification
	inside \(W\), we consider ideals not contained in \(W\), and thereby
	obtain all proper ideals of \(A\).

	\subsection{Classification of the \texorpdfstring{\(B\)}{B}-submodules of
		\texorpdfstring{\(W\)}{W}}
	\label{subsec:B-submodule-classification}
	
	By Proposition~\ref{thm:1B-eigenspace-decomposition},
	\(W=D_0\oplus D_1\oplus U\) with \(U=X\oplus Y\), where \(1_B\) acts as
	\(0\), \(1\) and \(\frac12\) on \(D_0\), \(D_1\) and \(U\), respectively.
	Moreover, \(D_0,D_1\subseteq\ker\omega\cap\ker\chi\). The space \(U\) is
	stable under \(\omega\) and \(\chi\): since \(\omega^2=\chi^2=0\), we have
	\(\omega(X)=0\) and \(\chi(Y)=0\), while \(\chi(X)=Y\) and \(\omega(Y)=X\)
	by the relations
	\[
	\omega(\chi(x))=\tfrac1{16}x\quad(x\in X),
	\qquad
	\chi(\omega(y))=\tfrac1{16}y\quad(y\in Y).
	\]
	Since \(B=\operatorname{Span}_{\mathbb F}\{s,1_B,t\}\), it follows that
	\(D_0\), \(D_1\) and \(U\) are \(B\)-submodules of \(W\).
	
	\begin{proposition}\label{prop:B-submodule-eigenspace-decomposition}
		Let \(I\leq W\) be a \(B\)-submodule. Then
		\[
		I=(I\cap D_0)\oplus(I\cap D_1)\oplus(I\cap U).
		\]
		Consequently, \(I=I_0\oplus I_1\oplus M\), where
		\(I_0\in\{0,D_0\}\), \(I_1\in\{0,D_1\}\), and \(M\) is a
		\(B\)-submodule of \(U\).
	\end{proposition}
	
	\begin{proof}
		By Proposition~\ref{thm:1B-eigenspace-decomposition}, the operator
		\(E:=\ad_{1_B}|_W\) is diagonalizable with distinct eigenvalues
		\(0,1,\frac12\) and eigenspaces \(D_0,D_1,U\). Since \(I\) is a
		\(B\)-submodule, it is \(E\)-invariant, and an invariant subspace of a
		diagonalizable operator is the direct sum of its intersections with
		the eigenspaces. Since \(D_0\) and \(D_1\) are one-dimensional,
		\(I\cap D_0\in\{0,D_0\}\) and \(I\cap D_1\in\{0,D_1\}\). Finally,
		\(M:=I\cap U\) is a \(B\)-submodule, as both \(I\) and \(U\) are.
	\end{proof}
	
	It remains to determine the \(B\)-submodules of \(U=X\oplus Y\).
	
	\begin{proposition}\label{prop:B-submodules-of-U}
		A subspace \(M\leq U\) is a \(B\)-submodule if and only if
		\(M=L\oplus\chi(L)\) for some subspace \(L\leq X\). In this case
		\(L=M\cap X\); in particular, \(L\) is unique.
	\end{proposition}
	
	\begin{proof}
		Let \(M\leq U\) be a \(B\)-submodule, and set
		\(P_X:=16\,\omega\circ\chi\) and \(P_Y:=16\,\chi\circ\omega\). By the
		relations above, together with \(\omega(X)=0\) and \(\chi(Y)=0\), these
		are the projections of \(U=X\oplus Y\) onto \(X\) and \(Y\). Since \(M\)
		is stable under \(\omega\) and \(\chi\), it is stable under \(P_X\) and
		\(P_Y\), so \(M=(M\cap X)\oplus(M\cap Y)\). Set \(L:=M\cap X\).
		Stability under \(\chi\) gives \(\chi(L)\subseteq M\cap Y\). Conversely,
		if \(y\in M\cap Y\), then \(\omega(y)\in M\cap X=L\), and
		\(y=16\,\chi(\omega(y))\in\chi(L)\). Thus \(M\cap Y=\chi(L)\) and
		\(M=L\oplus\chi(L)\).
		
		Conversely, let \(L\leq X\). Then \(\omega(L)=0\),
		\(\omega(\chi(L))=L\), \(\chi(L)\subseteq L\oplus\chi(L)\) and
		\(\chi(\chi(L))=0\), so \(L\oplus\chi(L)\) is stable under \(\omega\)
		and \(\chi\). It is also stable under \(\ad_{1_B}\), which acts on
		\(U\) as \(\frac12\). Hence \(L\oplus\chi(L)\) is a \(B\)-submodule.
	\end{proof}
	
	Recall the bases \(X=\operatorname{Span}_{\mathbb F}\{u_1,u_2\}\) and
	\(Y=\operatorname{Span}_{\mathbb F}\{v_1,v_2\}\), with
	\(\chi(u_i)=\nu v_i\) and \(\nu\neq0\). If \(L\leq X\) is
	one-dimensional, write \(L=\mathbb F(xu_1+yu_2)\) with
	\([x:y]\in\mathbb P^1(\mathbb F)\). Then
	\(\chi(L)=\mathbb F(xv_1+yv_2)\), and we set
	\[
	M_{[x:y]}:=L\oplus\chi(L)
	=\operatorname{Span}_{\mathbb F}\{xu_1+yu_2,\;xv_1+yv_2\}.
	\]
	Since \(M_{[x:y]}\cap X=\mathbb F(xu_1+yu_2)\), distinct points of
	\(\mathbb P^1(\mathbb F)\) give distinct submodules.
	
	\begin{theorem}\label{thm:complete-B-submodule-classification}
		Every \(B\)-submodule \(I\leq W\) has a unique expression
		\[
		I=I_0\oplus I_1\oplus L\oplus\chi(L),
		\qquad
		I_0\in\{0,D_0\},\quad I_1\in\{0,D_1\},\quad L\leq X,
		\]
		and every subspace of this form is a \(B\)-submodule of \(W\).
		Moreover, \(\dim I=\dim I_0+\dim I_1+2\dim L\).
	\end{theorem}
	
	\begin{proof}
		Existence follows from
		Propositions~\ref{prop:B-submodule-eigenspace-decomposition}
		and~\ref{prop:B-submodules-of-U}. Uniqueness follows from
		\(W=D_0\oplus D_1\oplus X\oplus Y\), since \(I_0=I\cap D_0\),
		\(I_1=I\cap D_1\) and \(L=I\cap X\). The converse holds because
		\(I_0\), \(I_1\) and \(L\oplus\chi(L)\) are \(B\)-submodules. Finally,
		\(\chi|_X\) is injective, so \(\dim\chi(L)=\dim L\).
	\end{proof}
	
	Since \(\dim X=2\), the subspace \(L\) is \(0\), a line in \(X\), or
	\(X\). Thus the \(B\)-submodules of \(W\) are precisely
	\[
	\begin{array}{llll}
		0, & D_0, & D_1, & D_0\oplus D_1,\\[1mm]
		M_{[x:y]}, & D_0\oplus M_{[x:y]}, & D_1\oplus M_{[x:y]},
		& D_0\oplus D_1\oplus M_{[x:y]},\\[1mm]
		U, & D_0\oplus U, & D_1\oplus U, & W,
	\end{array}
	\qquad [x:y]\in\mathbb P^1(\mathbb F).
	\]
	By Corollary~\ref{cor:ideal-in-W}, the ideals of \(A\) contained in
	\(W\) are exactly the submodules in this list that are stable under
	multiplication by \(c\). We determine them in the following
	subsections.

	\subsection{The action of \texorpdfstring{\(c\)}{c}}
	\label{sec:ideal-classification}
	\label{subsec:third-generator-action}
	
	Let \(\pi_B\colon A\to B\)  and
	\(\pi_W\colon A\to W\) be the projections associated with
	\(A=B\oplus W\), and for \(w\in W\) define
	\[
	C_B(w):=\pi_B(cw),
	\qquad
	C_W(w):=\pi_W(cw),
	\qquad\text{so that}\qquad
	cw=C_B(w)+C_W(w).
	\]
	
	\begin{proposition}\label{prop:c-stability-criterion}
		A \(B\)-submodule \(I\leq W\) is an ideal of \(A\) if and only if
		\[
		C_B(I)=0
		\qquad\text{and}\qquad
		C_W(I)\subseteq I.
		\]
	\end{proposition}
	
	\begin{proof}
		For \(w\in I\), we have \(C_B(w)\in B\) and \(C_W(w)\in W\). Since
		\(A=B\oplus W\) and \(I\subseteq W\), it follows that \(cw\in I\) if
		and only if \(C_B(w)=0\) and \(C_W(w)\in I\). The result now follows
		from Corollary~\ref{cor:ideal-in-W}.
	\end{proof}
	
	\begin{lemma}\label{lem:CB-criterion}
		For \(w\in W\), one has \(C_B(w)=0\) if and only if
		\[
		(w,ac)=(w,bc)=(w,r)=0 .
		\]
	\end{lemma}
	\begin{proof}
		For \(f_0\in B\), the Frobenius property gives
		\((C_B(w),f_0)=(cw,f_0)=(w,cf_0)\). Since the form is nondegenerate on
		\(B\), we have \(C_B(w)=0\) if and only if \((w,cf_0)=0\) for every
		\(f_0\in B\). Finally, \(c\cdot B=\operatorname{Span}_{\mathbb F}
		\{ac,bc,r\}\), since \(ca=ac\), \(cb=bc\) and \(c(ab)=r\).
	\end{proof}
	
	\begin{lemma}\label{lem:c-stable-radical-criterion}
		Let \(I\lhd A\) with \(I\subseteq W\). Then either \(c\in I\) or
		\(I\subseteq A^\perp\). Equivalently, if \(1\) is not an eigenvalue of
		\(\ad_c|_I\), then \(I\subseteq A^\perp\).
	\end{lemma}
	
	\begin{proof}
		Since \(I\subseteq W=B^\perp\) and \((a,a)=(b,b)=1\), neither \(a\)
		nor \(b\) lies in \(I\). If also \(c\notin I\), then \(I\) contains no
		axis of \(X\), so \(I\subseteq R(A)=A^\perp\) by
		Definition~\ref{def:axial-radical} and Lemma~\ref{lem:R-equals-perp}.
		For the equivalent form, note that \(A_1(c)=\mathbb Fc\) because
		\(c\) is primitive, so \(1\) is an eigenvalue of \(\ad_c|_I\) if and
		only if \(c\in I\).
	\end{proof}
	
	\subsubsection{The \(B\)-component of \(c\)}
	\label{subsec:decomposition-third-generator}
	
	Write \(c=c_B+c^\circ\) with \(c_B\in B\) and \(c^\circ\in W\), so that
	\(c^\circ=e_1\).
	
	\begin{lemma}\label{lem:projection-c-onto-B}
		One has
		\[
		c_B
		=
		\frac{\gamma+\alpha\beta-2\psi}{(\alpha-1)^2}\,a
		+
		\frac{\beta+\alpha\gamma-2\psi}{(\alpha-1)^2}\,b
		+
		\frac{2\bigl((\alpha+1)\psi-\alpha(\beta+\gamma)\bigr)}
		{\alpha(\alpha-1)^2}\,ab .
		\]
	\end{lemma}
	
	\begin{proof}
		Write \(c_B=xa+yb+z\,ab\). The condition \(c-c_B\in B^\perp\) gives
		\[
		\begin{pmatrix}
			1&\alpha&\alpha\\
			\alpha&1&\alpha\\
			\alpha&\alpha&\frac{\alpha(\alpha+1)}2
		\end{pmatrix}
		\begin{pmatrix} x\\ y\\ z\end{pmatrix}
		=
		\begin{pmatrix} \gamma\\ \beta\\ \psi\end{pmatrix},
		\]
		whose coefficient matrix is the Gram matrix of \(\{a,b,ab\}\)
		\cite[Table~5]{gorshkov2020primitive}, with determinant
		\(-\frac12\alpha(\alpha-1)^3\neq0\). Solving the system gives the
		stated expression.
	\end{proof}
	
	\begin{remark}\label{rem:cB-toric}
		In the toric basis of Proposition~\ref{prop:toric-basis-B}, pairing
		with \(s\), \(1_B\) and \(t\) gives
		\[
		c_B=4(t,c)\,s+\tfrac12 N\,1_B+4(s,c)\,t,
		\qquad
		N:=(1_B,c)=\frac{2\psi-\beta-\gamma}{\alpha-1}.
		\]
		In particular,
		\[
		\Theta=(\alpha-1)(1-N),
		\]
		so \(\Theta=0\) if and only if \((1_B,c)=1\).
	\end{remark}
	\subsubsection{The \(W\)-component of multiplication by \(c\)}
	\label{subsec:induced-c-action}
	
	\begin{lemma}\label{lem:induced-c-standard-basis}
		In the basis \(\mathcal E\), the operator \(C_W\) is given by
		\[
		\begin{aligned}
			C_W(e_1)={}&e_1
			-\frac{\beta+\alpha\gamma-2\psi}{(\alpha-1)^2}\,e_2
			-\frac{\gamma+\alpha\beta-2\psi}{(\alpha-1)^2}\,e_3
			+\frac{2\bigl(\alpha(\beta+\gamma)-(\alpha+1)\psi\bigr)}
			{\alpha(\alpha-1)^2}\,e_6,\\[1mm]
			C_W(e_2)={}&\frac{\beta}{2}\,e_1
			+\frac{\alpha+2\beta-2\psi-1}{2(\alpha-1)}\,e_2
			-\frac{\alpha\beta-\psi}{\alpha(\alpha-1)}\,e_6,\\[1mm]
			C_W(e_3)={}&\frac{\gamma}{2}\,e_1
			+\frac{\alpha+2\gamma-2\psi-1}{2(\alpha-1)}\,e_3
			-\frac{\alpha\gamma-\psi}{\alpha(\alpha-1)}\,e_6,\\[1mm]
			C_W(e_4)={}&\frac{\psi}{4}\,e_1+\frac{\gamma}{4}\,e_2
			-\frac{\alpha\beta+\beta-2\psi}{4(\alpha-1)}\,e_3
			+\frac14\,e_4-\frac14\,e_5
			+\frac{\alpha^2+2\alpha\beta-4\alpha\psi-\alpha+2\psi}
			{4\alpha(\alpha-1)}\,e_6,\\[1mm]
			C_W(e_5)={}&\frac{\psi}{4}\,e_1
			-\frac{\alpha\gamma+\gamma-2\psi}{4(\alpha-1)}\,e_2
			+\frac{\beta}{4}\,e_3
			-\frac14\,e_4+\frac14\,e_5
			+\frac{\alpha^2+2\alpha\gamma-4\alpha\psi-\alpha+2\psi}
			{4\alpha(\alpha-1)}\,e_6,\\[1mm]
			C_W(e_6)={}&\frac{\psi}{2}\,e_1
			-\frac{\alpha\gamma-\psi}{2(\alpha-1)}\,e_2
			-\frac{\alpha\beta-\psi}{2(\alpha-1)}\,e_3
			+\frac{\Theta}{2(\alpha-1)}\,e_6.
		\end{aligned}
		\]
	\end{lemma}
	
	\begin{proof}
		Let \(x_1=c\), \(x_2=bc\), \(x_3=ac\), \(x_4=p\), \(x_5=q\),
		\(x_6=r\), so that \(e_i=x_i-\pi_B(x_i)\). Writing
		\(\pi_B(x_i)=\rho_i a+\sigma_i b+\tau_i\,ab\), and using
		\(ca=ac\), \(cb=bc\) and \(c(ab)=r\), we obtain
		\[
		C_W(e_i)=\pi_W(cx_i)-\sigma_i e_2-\rho_i e_3-\tau_i e_6 .
		\]
		For \(i=1\) we have \(cx_1=c\), so \(\pi_W(cx_1)=e_1\), and
		\((\rho_1,\sigma_1,\tau_1)\) are the coefficients of \(c_B\) in
		Lemma~\ref{lem:projection-c-onto-B}; this gives \(C_W(e_1)\). For
		\(i\geq2\), the coefficients \(\rho_i,\sigma_i,\tau_i\) are obtained
		from the same Gram matrix, and \(\pi_W(cx_i)\) from
		\cite[Table~1]{gorshkov2020primitive}. We have verified all six
		formulas by computer calculations in GAP~\cite{gap}.\footnote{The computer calculations for this lemma, and for all
			computations in Section~\ref{subsec:B-module-structure}, can be found in
			\url{https://github.com/karwanabdalla-math/3-generated-axial-algebras-ideals/blob/main/check_Lemma_3_15.g}.}
	\end{proof}
	
	The formulas are symmetric under the interchange of \(a\) and \(b\),
	which swaps \(\beta\leftrightarrow\gamma\), \(e_2\leftrightarrow e_3\)
	and \(e_4\leftrightarrow e_5\), and fixes \(e_1\) and \(e_6\).

	\subsection{Ideals contained in \texorpdfstring{\(W\)}{W}}
	\label{subsec:ideals-in-W}
	
	We now determine which \(B\)-submodules of \(W\) are ideals, according
	to the subspace \(L\leq X\) in
	Theorem~\ref{thm:complete-B-submodule-classification}.
	
	\subsubsection{The case \(L=0\)}
	\label{subsec:L-zero}
	
	If \(L=0\), the nonzero \(B\)-submodules are \(D_0\), \(D_1\) and
	\(D_0\oplus D_1\).
	
	\begin{proposition}\label{prop:L-zero-ideals}
		One has
		\[
		D_0\lhd A\iff\Theta=0,
		\qquad
		D_1\lhd A\iff\beta=\gamma=\psi=0,
		\]
		and \(D_0\oplus D_1\) is never an ideal of \(A\).
	\end{proposition}
	
	\begin{proof}
		\textbf{The submodule \(D_0\).} Set \(g:=f_1+kf_2\), so that
		\(D_0=\mathbb Fg\) and
		\[
		g=e_1+ke_2+ke_3-ke_4-ke_5-ke_6 .
		\]
		By Lemma~\ref{lem:induced-c-standard-basis},
		\[
		C_W(g)=\frac{\Theta}{\alpha-1}\,e_1
		+\frac{\Theta}{(\alpha-1)^2}\,(e_2+e_3-2e_6).
		\]
		If \(D_0\lhd A\), then \(C_W(g)=\lambda g\) for some
		\(\lambda\in\mathbb F\). The \(e_4\)-coordinate gives \(0=-\lambda k\),
		so \(\lambda=0\), and then the \(e_1\)-coordinate gives \(\Theta=0\).
		
		Conversely, assume \(\Theta=0\), so that \(C_W(g)=0\). Since
		\(sg=tg=1_Bg=0\), we have \(Bg=0\). Hence, for every \(b_0\in B\),
		\((cg,b_0)=(c,gb_0)=0\), so \(C_B(g)=0\). By
		Proposition~\ref{prop:c-stability-criterion}, \(D_0\lhd A\).
		
		\smallskip
		\textbf{The submodule \(D_1\).} Recall \(D_1=\mathbb Fd_2\) with
		\(d_2=e_4+e_5-e_6\). By Lemma~\ref{lem:induced-c-standard-basis},
		\[
		C_W(d_2)=\frac{\gamma}{2}\,e_2+\frac{\beta}{2}\,e_3
		-\frac{\psi}{\alpha}\,e_6 .
		\]
		If \(D_1\lhd A\), then \(C_W(d_2)\in\mathbb Fd_2\); since \(C_W(d_2)\)
		has zero \(e_4\)-coordinate, \(C_W(d_2)=0\), that is,
		\(\beta=\gamma=\psi=0\).
		
		Conversely, assume \(\beta=\gamma=\psi=0\). Then \(C_W(d_2)=0\).
		Moreover, the \(B\)-projections of \(p\), \(q\) and \(r\) vanish, so
		\(d_2=p+q-r\), and every entry of the Gram matrix
		\cite[Table~5]{gorshkov2020primitive} pairing \(p,q,r\) with
		\(ac,bc,r\) is a multiple of \(\beta\), \(\gamma\) or \(\psi\). Hence
		\((d_2,ac)=(d_2,bc)=(d_2,r)=0\), so \(C_B(d_2)=0\) by
		Lemma~\ref{lem:CB-criterion}, and \(D_1\lhd A\) by
		Proposition~\ref{prop:c-stability-criterion}.
		
		\smallskip
		\textbf{The submodule \(D_0\oplus D_1\).} Suppose that
		\(D:=D_0\oplus D_1=\operatorname{Span}_{\mathbb F}\{f_1,f_2\}\) is an
		ideal, and write \(C_W(f_2)=\lambda f_1+\mu f_2\). The \(e_1\)- and
		\(e_4\)-coordinates give \(\lambda=\mu=0\), so \(C_W(f_2)=0\) and
		\(\beta=\gamma=\psi=0\). In that case
		Lemma~\ref{lem:induced-c-standard-basis} gives
		\[
		C_W(f_1)=e_1+\frac{k}{2}\,e_2+\frac{k}{2}\,e_3-k\,e_6 .
		\]
		If \(C_W(f_1)=\lambda f_1+\mu f_2\), the \(e_1\)-coordinate gives
		\(\lambda=1\), and then the \(e_2\)-coordinate gives \(k/2=k\),
		contradicting \(k\neq0\). Hence \(D_0\oplus D_1\) is not an ideal.
	\end{proof}
	
	\begin{remark}\label{rem:D0-annihilator}
		If \(\Theta=0\), then \(Ag=0\). Indeed, \(ag=bg=(ab)g=cg=0\) by the
		proof above, and since \(g\in A_0(a)\cap A_0(b)\cap A_0(c)\), the
		Seress Lemma~\ref{lem:seress} gives \((xy)g=x(yg)=0\) for
		\(x\in\{a,b,c\}\) and \(y\in A\) with \(yg=0\). Applying this
		repeatedly to the basis of \(A\) shows that every basis element
		annihilates \(g\). Thus \(D_0\) is contained in the annihilator of
		\(A\) when \(\Theta=0\).
	\end{remark}

	\subsubsection{The case \(\dim L=1\)}
	\label{subsec:L-one}
	
	Assume \(\dim L=1\), so \(L=\mathbb F(xu_1+yu_2)\) with
	\([x:y]\in\mathbb P^1(\mathbb F)\), and the corresponding submodules are
	\(M_{[x:y]}\), \(D_0\oplus M_{[x:y]}\), \(D_1\oplus M_{[x:y]}\) and
	\(D_0\oplus D_1\oplus M_{[x:y]}\). Throughout, set
	\[
	u:=xu_1+yu_2,
	\qquad
	v:=xv_1+yv_2,
	\qquad
	h:=y(\zeta-1)-x,
	\]
	so that \(M_{[x:y]}=\operatorname{Span}_{\mathbb F}\{u,v\}\) and, in the
	basis \(\mathcal E\),
	\[
	\begin{aligned}
		u&=\tfrac{(\zeta+1)h}{4\zeta}\,e_2-\tfrac{(\zeta+1)x}{4}\,e_3
		-\zeta y\,e_4-y\,e_5+(x+y)\,e_6,\\
		v&=\tfrac{h}{4}\,e_2-\tfrac{x}{4}\,e_3+\tfrac{x+y}{\zeta+1}\,e_4
		+\tfrac{\zeta(x+y)}{\zeta+1}\,e_5-\tfrac{\zeta y}{\zeta+1}\,e_6 .
	\end{aligned}
	\]
	By Lemma~\ref{lem:induced-c-standard-basis}, only \(C_W(e_4)\) and
	\(C_W(e_5)\) have nonzero \(e_4\)- and \(e_5\)-coordinates; hence for
	\(w=\sum w_ie_i\in W\),
	\begin{equation}\label{eq:e4e5}
		\text{the \(e_4\)- and \(e_5\)-coordinates of \(C_W(w)\) are }
		\tfrac14(w_4-w_5)\ \text{and}\ -\tfrac14(w_4-w_5).
	\end{equation}
	
	\begin{proposition}\label{prop:L-one-projective-ideal}
		\(M_{[x:y]}\lhd A\) if and only if \(y(x+y)\neq0\) and
		\[
		\beta=-\frac{x^2}{4y(x+y)},
		\qquad
		\gamma=-\frac{h^2}{4\zeta y(x+y)},
		\qquad
		\psi=\frac{(\zeta+1)xh}{8\zeta y(x+y)}.
		\]
		In this case \(\Theta=\Sigma=0\).
	\end{proposition}
	
	\begin{proof}
		Suppose \(M_{[x:y]}\lhd A\), so \(C_W(u),C_W(v)\in M_{[x:y]}\). If
		\(y=0\), then \(M_{[x:y]}=\operatorname{Span}\{u_1,v_1\}\), and by
		\eqref{eq:e4e5} the \(e_4\)- and \(e_5\)-coordinates of
		\(C_W(v_1)\in\operatorname{Span}\{u_1,v_1\}\) give
		\((1-\zeta)(1+\zeta)=0\). If \(x+y=0\), the same comparison for
		\(C_W(u)\) gives \(\zeta^2=1\). Both contradict \(\zeta\neq\pm1\), so
		\(y(x+y)\neq0\).
		
		Set \(\kappa:=x/y\neq-1\), and replace \(u,v\) by \(u/y,v/y\). Writing
		\(C_W(u)=\lambda_1u+\mu_1v\) and \(C_W(v)=\lambda_2u+\mu_2v\),
		equation~\eqref{eq:e4e5} gives
		\[
		\lambda_1=\mu_2=\tfrac14,
		\qquad
		\mu_1=\frac{\zeta+1}{4(\kappa+1)},
		\qquad
		\lambda_2=\frac{\kappa+1}{4(\zeta+1)} .
		\]
		The remaining coordinates, computed with
		Lemma~\ref{lem:induced-c-standard-basis}, are equivalent to\footnote{The computer calculations for
			Propositions~\ref{prop:L-one-projective-ideal}--\ref{prop:L-one-D-ideal}
			can be found in
			\url{https://github.com/karwanabdalla-math/3-generated-axial-algebras-ideals/blob/main/check_Props_3_18-3_22.g}.}
		\[
		4(\kappa+1)\beta+\kappa^2=0,\quad
		4\zeta(\kappa+1)\gamma+(\zeta-1-\kappa)^2=0,\quad
		8\zeta(\kappa+1)\psi-\kappa(\zeta+1)(\zeta-1-\kappa)=0,
		\]
		which are the stated relations with \(\kappa=x/y\).
		
		Conversely, under the stated relations, the same computation gives
		\(C_W(M_{[x:y]})\subseteq M_{[x:y]}\), and
		Lemma~\ref{lem:CB-criterion} gives \(C_B(u)=C_B(v)=0\). Hence
		\(M_{[x:y]}\lhd A\) by Proposition~\ref{prop:c-stability-criterion}.
		Substituting the relations shows \(\Theta=\Sigma=0\).
	\end{proof}
	
	\begin{proposition}\label{prop:L-one-D1-ideal}
		\(D_1\oplus M_{[x:y]}\lhd A\) if and only if
		\begin{equation}\label{eq:D1M}
			\beta(\zeta+1)h+2\zeta\psi x=0
			\qquad\text{and}\qquad
			\gamma(\zeta+1)x+2\psi h=0 .
		\end{equation}
		In this case \(\Sigma=0\). If \(\beta=\gamma=\psi=0\), then
		\(D_1\oplus M_{[x:y]}\) is an ideal for every
		\([x:y]\in\mathbb P^1(\mathbb F)\).
	\end{proposition}
	
	\begin{proof}
		Let \(I:=\operatorname{Span}_{\mathbb F}\{f_2,u,v\}\). If \(I\lhd A\),
		then \(C_W(f_2)=\frac{\gamma}{2}e_2+\frac{\beta}{2}e_3
		-\frac{\psi}{\alpha}e_6\in I\). Comparing coordinates with those of
		\(f_2,u,v\) gives that \(x\) and \(h\) both annihilate each of the two
		expressions in~\eqref{eq:D1M}. Since \(x\) and \(h\) do not both
		vanish (if \(x=0\), then \(h=y(\zeta-1)\neq0\)), \eqref{eq:D1M}
		follows.
		
		Conversely, under~\eqref{eq:D1M}, substitution into
		Lemma~\ref{lem:induced-c-standard-basis} gives \(C_W(I)\subseteq I\),
		and Lemma~\ref{lem:CB-criterion} gives \(C_B(I)=0\). Hence
		\(I\lhd A\) by Proposition~\ref{prop:c-stability-criterion}.
		
		Finally, \eqref{eq:D1M} implies \(\Sigma=0\). If \(xh\neq0\),
		multiplying the two relations gives \(\beta\gamma(\zeta+1)^2=4\zeta\psi^2\),
		that is, \(\psi^2=\alpha\beta\gamma\). If \(x=0\), then \(h\neq0\) and
		\(\beta=\psi=0\); if \(h=0\), then \(x\neq0\) and \(\gamma=\psi=0\).
		
		In the variables \((x,h)\), the system~\eqref{eq:D1M} has coefficient
		matrix
		\(\begin{psmallmatrix}2\zeta\psi&\beta(\zeta+1)\\
			\gamma(\zeta+1)&2\psi\end{psmallmatrix}\),
		with determinant \(-4\zeta\Sigma\). Since \(h=y(\zeta-1)-x\) and
		\(\zeta\neq1\), the change of variables \((x,y)\mapsto(x,h)\) is
		invertible. Hence, if \(\Sigma=0\) and \((\beta,\gamma,\psi)\neq0\),
		then \eqref{eq:D1M} has a unique solution
		\([x:y]\in\mathbb P^1(\mathbb F)\).
	\end{proof}
	
	\begin{proposition}\label{prop:L-one-D0-ideal}
		\(D_0\oplus M_{[x:y]}\lhd A\) if and only if \(\Theta=0\) and
		\begin{equation}\label{eq:D0M}
			Q(x,y):=2\bigl((x+y)^2-\zeta^2y^2\bigr)\beta
			-2\zeta x(x+2y)\gamma
			-x(\zeta-1)h=0 .
		\end{equation}
	\end{proposition}
	
	\begin{proof}
		Let \(I:=\operatorname{Span}_{\mathbb F}\{g,u,v\}\) with
		\(g=f_1+kf_2\). If \(I\lhd A\), then \(C_W(g),C_W(u),C_W(v)\in I\);
		substituting the coordinates into
		Lemma~\ref{lem:induced-c-standard-basis} and solving the membership
		conditions gives \(\Theta=0\) and~\eqref{eq:D0M}.
		
		Conversely, assume \(\Theta=0\) and~\eqref{eq:D0M}. Then \(D_0\lhd A\)
		by Proposition~\ref{prop:L-zero-ideals}, so \(cg\in D_0\). Substitution
		gives \(C_W(u),C_W(v)\in I\), and Lemma~\ref{lem:CB-criterion} gives
		\(C_B(u)=C_B(v)=0\). Hence \(I\lhd A\) by
		Proposition~\ref{prop:c-stability-criterion}.
	\end{proof}
	
	\begin{remark}\label{rem:square-class}
		Assume \(\Theta=0\). Then \(Q\) is a binary quadratic form in
		\((x,y)\) that is never identically zero (since \(\zeta\neq\pm1\)),
		and its discriminant equals \(-64\zeta^2\Sigma=(8\zeta)^2(\psi^2-\alpha\beta\gamma)\)\footnote{The computer calculations can be found in
			\url{https://github.com/karwanabdalla-math/3-generated-axial-algebras-ideals/blob/main/check_Remark_3_21.g}.}. Consequently, the
		number of points \([x:y]\in\mathbb P^1(\mathbb F)\) for which
		\(D_0\oplus M_{[x:y]}\) is an ideal is
		\[
		\begin{cases}
			2, & \psi^2-\alpha\beta\gamma\neq0 \text{ is a square in } \mathbb F,\\
			0, & \psi^2-\alpha\beta\gamma \text{ is not a square in } \mathbb F,\\
			1, & \Sigma=0 .
		\end{cases}
		\]
		In particular, when \(\Theta=0\neq\Sigma\), the number of such ideals
		depends on the square class of \(\psi^2-\alpha\beta\gamma\) in \(\mathbb F\), and not
		only on the vanishing of \(\Theta\) and \(\Sigma\). An explicit example over \(\mathbb Q\) is given in
		Example~\ref{ex:square-class}.
		
		The quantity \(\psi^2-\alpha\beta\gamma\) also governs the isomorphism
		type of \(A\) when \(A\) is simple: by
		\cite[Theorem~2]{gorshkov2020primitive}, \(A\cong M_3(\mathbb F)^+\) if
		\(\psi^2-\alpha\beta\gamma\) is a square in \(\mathbb F\), and otherwise
		\(A\) is isomorphic to an algebra of Hermitian \(3\times3\) matrices over
		\(\mathbb F\bigl(\sqrt{\psi^2-\alpha\beta\gamma}\bigr)\). Thus the square
		class of \(\psi^2-\alpha\beta\gamma\) controls two different phenomena:
		the isomorphism type of \(A\) when \(\Theta\Sigma\neq0\), and the number
		of \(3\)-dimensional ideals in case \textup{(S3)} of
		Theorem~\ref{thm:main}. This shows that the dependence on the arithmetic
		of \(\mathbb F\) is intrinsic, and not an artefact of our method.
	\end{remark}
	
	\begin{proposition}\label{prop:L-one-D-ideal}
		\(D_0\oplus D_1\oplus M_{[x:y]}\lhd A\) if and only if
		\(M_{[x:y]}\lhd A\), that is, if and only if the conditions of
		Proposition~\ref{prop:L-one-projective-ideal} hold.
	\end{proposition}
	
	\begin{proof}
		Let \(I:=\operatorname{Span}_{\mathbb F}\{f_1,f_2,u,v\}\). If
		\(I\lhd A\), then comparing coordinates in
		\(C_W(f_1),C_W(f_2),C_W(u),C_W(v)\in I\), using
		Lemma~\ref{lem:induced-c-standard-basis}, first gives
		\(y(x+y)\neq0\) and then reduces to the three relations of
		Proposition~\ref{prop:L-one-projective-ideal}.
		
		Conversely, assume those relations. Then \(M_{[x:y]}\lhd A\) and
		\(\Theta=0\) by Proposition~\ref{prop:L-one-projective-ideal}, so
		\(D_0\lhd A\) by Proposition~\ref{prop:L-zero-ideals}. A direct
		substitution shows that~\eqref{eq:D1M} holds, so
		\(D_1\oplus M_{[x:y]}\lhd A\) by
		Proposition~\ref{prop:L-one-D1-ideal}. Hence
		\(I=D_0+(D_1\oplus M_{[x:y]})\) is a sum of ideals, and so an ideal.
	\end{proof}

	\subsubsection{The \(B\)-component of \(c\) on \(W\)}
	
	\begin{proposition}\label{prop:W-CB-system}
		One has \(C_B(W)=0\) if and only if either
		\[
		\beta=\gamma=\psi=0
		\tag{I}
		\]
		or
		\[
		\Theta=0
		\quad\text{and}\quad
		\Sigma=0 .
		\tag{II}
		\]
	\end{proposition}
	
	\begin{lemma}\label{lem:CB-Theta-zero}
		Let \(\Phi\colon W\to\mathbb F\) be the linear form
		\[
		\Phi\Bigl(\sum_{i=1}^6a_ie_i\Bigr)
		=8\zeta a_1+4\zeta(a_2+a_3)+2\zeta(a_4+a_5)+(\zeta+1)^2a_6 .
		\]
		If \(\Theta=0\), then
		\[
		C_B(w)=-\frac{2\zeta\,\Sigma}{(\zeta^2-1)^2}\,\Phi(w)\,1_B
		\qquad(w\in W).
		\]
	\end{lemma}
	\begin{proof}[Proof of Lemma~\ref{lem:CB-Theta-zero} and
		Proposition~\ref{prop:W-CB-system}]
		Let \(w\in W\) and \(b_0\in B\). By the Frobenius property,
		\((C_B(w),b_0)=(cw,b_0)=(w,cb_0)\), and since \(w\in W=B^\perp\),
		this equals \((w,\pi_W(cb_0))\). Moreover, \(ca=ac\), \(cb=bc\) and
		\(c(ab)=r\), so
		\[
		\pi_W(c\cdot B)=\operatorname{Span}_{\mathbb F}\{e_2,e_3,e_6\}.
		\]
		Since the form is nondegenerate on \(B\), it follows that
		\(C_B(W)=0\) if and only if
		\[
		(e_i,e_j)=0\qquad\text{for } i\in\{2,3,6\},\ 1\leq j\leq6 .
		\]
		These Gram entries are quadratic polynomials in \(\beta,\gamma,\psi\)
		with coefficients in \(\mathbb F(\zeta)\), and a direct computation
		shows that they span the same space as \(\Sigma\), \(\beta\Theta\),
		\(\gamma\Theta\) and \(\psi\Theta\)\footnote{The computer
			calculations can be found in
			\url{https://github.com/karwanabdalla-math/3-generated-axial-algebras-ideals/blob/main/check_Prop_3_23_Lemma_3_24.g}.}.
		Hence \(C_B(W)=0\) if and only if
		\(\Sigma=\beta\Theta=\gamma\Theta=\psi\Theta=0\). If \(\Theta\neq0\),
		this means \(\beta=\gamma=\psi=0\), which is {\rm(I)}; if
		\(\Theta=0\), it means \(\Sigma=0\), which is {\rm(II)}. This proves
		Proposition~\ref{prop:W-CB-system}.
		
		For Lemma~\ref{lem:CB-Theta-zero}, the Gram matrix of
		\(\{s,1_B,t\}\) in Proposition~\ref{prop:toric-basis-B} gives
		\[
		C_B(w)=4\bigl(w,\pi_W(ct)\bigr)\,s
		+\tfrac12\bigl(w,\pi_W(c1_B)\bigr)\,1_B
		+4\bigl(w,\pi_W(cs)\bigr)\,t
		\qquad(w\in W),
		\]
		and a direct computation of these three linear forms on \(W\), with
		\(\gamma=1-\alpha-\beta+2\psi\), gives the stated formula when
		\(\Theta=0\).
	\end{proof}
	
	\subsubsection{The case \(L=X\)}
	\label{subsec:L-X}
	
	If \(L=X\), then \(L\oplus\chi(L)=U\), and the corresponding submodules
	are \(U\), \(D_0\oplus U\), \(D_1\oplus U\) and \(W\).
	
	\begin{lemma}\label{lem:coordinate-equations-U}
		For \(w=\sum_{i=1}^6a_ie_i\in W\), set
		\(\ell(w):=4\zeta(a_2+a_3)+2\zeta(a_4+a_5)+(\zeta+1)^2a_6\). Then
		\(w\in U\) if and only if \(a_1=0\) and \(\ell(w)=0\). Moreover,
		\(D_1\oplus U=\{w\in W\mid a_1=0\}\) and \(D_0\oplus U=\ker\Phi\).
	\end{lemma}
	
	\begin{proof}
		Each of \(u_1,u_2,v_1,v_2\) has zero \(e_1\)-coordinate and lies in
		\(\ker\ell\); the two conditions are independent, so they cut out a
		\(4\)-dimensional space, which equals \(U\). The vector
		\(f_2=e_4+e_5-e_6\) also has zero \(e_1\)-coordinate, and
		\(\dim(D_1\oplus U)=5\), giving the second claim. Finally,
		\(\Phi(g)=8\zeta-k(\zeta-1)^2=0\) for \(g=f_1+kf_2\), since
		\(k(\zeta-1)^2=8\zeta\); as \(U\subseteq\ker\Phi\) and both spaces have
		dimension \(5\), \(D_0\oplus U=\ker\Phi\).
	\end{proof}
	
	\begin{proposition}\label{prop:L-X-U-not-ideal}
		\(U\) is not an ideal of \(A\).
	\end{proposition}
	
	\begin{proof}
		Suppose \(U\lhd A\). Then \(C_W(U)\subseteq U\), so the
		\(e_1\)-coordinates of \(C_W(u_2)\), \(C_W(v_2)\) and \(C_W(v_1)\)
		vanish. By Lemma~\ref{lem:induced-c-standard-basis}, these are
		\[
		\tfrac{\zeta-1}{8\zeta}\bigl(\beta(\zeta+1)-2\zeta\psi\bigr),
		\qquad
		\tfrac{\zeta-1}{8(\zeta+1)}\bigl(\beta(\zeta+1)-2\psi\bigr),
		\qquad
		-\tfrac18(\beta+\gamma-2\psi).
		\]
		Since \(\zeta\neq\pm1\), the first two give \(2\psi(\zeta-1)=0\), so
		\(\psi=0\) and \(\beta=0\), and then the third gives \(\gamma=0\).
		But for \(\beta=\gamma=\psi=0\), one computes
		\(\ell(C_W(u_2))=-\frac14(\zeta-1)^2(\zeta+1)\neq0\), so
		\(C_W(u_2)\notin U\), a contradiction.
	\end{proof}
	
	\begin{proposition}\label{prop:L-X-D1-U-ideal}
		\(D_1\oplus U\lhd A\) if and only if \(\beta=\gamma=\psi=0\).
	\end{proposition}
	
	\begin{proof}
		Let \(I:=D_1\oplus U=\{w\in W\mid a_1=0\}\). If \(I\lhd A\), the
		\(e_1\)-coordinates of \(C_W(u_2)\), \(C_W(v_2)\) and \(C_W(v_1)\)
		vanish, and the argument in the proof of
		Proposition~\ref{prop:L-X-U-not-ideal} gives \(\beta=\gamma=\psi=0\).
		
		Conversely, assume \(\beta=\gamma=\psi=0\). By
		Lemma~\ref{lem:induced-c-standard-basis}, the \(e_1\)-coordinate of
		\(C_W(e_i)\) is \(0\) for \(i\geq2\), so \(C_W(I)\subseteq I\). By
		Proposition~\ref{prop:W-CB-system}, \(C_B(W)=0\). Hence \(I\lhd A\)
		by Proposition~\ref{prop:c-stability-criterion}.
	\end{proof}
	
	\begin{proposition}\label{prop:L-X-D0-U-ideal}
		\(D_0\oplus U\lhd A\) if and only if \(\Theta=0\).
	\end{proposition}
	
	\begin{proof}
		Let \(I:=D_0\oplus U=\ker\Phi\). By
		Lemma~\ref{lem:induced-c-standard-basis}, for
		\(w=\sum_{i=1}^6a_ie_i\),
		\begin{equation}\label{eq:PhiCW}
			\Phi(C_W(w))=\tfrac12\Phi(w)
			+\Theta\Bigl(\tfrac{4\zeta}{\alpha-1}\,a_1+\zeta a_4+\zeta a_5\Bigr).
		\end{equation}
		If \(I\lhd A\), then \(C_W(v_1)\in I\), and since \(\Phi(v_1)=0\),
		\eqref{eq:PhiCW} gives \(0=\Phi(C_W(v_1))=\zeta\Theta\), so
		\(\Theta=0\).
		
		Conversely, if \(\Theta=0\), then \eqref{eq:PhiCW} gives
		\(C_W(I)\subseteq I\), and Lemma~\ref{lem:CB-Theta-zero} gives
		\(C_B(I)=0\). Hence \(I\lhd A\) by
		Proposition~\ref{prop:c-stability-criterion}.
	\end{proof}
	
	\begin{proposition}\label{prop:L-X-W-ideal}
		\(W\lhd A\) if and only if {\rm(I)} or {\rm(II)} of
		Proposition~\ref{prop:W-CB-system} holds.
	\end{proposition}
	
	\begin{proof}
		Since \(C_W(W)\subseteq W\) trivially,
		Proposition~\ref{prop:c-stability-criterion} gives \(W\lhd A\) if and
		only if \(C_B(W)=0\), and Proposition~\ref{prop:W-CB-system} applies.
	\end{proof}

	\begin{remark}\label{rem:L-X-radicals}
		By Lemma~\ref{lem:projection-c-onto-B}, \(c\in W\) if and only if
		\(c_B=0\), that is, if and only if \(\beta=\gamma=\psi=0\).
		\begin{enumerate}
			\item[(I)] If \(\beta=\gamma=\psi=0\), then \(c=e_1\in W\) and
			\(c\notin D_1\oplus U\). By
			Lemma~\ref{lem:c-stable-radical-criterion},
			\(D_1\oplus U\subseteq A^\perp\); since \(A^\perp\subseteq W\) and \(c\notin A^\perp\), the subspace
			\(A^\perp\) is a proper subspace of the \(6\)-dimensional space \(W\),
			so \(\dim A^\perp\leq5=\dim(D_1\oplus U)\), and hence
			\(A^\perp=D_1\oplus U\).
			\item[(II)] If \(\Theta=\Sigma=0\), then \((\beta,\gamma,\psi)\neq0\),
			since \(\beta=\gamma=\psi=0\) would give \(\Theta=\alpha-1\neq0\); hence
			\(c\notin W\). By
			Lemma~\ref{lem:c-stable-radical-criterion}, \(W\subseteq A^\perp\), and
			hence \(A^\perp=W\).
		\end{enumerate}
		These agree with \cite[Table~1, rows \(A_4\)--\(A_6\)]{bildanov2025three}.
	\end{remark}
	
	\begin{remark}\label{rem:W-sum}
		Assume {\rm(II)}, that is, \(\Theta=\Sigma=0\). Then \(W\) is the sum of
		two smaller ideals. Indeed, \(D_0\oplus U\lhd A\) by
		Proposition~\ref{prop:L-X-D0-U-ideal}. Moreover,
		\((\beta,\gamma,\psi)\neq0\) by Remark~\ref{rem:L-X-radicals}, so the system~\eqref{eq:D1M} has a unique solution
		\([x:y]\in\mathbb P^1(\mathbb F)\) by
		Proposition~\ref{prop:L-one-D1-ideal}, and
		\(D_1\oplus M_{[x:y]}\lhd A\) by Proposition~\ref{prop:L-one-D1-ideal}.
		Since \(D_1\not\subseteq D_0\oplus U\),
		\[
		W=(D_0\oplus U)+(D_1\oplus M_{[x:y]}).
		\]
		For example, if \(\psi=0\), then \((\beta,\gamma)=(1-\alpha,0)\) or
		\((0,1-\alpha)\), and the corresponding points are
		\([x:y]=[\zeta-1:1]\) and \([x:y]=[0:1]\), respectively.
	\end{remark}

	\subsection{Ideals not contained in \texorpdfstring{\(W\)}{W}}
	\label{subsec:ideals-outside-W}
	
	Set
	\[
	J:=\operatorname{Span}_{\mathbb F}\{a,b,ab,ac,bc,p,q,r\},
	\]
	a subspace of dimension \(8\).
	
	\begin{proposition}\label{prop:ideals-outside-W}
		Let \(I\) be a proper ideal of \(A\). Then either \(I\subseteq W\), or
		\(I=J\). Moreover, \(J\lhd A\) if and only if \(\beta=\gamma=\psi=0\).
		In particular, \(J\) is the only proper ideal that can fail to be
		contained in \(W\).
	\end{proposition}
	
	\begin{proof}
		Since \(I\cap B\) is an ideal of the simple algebra \(B\), either
		\(I\cap B=0\) or \(B\subseteq I\).
		
		\smallskip
		\textbf{Case \(I\cap B=0\).} Since \(BB\subseteq B\) and
		\(BW\subseteq W\), the projections \(\pi_B\) and \(\pi_W\) are
		\(B\)-module homomorphisms. As \(I\cap B=0\), the map \(\pi_W|_I\) is
		injective, so \(I\cong\pi_W(I)\) as \(B\)-modules. By
		Proposition~\ref{thm:1B-eigenspace-decomposition}, \(\ad_{1_B}\) is
		diagonalizable on \(I\) with eigenvalues in \(\{0,\frac12,1\}\), and
		\(\dim I_1(1_B)\leq\dim W_1(1_B)=1\). Since \(1_B\) acts as the
		identity on \(B\), \(B\)-linearity gives
		\(\pi_B(I_0(1_B))=\pi_B(I_{\frac12}(1_B))=0\), so
		\(\pi_B(I)=\pi_B(I_1(1_B))\) has dimension at most \(1\). But
		\(\pi_B(I)\) is a \(B\)-submodule of \(B\), that is, an ideal of \(B\),
		so \(\pi_B(I)=0\) and \(I\subseteq\ker\pi_B=W\).
		
		\smallskip
		\textbf{Case \(B\subseteq I\).} Then \(a,b,ab\in I\), hence
		\(ac,bc,r\in I\), and then \(p=a(bc)\) and \(q=b(ac)\) lie in \(I\).
		Thus \(J\subseteq I\), and since \(I\) is proper and \(\dim J=8\),
		\(I=J\).
		
		\smallskip
		\textbf{When \(J\) is an ideal.} If \(J\lhd A\), then \(J\) contains
		\[
		c(bc)=\tfrac{\beta}{2}c+\tfrac12bc,
		\qquad
		c(ac)=\tfrac{\gamma}{2}c+\tfrac12ac,
		\qquad
		cr=\tfrac{\psi}{2}c+\tfrac12r
		\]
		\cite[Table~1]{gorshkov2020primitive}; since \(c\notin J\), this gives
		\(\beta=\gamma=\psi=0\). Conversely, assume \(\beta=\gamma=\psi=0\).
		Then the \(B\)-projections of \(ac,bc,p,q,r\) vanish
		\cite[Table~5]{gorshkov2020primitive}, so
		\(K:=D_1\oplus U=\operatorname{Span}_{\mathbb F}\{bc,ac,p,q,r\}\) by
		Lemma~\ref{lem:coordinate-equations-U}, and \(K\lhd A\) by
		Proposition~\ref{prop:L-X-D1-U-ideal}. Hence \(J=B\oplus K\) and
		\(W=D_0\oplus K\). Since \(BD_0=0\) and \(BK\subseteq K\), we have
		\(BW\subseteq K\), and therefore
		\[
		AJ=(B+W)(B+K)\subseteq BB+BK+BW+WK\subseteq B+K=J .
		\]
		Thus \(J\lhd A\).
	\end{proof}
	
	\subsection{Classification of ideals by type}
	\label{subsec:complete-ideal-classification}
	
	We now collect the preceding results. Theorem~\ref{thm:complete-ideal-classification}
	lists every type of ideal that can occur, together with the condition
	under which it occurs; which types occur \emph{together}, for a given
	algebra \(A\), is determined in Theorem~\ref{thm:main}. Recall that \(\zeta\in\mathbb F\)
	after extension of scalars (Remark~\ref{rem:splitting}), and that
	\(h=y(\zeta-1)-x\) and \(Q(x,y)\) are as in
	Section~\ref{subsec:ideals-in-W}.
	
	\begin{theorem}\label{thm:complete-ideal-classification}
		\label{thm:global-ideal-classification}
		Under Assumption~\ref{ass:H1}, and with \(\zeta\in\mathbb F\) as in
		Remark~\ref{rem:splitting}, the nonzero proper ideals of \(A\) are
		exactly the following, each occurring precisely under the stated
		condition:
		\[
		\renewcommand{\arraystretch}{1.25}
		\begin{array}{lcl}
			\text{ideal} & \dim & \text{condition}\\ \hline
			D_0 & 1 & \Theta=0\\
			D_1 & 1 & \beta=\gamma=\psi=0\\
			M_{[x:y]} & 2 & \text{the relations of
				Proposition~\ref{prop:L-one-projective-ideal}}\\
			D_0\oplus M_{[x:y]} & 3 & \Theta=0\ \text{and}\ Q(x,y)=0\\
			D_1\oplus M_{[x:y]} & 3 & \text{the relations~\eqref{eq:D1M}}\\
			D_0\oplus D_1\oplus M_{[x:y]} & 4 & \text{the relations of
				Proposition~\ref{prop:L-one-projective-ideal}}\\
			D_0\oplus U & 5 & \Theta=0\\
			D_1\oplus U & 5 & \beta=\gamma=\psi=0\\
			W & 6 & \beta=\gamma=\psi=0,\ \text{or}\ \Theta=\Sigma=0\\
			J & 8 & \beta=\gamma=\psi=0
		\end{array}
		\]
		The \(B\)-submodules \(D_0\oplus D_1\) and \(U\) are never ideals.
		In particular, the dimensions of nonzero proper ideals lie in
		\(\{1,2,3,4,5,6,8\}\); there is no \(7\)-dimensional ideal, and
		\(J\) is the only proper ideal not contained in \(W\).
	\end{theorem}
	
	\begin{proof}
		By Proposition~\ref{prop:ideals-outside-W}, a proper ideal is either
		\(J\), which is an ideal exactly when \(\beta=\gamma=\psi=0\), or is
		contained in \(W\). An ideal contained in \(W\) is a \(B\)-submodule,
		hence of the form \(I_0\oplus I_1\oplus L\oplus\chi(L)\) by
		Theorem~\ref{thm:complete-B-submodule-classification}. The cases
		\(L=0\), \(\dim L=1\) and \(L=X\) are settled by
		Proposition~\ref{prop:L-zero-ideals}, by
		Propositions~\ref{prop:L-one-projective-ideal}--\ref{prop:L-one-D-ideal},
		and by
		Propositions~\ref{prop:L-X-U-not-ideal}--\ref{prop:L-X-W-ideal},
		respectively. These cases exhaust all \(L\leq X\).
	\end{proof}

	\begin{corollary}\label{cor:blocks}
		Every block \(I_x\), \(x\in\{a,b,c\}\), contains \(R(A)\). Consequently,
		every ideal of \(A\) is either contained in \(R(A)\) or contains
		\(R(A)\).
	\end{corollary}
	\begin{proof}
		If \((\beta,\gamma,\psi)\neq0\), then \(J\) is not an ideal, and
		\(c\notin W\) by Remark~\ref{rem:L-X-radicals}. Hence, by
		Proposition~\ref{prop:ideals-outside-W}, no proper ideal contains
		\(a\), \(b\) or \(c\), so \(I_x=A\) for every \(x\in\{a,b,c\}\).
		
		If \(\beta=\gamma=\psi=0\), then \(\Theta=\alpha-1\neq0\), and by
		Theorem~\ref{thm:complete-ideal-classification} the ideals properly
		contained in \(W\) are \(D_1\), \(D_1\oplus M_{[x:y]}\) and
		\(D_1\oplus U\), all of which have zero \(e_1\)-coordinate. Since
		\(c=e_1\in W\lhd A\), we get \(I_c=W\), and \(I_a=I_b=J\) by
		Proposition~\ref{prop:ideals-outside-W}. Both contain
		\(R(A)=A^\perp=D_1\oplus U\) by Remark~\ref{rem:L-X-radicals}.
		
		The second statement now follows from Lemma~\ref{lem:comparable}.
	\end{proof}

	\section{The main theorem}\label{sec:main-theorem}
	
	Throughout this section, Assumption~\ref{ass:H1} holds, and, except in
	Proposition~\ref{rem:descent}, \(\zeta\in\mathbb F\)
	(Remark~\ref{rem:splitting}). We describe, for
	each algebra \(A\), its complete lattice of ideals. The answer depends
	only on the vanishing of \(\Theta\) and \(\Sigma\), together with one
	further degeneration and one arithmetic invariant.
	
	\subsection{Intrinsic form of the conditions}\label{subsec:intrinsic}
	
	Recall \(N=(1_B,c)\) from Remark~\ref{rem:cB-toric}, and set
	\[
	P:=(s,c)(t,c).
	\]
	Both \(N\) and \(P\) are unchanged when \((s,t)\) is replaced by
	\((\lambda s,\lambda^{-1}t)\), so they do not depend on the
	normalization of the toric basis.
	
	\begin{lemma}\label{lem:intrinsic}
		One has
		\[
		\Theta=(\alpha-1)(1-N),
		\qquad
		\Sigma=\tfrac14\,\alpha(\alpha-1)\,(16P-N^2),
		\qquad
		c_B^2=N\,c_B+\bigl(4P-\tfrac14N^2\bigr)1_B .
		\]
		Consequently, \(\Theta=0\) if and only if \((1_B,c)=1\);
		\(\Sigma=0\) if and only if \(c_B^2=N\,c_B\); and
		\(\Theta=\Sigma=0\) if and only if \(c_B\) is a primitive idempotent
		of \(B\), that is, \(c_B=d_\xi\) for some \(\xi\in\mathbb F^\times\).
	\end{lemma}
	
	\begin{proof}
		The first identity is Remark~\ref{rem:cB-toric}. By the same remark,
		\(c_B=4(t,c)\,s+\frac12N\,1_B+4(s,c)\,t\); squaring with
		\(s^2=t^2=0\) and \(st=\frac18\,1_B\) gives the third identity. The
		second is a direct computation. If \(\Theta=\Sigma=0\), then \(N=1\)
		and \(16P=1\), so \(c_B^2=c_B\) and \((1_B,c_B)=(1_B,c)=1\); since
		\((1_B,0)=0\) and \((1_B,1_B)=2\), the idempotent \(c_B\) is neither
		\(0\) nor \(1_B\), and is therefore primitive. Conversely, if
		\(c_B=d_\xi\), then \(N=(1_B,d_\xi)=1\) and \(c_B^2=c_B=Nc_B\), so
		\(\Theta=\Sigma=0\).
	\end{proof}
	
	\begin{lemma}\label{lem:torus-param}
		If \(\Theta=\Sigma=0\) and \(c_B=d_\xi\), then the relations of
		Proposition~\ref{prop:L-one-projective-ideal} hold at
		\[
		[x:y]=[-(1+\zeta\xi):1],
		\]
		and \(y(x+y)=-\zeta\xi\neq0\).
	\end{lemma}
	
	\begin{proof}
		Since \(a=d_1\), \(b=d_{\zeta^{-1}}\) and \((d_\eta,d_{\eta'})
		=(\eta+\eta')^2/(4\eta\eta')\), we get
		\(\gamma=(a,c_B)=(d_1,d_\xi)\) and \(\beta=(b,c_B)=(d_{\zeta^{-1}},d_\xi)\),
		while \(\psi=\frac12(\beta+\gamma+\alpha-1)\) because \(\Theta=0\).
		Substituting these values, a direct computation verifies the three
		relations at the stated point.\footnote{The computer calculations for Lemmas~\ref{lem:intrinsic}
			and~\ref{lem:torus-param} and Example~\ref{ex:worked} can be found in
			\url{https://github.com/karwanabdalla-math/3-generated-axial-algebras-ideals/blob/main/check_Section_4.g}.}
	\end{proof}
	
	In the coordinates \((N,P)\), the locus \(\Theta=0\) is the line
	\(N=1\), and the locus \(\Sigma=0\) is the parabola \(16P=N^2\); they
	meet transversally at \((N,P)=(1,\frac1{16})\).
	
	\subsection{The lattice of ideals}\label{subsec:lattice}
	Theorem~\ref{thm:complete-ideal-classification} describes the possible
	types of ideals one at a time. We now combine these conditions: for each
	algebra \(A\), the following theorem lists exactly which types occur
	together, and so gives the lattice of ideals of \(A\).
	
	\begin{theorem}\label{thm:main}
		Exactly one of the following holds, and the nonzero proper ideals of
		\(A\) are as stated.
		\begin{enumerate}
			\item[\textup{(S0)}] \(\Theta\neq0\) and \(\Sigma\neq0\). Then \(A\)
			is simple.
			\item[\textup{(S1)}] \(\Sigma=0\), \(\Theta\neq0\), and
			\((\beta,\gamma,\psi)\neq0\). Then \(A\) has a unique nonzero proper
			ideal, namely \(A^\perp=D_1\oplus M_{[x_0:y_0]}\), of dimension \(3\),
			where \([x_0:y_0]\) is the unique solution of~\eqref{eq:D1M}.
			\item[\textup{(S2)}] \(\beta=\gamma=\psi=0\). Then the nonzero proper
			ideals are
			\[
			D_1\ (1),\qquad D_1\oplus M_{[x:y]}\ (3)\ \text{for every }
			[x:y]\in\mathbb P^1(\mathbb F),\qquad A^\perp=D_1\oplus U\ (5),
			\qquad W\ (6),\qquad J\ (8),
			\]
			and \(A/A^\perp\cong\mathbb F\oplus B\).
			\item[\textup{(S3)}] \(\Theta=0\) and \(\Sigma\neq0\). Then the
			nonzero proper ideals are
			\[
			D_0\ (1),\qquad D_0\oplus M_{[x:y]}\ (3)\ \text{for each root }
			[x:y]\ \text{of }Q,\qquad A^\perp=D_0\oplus U\ (5),
			\]
			and there are two such roots if \(\psi^2-\alpha\beta\gamma\) is a square in
			\(\mathbb F\), and none otherwise.
			\item[\textup{(S4)}] \(\Theta=\Sigma=0\). Then \(c_B=d_\xi\) for some
			\(\xi\in\mathbb F^\times\), and with \([x_0:y_0]=[-(1+\zeta\xi):1]\)
			and \(M:=M_{[x_0:y_0]}\), the nonzero proper ideals are exactly the
			seven ideals
			\[
			D_0\ (1),\quad M\ (2),\quad D_0\oplus M\ (3),\quad D_1\oplus M\ (3),
			\quad D_0\oplus D_1\oplus M\ (4),\quad D_0\oplus U\ (5),
			\quad A^\perp=W\ (6),
			\]
			and \(A/A^\perp\cong B\).
		\end{enumerate}
		In every case, each ideal of \(A\) is either contained in \(A^\perp\)
		or properly contains it; a proper ideal properly containing
		\(A^\perp\) exists only in case \textup{(S2)}, namely \(W\) and \(J\).

	\end{theorem}
	
	\begin{proof}
		The five cases are mutually exclusive and exhaustive, since
		\(\beta=\gamma=\psi=0\) implies \(\Sigma=0\) and
		\(\Theta=\alpha-1\neq0\). We determine, for each case, which entries of
		Theorem~\ref{thm:complete-ideal-classification} occur. Recall that the
		conditions for \(M_{[x:y]}\) and for \(D_0\oplus D_1\oplus M_{[x:y]}\)
		imply \(\Theta=\Sigma=0\) (Proposition~\ref{prop:L-one-projective-ideal}),
		and those for \(D_1\oplus M_{[x:y]}\) imply \(\Sigma=0\)
		(Proposition~\ref{prop:L-one-D1-ideal}).
		
		(S0) No condition in the table holds, and \(A\) is simple by
		Proposition~\ref{prop:simplicity}.
		
		(S1) Only the condition for \(D_1\oplus M_{[x:y]}\) can hold. Since \(\Sigma=0\) and \((\beta,\gamma,\psi)\neq0\), the
		system~\eqref{eq:D1M} has a unique solution \([x_0:y_0]\) by
		Proposition~\ref{prop:L-one-D1-ideal}. This is
		therefore the unique nonzero proper ideal, and it equals \(A^\perp\),
		which is nonzero by Proposition~\ref{prop:simplicity}.
		
		(S2) Here \(\Theta\neq0\) and \(\Sigma=0\), so the occurring entries
		are \(D_1\), \(D_1\oplus M_{[x:y]}\) (for every \([x:y]\), by
		Proposition~\ref{prop:L-one-D1-ideal}), \(D_1\oplus U\), \(W\) and
		\(J\). By Remark~\ref{rem:L-X-radicals}, \(A^\perp=D_1\oplus U\). Since
		\(c=e_1\) and \(c\cdot B\subseteq D_1\oplus U\), the classes of \(B\) and
		\(c\) span \(A/A^\perp\) and multiply as \(B\oplus\mathbb F\).
		
		(S3) Only the entries depending on \(\Theta\) alone occur, together
		with \(D_0\oplus M_{[x:y]}\) for the roots of \(Q\), whose number is
		given by Remark~\ref{rem:square-class}. Since \(\Sigma\neq0\), \(W\) is not an ideal, so the largest proper
		ideal in this list is \(D_0\oplus U\), of dimension \(5\). By
		Corollary~\ref{cor:blocks}, every proper ideal lies in \(A^\perp\),
		and \(A^\perp\) is itself a proper ideal; hence
		\(A^\perp=D_0\oplus U\).
		
		(S4) By Lemma~\ref{lem:intrinsic}, \(c_B=d_\xi\), and by
		Lemma~\ref{lem:torus-param} and
		Proposition~\ref{prop:L-one-projective-ideal}, \(M\lhd A\). By
		Remark~\ref{rem:W-sum}, the solution of~\eqref{eq:D1M} is unique, and
		since the conditions for \(M_{[x:y]}\) imply~\eqref{eq:D1M}, it is
		\([x_0:y_0]\). Since \(D_0\) and \(M\) are ideals, so is \(D_0\oplus M=D_0+M\); hence
		\(Q(x_0,y_0)=0\) by Proposition~\ref{prop:L-one-D0-ideal}, and by
		Remark~\ref{rem:square-class}, \([x_0:y_0]\) is the only root of \(Q\). Together with \(D_0\),
		\(D_0\oplus U\) and \(W\), this gives the seven ideals. By
		Remark~\ref{rem:L-X-radicals}, \(A^\perp=W\), and \(A/W\cong B\)
		because \(A=B\oplus W\).
		
		The final statement is Corollary~\ref{cor:blocks}.
	\end{proof}
	
\begin{figure}[ht]
		\centering
		\begin{minipage}[b]{0.48\textwidth}
			\centering
			\begin{tikzpicture}[x=1.3cm,y=0.95cm,every node/.style={inner sep=2pt,font=\small}]
				\node (A)   at (0,8)   {\(A\)};
				\node (W)   at (0,7)   {\(W=A^\perp\)};
				\node (DU)  at (1,6)   {\(D_0\oplus U\)};
				\node (DDM) at (-1,5)  {\(D_0\oplus D_1\oplus M\)};
				\node (D0M) at (0,4)   {\(D_0\oplus M\)};
				\node (D1M) at (-2,4)  {\(D_1\oplus M\)};
				\node (D0)  at (1,2)   {\(D_0\)};
				\node (M)   at (-1,2)  {\(M\)};
				\node (Z)   at (0,1)   {\(0\)};
				\draw (Z)--(D0) (Z)--(M);
				\draw (D0)--(D0M) (M)--(D0M) (M)--(D1M);
				\draw (D0M)--(DDM) (D1M)--(DDM) (D0M)--(DU);
				\draw (DDM)--(W) (DU)--(W) (W)--(A);
			\end{tikzpicture}
			
			\smallskip
			\textup{(S4)}
		\end{minipage}\hfill
		\begin{minipage}[b]{0.48\textwidth}
			\centering
			\begin{tikzpicture}[x=1.3cm,y=0.95cm,every node/.style={inner sep=2pt,font=\small}]
				\node (A)  at (0,8)      {\(A\)};
				\node (W)  at (-1,6.5)   {\(W\)};
				\node (J)  at (1,7)      {\(J\)};
				\node (R)  at (0,5.5)    {\(A^\perp=D_1\oplus U\)};
				\node (M1) at (-1.4,3.5) {\(D_1\oplus M_{[x:y]}\)};
				\node (Md) at (0,3.5)    {\(\cdots\)};
				\node (M2) at (1.4,3.5)  {\(D_1\oplus M_{[x':y']}\)};
				\node (D1) at (0,2)      {\(D_1\)};
				\node (Z)  at (0,1)      {\(0\)};
				\draw (Z)--(D1) (D1)--(M1) (D1)--(M2) (M1)--(R) (M2)--(R);
				\draw (R)--(W) (R)--(J) (W)--(A) (J)--(A);
			\end{tikzpicture}
			
			\smallskip
			\textup{(S2)}
		\end{minipage}
		\caption{The lattices of ideals in cases \textup{(S4)} and \textup{(S2)}
			of Theorem~\ref{thm:main}. In case \textup{(S4)},
			\(M=M_{[x_0:y_0]}\). In case \textup{(S2)}, the ideals
			\(D_1\oplus M_{[x:y]}\) form a family indexed by
			\([x:y]\in\mathbb P^1(\mathbb F)\), and \(W/A^\perp\cong\mathbb F\),
			\(J/A^\perp\cong B\).}
		\label{fig:lattices}
	\end{figure}
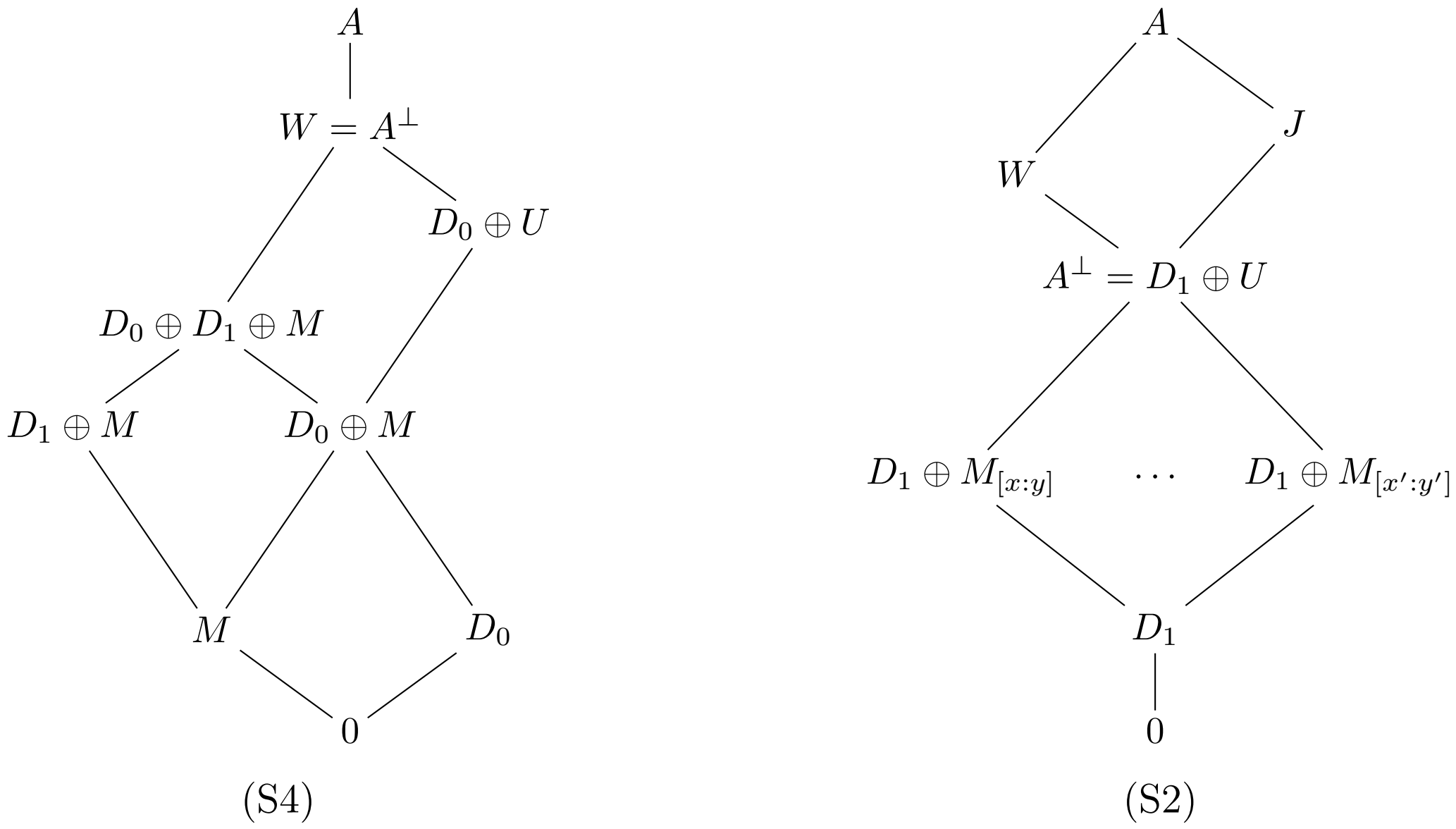

	Figure~\ref{fig:lattices} shows the lattices of ideals in cases
	\textup{(S4)} and \textup{(S2)}.
	
	\subsubsection{On the coordinates \([x:y]\)}
	
	The point \([x:y]\in\mathbb P^1(\mathbb F)\) labelling the submodule
	\(M_{[x:y]}\) has no intrinsic meaning in general: it is a coordinate of
	the line \(L=M_{[x:y]}\cap X\) of \(X=\operatorname{im}\omega\) with respect
	to the basis \(u_1,u_2\), which depends on the normalization \(a=d_1\),
	\(b=d_{\zeta^{-1}}\). What is intrinsic is the ideal itself, equivalently
	the line \(L\leq X\). Only in case \textup{(S4)} is the point determined by
	a canonical datum: by Lemma~\ref{lem:torus-param}, it is
	\([x_0:y_0]=[-(1+\zeta\xi):1]\), where \(c_B=d_\xi\) is the primitive
	idempotent of \(B\) given by the \(B\)-component of \(c\). In the other
	cases, \([x:y]\) is simply a solution of an equation: the unique solution
	of~\eqref{eq:D1M} in case \textup{(S1)}, the roots of \(Q\) in case
	\textup{(S3)}, and an arbitrary point in case \textup{(S2)}, where the
	family of ideals \(D_1\oplus M_{[x:y]}\) is canonically indexed by the
	projective line \(\mathbb P(X)\) rather than by \(\mathbb P^1(\mathbb F)\)
	with its coordinates.
	
	\subsection{Comparison with the literature}\label{subsec:comparison}
	
	Over a quadratically closed field, Bildanov and Gorshkov
	\cite[Table~1 and Theorem~2.1]{bildanov2025three} determined the radical
	\(R(A)=A^\perp\) and the semisimple quotient \(A/R(A)\). Their results
	agree with Theorem~\ref{thm:main} on every case covered by
	Assumption~\ref{ass:H1}:
	The comparison is summarised in
	Table~\ref{tab:toric-radical}.
	
	\begin{table}[htbp]
		\centering
		\renewcommand{\arraystretch}{1.2}
		\caption{The radical and semisimple quotient in the
			toric cases, compared with the classification of
			Bildanov and Gorshkov.}
		\label{tab:toric-radical}
		\begin{tabular}{lcccc}
			\hline
			case & $A^\perp$ & $\dim A^\perp$ & $A/A^\perp$
			& row of \cite[Table~1]{bildanov2025three} \\ \hline
			\textup{(S0)} & $0$ & $0$ & $A$ & --- \\
			\textup{(S1)} & $D_1\oplus M_{[x_0:y_0]}$ & $3$ & $H(M_3(\mathbb F),j)^{*}$ & $A_8,\ A_9$ \\
			\textup{(S2)} & $D_1\oplus U$ & $5$ & $\mathbb F\oplus B$ & $A_6$ \\
			\textup{(S3)} & $D_0\oplus U$ & $5$ & $M_2(\mathbb F)^{+\,*}$ & $A_7$ \\
			\textup{(S4)} & $W$ & $6$ & $B$ & $A_4,\ A_5$ \\
			\hline
		\end{tabular}
	\end{table}
	
	The quotients marked \({}^{*}\) are taken from
	\cite[Theorem~2.1]{bildanov2025three}, over a quadratically closed field;
	those in cases (S2) and (S4) are given by Theorem~\ref{thm:main}, over
	every field. In case (S2), the ideals of \(A\) containing \(A^\perp\)
	correspond to the ideals of \(A/A^\perp\cong\mathbb F\oplus B\), namely
	\(0\), \(\mathbb F\), \(B\) and \(\mathbb F\oplus B\), since \(B\) is simple;
	they are \(A^\perp\), \(W\), \(J\) and \(A\), with \(W/A^\perp\cong\mathbb F\)
	and \(J/A^\perp=(B\oplus A^\perp)/A^\perp\cong B\). This explains why
	\(W\) and \(J\) are the only proper ideals properly containing \(A^\perp\).
	
	Here the rows of \cite{bildanov2025three} are stated up to permutation
	of \(a,b,c\).\footnote{In row \(A_6\) of \cite[Table~1]{bildanov2025three}, the basis of the radical is listed as six elements
		\(ab,\,bc,\,ac,\,a(bc),\,b(ac),\,c(ab)\). This is inconsistent with the same row, where
		\(\dim(A/R(A))=4\), so \(\dim R(A)=5\). Moreover, \((a,ac)=(a^2,c)=\gamma\neq 0\), so
		\(ac\notin R(A)\). Removing \(ac\) leaves the five-element basis
		\(ab,\,bc,\,a(bc),\,b(ac),\,c(ab)\), which agrees with \cite[Table~6]{gorshkov2020primitive}
		and with Theorem~\ref{thm:main} (S2).}
	Our contribution is the description of the whole lattice of ideals. It
	contains ideals strictly inside \(A^\perp\), including the family
	\(D_1\oplus M_{[x:y]}\) indexed by \(\mathbb P^1(\mathbb F)\) in case
	(S2), and the ideals \(W\) and \(J\) above \(A^\perp\). Moreover, the number of
	ideals in case (S3) depends on the square class of
	\(\psi^2-\alpha\beta\gamma\) in \(\mathbb F\), a phenomenon not visible
	over a quadratically closed field; see Example~\ref{ex:square-class}.
	
	\begin{example}\label{ex:worked}
		Let \(\mathbb F=\mathbb Q\) and \(\zeta=2\), so \(\alpha=\frac98\), and
		take \([x_0:y_0]=[-2:1]\), that is, \(\xi=\frac12\). The relations of
		Proposition~\ref{prop:L-one-projective-ideal} give
		\[
		\beta=1,\qquad \gamma=\psi=\tfrac98,
		\]
		and one checks \(\Theta=\Sigma=0\). By Theorem~\ref{thm:main}(S4),
		\(A\) has exactly seven nonzero proper ideals, of dimensions
		\(1,2,3,3,4,5,6\). In particular, \(4\)-dimensional ideals occur.
	\end{example}

	\begin{example}\label{ex:square-class}
		Let \(\mathbb F=\mathbb Q\) and \(\zeta=3\), so \(\alpha=\frac43\), and
		take
		\[
		\beta=\tfrac15,
		\qquad
		\psi=\tfrac17,
		\qquad
		\gamma=1-\alpha-\beta+2\psi=-\tfrac{26}{105},
		\]
		so that \(\Theta=0\). Then
		\[
		\psi^2-\alpha\beta\gamma=\frac{953}{11025}=\frac{953}{105^2},
		\]
		and since \(953\) is prime, this is not a square in \(\mathbb Q\). By
		Remark~\ref{rem:square-class}, \(Q\) has no root in
		\(\mathbb P^1(\mathbb Q)\), so the nonzero proper ideals of \(A\) are
		only \(D_0\) and \(D_0\oplus U=A^\perp\). Over
		\(\mathbb Q(\sqrt{953})\), however, \(Q\) has the two roots
		\[
		[x:y]=\Bigl[\tfrac{1\pm\sqrt{953}}{34}:1\Bigr],
		\]
		and \(A\otimes_{\mathbb Q}\mathbb Q(\sqrt{953})\) has, in addition, the
		two ideals \(D_0\oplus M_{[x:y]}\) of dimension \(3\). Thus the lattice
		of ideals of \(A\) depends on the field, and not only on the
		vanishing of \(\Theta\) and \(\Sigma\). \footnote{These numbers are verified in
			\url{https://github.com/karwanabdalla-math/3-generated-axial-algebras-ideals/blob/main/check_Remark_3_21.g}.}
	\end{example}

	\begin{proposition}\label{rem:descent}
		Suppose \(\zeta\notin\mathbb F\), let \(\mathbb F'=\mathbb F(\zeta)\), and
		let \(\sigma\) be the nontrivial automorphism of \(\mathbb F'/\mathbb F\),
		so that \(\sigma(\zeta)=\zeta^{-1}\). The ideals of \(A\) are the ideals of
		\(A'=A\otimes_{\mathbb F}\mathbb F'\) that are stable under \(\sigma\), and:
		\begin{enumerate}
			\item[\textup{(a)}] in cases \textup{(S0)}, \textup{(S1)} and
			\textup{(S4)}, all ideals of \(A'\) are defined over \(\mathbb F\);
			\item[\textup{(b)}] in case \textup{(S2)}, the ideals
			\(D_1\oplus M_{[x:y]}\) defined over \(\mathbb F\) form a family indexed
			by \(\mathbb P^1(\mathbb F)\);
			\item[\textup{(c)}] in case \textup{(S3)}, the number of ideals
			\(D_0\oplus M_{[x:y]}\) defined over \(\mathbb F\) is \(2\) if
			\(\psi^2-\alpha\beta\gamma\) is a square in \(\mathbb F\), and \(0\)
			otherwise.
		\end{enumerate}
		In particular, Theorem~\ref{thm:main} holds over \(\mathbb F\) without
		the assumption \(\zeta\in\mathbb F\), with the family in case
		\textup{(S2)} indexed by \(\mathbb P^1(\mathbb F)\).
	\end{proposition}
	
	\begin{proof}
		The first statement is Galois descent: an \(\mathbb F'\)-subspace of \(A'\)
		is of the form \(I\otimes_{\mathbb F}\mathbb F'\) for a subspace
		\(I\leq A\) if and only if it is \(\sigma\)-stable. Since \(1_B\in B\) and
		\(W=B^\perp\) are defined over \(\mathbb F\), so are \(D_0\), \(D_1\),
		\(U\), \(W\) and \(J\); hence \(\sigma\) permutes the ideals of each type
		in Theorem~\ref{thm:main}, and fixes every ideal that is the only one of
		its type. This proves~(a).
		
		Since \(a=d_1\) and \(b=d_{\zeta^{-1}}\) are fixed by \(\sigma\), we have
		\(s+t=a-\frac12 1_B\) and \((\zeta^{-1}-1)s+(\zeta-1)t=b-a\); applying
		\(\sigma\) and using \(\zeta\neq\pm1\), we obtain \(\sigma(s)=t\) and
		\(\sigma(t)=s\). As \(\sigma\) is a semilinear ring automorphism of \(A'\),
		it follows that \(\sigma\circ\omega=\chi\circ\sigma\) on \(W'=W\otimes\mathbb F'\),
		so \(\sigma(X)=Y\) and \(\sigma(Y)=X\). Hence
		\[
		\phi:=4\,\omega\circ\sigma|_X\colon X\to X
		\]
		is a \(\sigma\)-semilinear map, and
		\(\phi^2=16\,\omega\chi\,\sigma^2|_X=\mathrm{id}_X\) because
		\(\omega\chi=\frac1{16}\) on \(X\). For a line \(L\leq X\), we have
		\(\sigma(L)\subseteq Y\) and \(\sigma(\chi(L))=\omega(\sigma(L))=\phi(L)\),
		while \(\chi(\phi(L))=\sigma(L)\); hence
		\[
		\sigma(M_L)=\phi(L)\oplus\chi(\phi(L))=M_{\phi(L)} .
		\]
		By Galois descent for the semilinear involution \(\phi\), the fixed space
		\(X^\phi\) is a \(2\)-dimensional \(\mathbb F\)-space with
		\(X=X^\phi\otimes_{\mathbb F}\mathbb F'\), and the \(\phi\)-stable lines of
		\(X\) are the lines \(\mathbb F'v\) with \(0\neq v\in X^\phi\). Thus
		\(D_i\oplus M_L\) is defined over \(\mathbb F\) if and only if
		\(L=\mathbb F'v\) with \(v\in X^\phi\); this proves~(b).
		
		For~(c), a basis of \(X^\phi\) is given by\footnote{All computations in
			this proof are verified in
			\url{https://github.com/karwanabdalla-math/3-generated-axial-algebras-ideals/blob/main/check_main.g}.}
		\[
		w_1:=u_2,\qquad w_2:=(\zeta-\zeta^{-1})u_1+\zeta^{-1}u_2 .
		\]
		For \(v=sw_1+tw_2\) with \(s,t\in\mathbb F\), the line \(\mathbb F'v\) is
		\(\mathbb F'(xu_1+yu_2)\) with \(x=t(\zeta-\zeta^{-1})\) and
		\(y=s+t\zeta^{-1}\), and, when \(\Theta=0\),
		\[
		Q(x,y)=(\zeta^2-1)\,Q_{\mathbb F}(s,t),
		\]
		where
		\[
		Q_{\mathbb F}(s,t):=-2\beta s^2+4(\beta-2\psi)st
		+\bigl(8\alpha(\alpha-1)+8\alpha\beta-2\beta-16\alpha\psi+8\psi\bigr)t^2
		\]
		has coefficients in \(\mathbb F\) and discriminant
		\(64(\psi^2-\alpha\beta\gamma)\). Since \(\zeta^2\neq1\), by
		Proposition~\ref{prop:L-one-D0-ideal} the ideals
		\(D_0\oplus M_{[x:y]}\) defined over \(\mathbb F\) correspond to the
		zeros of \(Q_{\mathbb F}\) in \(\mathbb P^1(\mathbb F)\). In case
		\textup{(S3)} we have \(\Sigma\neq0\), so \(Q_{\mathbb F}\) is a nonzero
		binary quadratic form of nonzero discriminant, and it has two zeros in
		\(\mathbb P^1(\mathbb F)\) if \(\psi^2-\alpha\beta\gamma\) is a square in
		\(\mathbb F\), and none otherwise.
	\end{proof}
	
	\section{Algebras with a hidden toric line}\label{sec:hidden}\label{subsec:hidden}

Assumption~\ref{ass:H1} concerns the given generating triple. If
$\alpha,\beta,\gamma\in\{0,1\}$, the triple $(a,b,c)$ is not toric, but another generating triple of
axes may be, and then Theorem~\ref{thm:main}
still applies. We now show that this happens for four of the seven non-simple
algebras with $\alpha,\beta,\gamma\in\{0,1\}$.

For \(x\in X\) and \(y\in A\), write
$y=\varphi_x(y)x+y_0+y_{1/2}$ with $y_\lambda\in A_\lambda(x)$. Then
$xy=\varphi_x(y)x+\frac12y_{1/2}$, and $\varphi_x(y)=(x,y)$ by
Proposition~\ref{prop:frobenius-basic}, so the Miyamoto involution of $x$ is
\[
\tau_x(y)=y-2y_{1/2}=y-4xy+4(x,y)x .
\]

\begin{lemma}\label{lem:change-triple}
	Let $\{x,y,z\}=\{a,b,c\}$ and put $z':=\tau_x(z)=z-4xz+4(x,z)x$. Then
	$(x,y,z')$ is again a generating triple of primitive axes of Jordan type
	$\frac12$, obtained from $(x,y,z)$ by replacing $z$ with $z'$, and
	\[
	(x,z')=(x,z),\qquad
	(y,z')=(y,z)-4\psi+4(x,y)(x,z),\qquad
	(x,yz')=-\psi+2(x,y)(x,z).
	\]
	Consequently, $A$ is isomorphic to the universal algebra whose parameters are
	the values of the Frobenius form on the triple $(x,y,z')$, by an isomorphism
	mapping its generators to $x,y,z'$.
\end{lemma}

\begin{proof}
	Since $\tau_x$ is an automorphism of $A$, the element $z'$ is a primitive axis of
	Jordan type $\frac12$, and $z=\tau_x(z')$ lies in the subalgebra generated by $x$
	and $z'$; hence $x,y,z'$ generate $A$. Since the form is invariant under
	$\operatorname{Aut}(A)$ (Proposition~\ref{prop:frobenius-basic}),
	$(x,z')=(\tau_x(x),\tau_x(z))=(x,z)$. By the Frobenius property,
	\[
	(y,z')=(y,z)-4(y,xz)+4(x,z)(x,y)=(y,z)-4\psi+4(x,y)(x,z).
	\]
	Next, $yz'=yz-4\,y(xz)+4(x,z)\,xy$. By \cite[Table~1]{gorshkov2020primitive}
	and Remark~\ref{rem:permutation}, $x(xy)=\frac12xy+\frac12(x,y)x$, so
	\[
	(x,y(xz))=(xy,xz)=(x(xy),z)=\tfrac12\psi+\tfrac12(x,y)(x,z),
	\]
	and $(x,xy)=(x^2,y)=(x,y)$. Therefore
	\[
	(x,yz')=\psi-4\bigl(\tfrac12\psi+\tfrac12(x,y)(x,z)\bigr)+4(x,z)(x,y)
	=-\psi+2(x,y)(x,z).
	\]
	Finally, $A$ is generated by the primitive axes $x,y,z'$, so it is a quotient of
	the universal algebra whose parameters are the values of the form on this
	triple \cite[Theorem~1 and Propositions~5 and~6]{gorshkov2020primitive}. Both
	algebras have dimension $9$ \cite[Proposition~3]{gorshkov2020primitive}, so the
	quotient map is an isomorphism.\footnote{All computations of this section,
		including a direct check of this isomorphism on the $81$ products of basis
		elements, can be found in
		\url{https://github.com/karwanabdalla-math/3-generated-axial-algebras-ideals/blob/main/check_hidden_toric.g}.}
\end{proof}

By Proposition~\ref{prop:simplicity}, $A$ is non-simple exactly when $\Theta\Sigma=0$.
Up to the permutations of Remark~\ref{rem:permutation}, the non-simple algebras with
$\alpha,\beta,\gamma\in\{0,1\}$ are the seven algebras
(Proposition~\ref{prop:seven})
\[
(\alpha,\beta,\gamma,\psi)\in\bigl\{(0,0,0,0),\ (0,0,0,-\tfrac12),\ (0,0,1,0),\
(0,1,1,0),\ (0,1,1,\tfrac12),\ (1,1,1,1),\ (1,1,1,-1)\bigr\}.
\]
For four of them, Lemma~\ref{lem:change-triple} produces a generating triple
whose first two axes span a toric line; see Table~\ref{tab:hidden}. In each row
the triple is ordered so that it satisfies Assumption~\ref{ass:H1} as it
stands, and its parameters are computed with Lemma~\ref{lem:change-triple}.

\begin{table}[ht]
	\centering
	\renewcommand{\arraystretch}{1.25}
	\begin{tabular}{ccccc}
		\hline
		$(\alpha,\beta,\gamma,\psi)$ & new triple & $(\alpha',\beta',\gamma',\psi')$
		& $(\Theta',\Sigma')$ & case of Theorem~\ref{thm:main}\\
		\hline
		$(0,0,0,-\frac12)$ & $(b,\tau_a(c),a)$ & $(2,0,0,\frac12)$ & $(0,-\frac14)$ & (S3)\\
		$(0,1,1,\frac12)$  & $(a,\tau_c(b),c)$ & $(2,1,1,\frac32)$ & $(0,-\frac14)$ & (S3)\\
		$(0,1,1,0)$        & $(a,\tau_c(b),c)$ & $(4,1,1,2)$       & $(1,0)$        & (S1)\\
		$(1,1,1,-1)$       & $(a,\tau_c(b),c)$ & $(9,1,1,3)$       & $(4,0)$        & (S1)\\
		\hline
	\end{tabular}
	\caption{Four algebras with a hidden toric line.}\label{tab:hidden}
\end{table}

The new value $\alpha'$ lies outside $\{0,1\}$ in every characteristic
different from $2$ when $\alpha'=2$, but $\alpha'=4$ and $\alpha'=9$ lie in
$\{0,1\}$ when $\operatorname{char}\mathbb F=3$. Note also that the
normalization $\alpha'=(\zeta'+1)^2/(4\zeta')$ gives
$\zeta'\in\{3\pm2\sqrt2,\ 7\pm4\sqrt3,\ 17\pm12\sqrt2\}$, so in general
$\zeta'\notin\mathbb F$ and Remark~\ref{rem:splitting} is needed.

\begin{corollary}\label{cor:hidden}
	Let $\operatorname{char}\mathbb F\neq2$.
	\begin{enumerate}
		\item[(a)] Let $(\alpha,\beta,\gamma,\psi)$ be $(0,0,0,-\frac12)$ or
		$(0,1,1,\frac12)$. Then the nonzero proper ideals of $A$ are exactly
		\[
		\mathbb F w\ (1),\qquad I_1,\ I_2\ (3),\qquad A^\perp=I_1+I_2\ (5),
		\]
		where $I_1\cap I_2=\mathbb F w$, $Aw=0$, and $w,I_1,I_2$ are as follows:
		\begin{itemize}
			\item for $(0,0,0,-\frac12)$:
			$w=\frac12(a+b+c)-ab-ac-bc+p+q+r$,
			\begin{align*}
				I_1&=\langle a-2ab+2p-2q+2r,\ b-2bc+2p+2q-2r,\ c-2ac-2p+2q+2r\rangle,\\
				I_2&=\langle a-2ac+2p+2q-2r,\ b-2ab-2p+2q+2r,\ c-2bc+2p-2q+2r\rangle;
			\end{align*}
			\item for $(0,1,1,\frac12)$:
			$w=\frac12c-ab-ac-bc+p+q+r$,
			\begin{align*}
				I_1&=\langle b+2p-2q-2r,\ c-2bc-2p+2q+2r,\ ab+ac-2p\rangle,\\
				I_2&=\langle a-2p+2q-2r,\ c-2ac+2p-2q+2r,\ ab+bc-2q\rangle.
			\end{align*}
		\end{itemize}
		In both cases the transposition $(a\ b)$ of Remark~\ref{rem:permutation}
		interchanges $I_1$ and $I_2$.
		\item[(b)] Let $(\alpha,\beta,\gamma,\psi)$ be $(0,1,1,0)$ or $(1,1,1,-1)$, and
		assume $\operatorname{char}\mathbb F\neq3$. Then $A^\perp$, of dimension $3$, is
		the unique nonzero proper ideal of $A$.
	\end{enumerate}
\end{corollary}

\begin{proof}
	By Lemma~\ref{lem:change-triple}, $A$ is the universal algebra for the new
	triple of Table~\ref{tab:hidden}, which satisfies Assumption~\ref{ass:H1}
	because $\alpha'\notin\{0,1\}$ (for (b) this uses $\operatorname{char}\mathbb F
	\neq3$). Theorem~\ref{thm:main}, applied over \(\mathbb F'=\mathbb F(\zeta')\) (so \(\mathbb F'=\mathbb F\) if \(\zeta'\in\mathbb F\)) as in
	Remark~\ref{rem:splitting}, describes the ideals of $A'=A\otimes_{\mathbb F}\mathbb F'$,
	and the ideals of $A$ are the $\sigma$-stable ideals of $A'$
	(Proposition~\ref{rem:descent}).
	
	(b) Here $\Sigma'=0\neq\Theta'$ and $(\beta',\gamma',\psi')\neq0$, so we are in
	case (S1). The unique nonzero proper ideal of $A'$ is $(A')^\perp=A^\perp\otimes
	\mathbb F'$, which is $\sigma$-stable; it has dimension $3$.
	
	(a) Here $\Theta'=0\neq\Sigma'$ and $\psi'^2-\alpha'\beta'\gamma'=\frac14$ is a
	square, so we are in case (S3), and $A'$ has exactly four nonzero proper ideals,
	of dimensions $1,3,3,5$. A direct computation shows that $Aw=0$ and that
	$I_1,I_2\subseteq A^\perp$ are stable under multiplication by $a,b,c$, hence
	are ideals by Proposition~\ref{lem:ideal-criterion}; all coefficients involved lie
	in $\mathbb Z[\frac12]$, and $\dim I_1=\dim I_2=3$, $\dim(I_1+I_2)=5$ over every
	field of characteristic different from $2$. Thus $\mathbb Fw$, $I_1$, $I_2$ and
	$I_1+I_2=A^\perp$ are ideals of $A$, and after extending scalars they are the
	four nonzero proper ideals of $A'$. Since $w\in I_1\cap I_2$ and
	$\dim(I_1\cap I_2)=1$, we get $I_1\cap I_2=\mathbb Fw$. The last assertion
	follows by applying $(a\ b)$ to the displayed generators.
\end{proof}

\begin{remark}\label{rem:hidden-char3}
	Let \(\operatorname{char}\F=3\), and let \((\alpha,\beta,\gamma,\psi)\) be
	\((0,1,1,0)\) or \((1,1,1,-1)\). We distinguish two statements.
	\begin{enumerate}
		\item[\textup{(a)}] \emph{The closure contains no toric line.} The
		closure \([\{a,b,c\}]\) consists of \(18\) axes, and every pairwise value
		of the Frobenius form on it lies in \(\{0,1\}\). Since the Miyamoto
		involutions of these axes are defined over \(\mathbb F_3\), this holds
		over every field of characteristic~\(3\). Hence the method of this
		section, which only uses Miyamoto images of the generators, does not
		apply.\footnote{See
			\url{https://github.com/karwanabdalla-math/3-generated-axial-algebras-ideals/blob/main/check_hidden_toric.g}.}
		\item[\textup{(b)}] \emph{The algebra contains a toric line.} Among all
		axes of \(A\), there is an axis \(y\) outside \([\{a,b,c\}]\) such that
		\(\langle\!\langle c,y\rangle\!\rangle\) is toric and \(a,c,y\) generate
		\(A\) (Proposition~\ref{prop:char3-toric}).
	\end{enumerate}
	The lattices of ideals of these two algebras are determined directly, over
	every field of characteristic different from \(2\), in
	Theorem~\ref{thm:irreducible}.
\end{remark}

\section{Algebras without a toric line}\label{sec:no-toric}

In this section, Assumption~\ref{ass:H1} is dropped. We determine the
ideals of the algebras \(A=A(\alpha,\beta,\gamma,\psi)\) with
\(\alpha,\beta,\gamma\in\{0,1\}\) that are not covered by
Corollary~\ref{cor:hidden}. The notation of Sections~\ref{sec:module}
and~\ref{sec:main-theorem} is not used in this section. In particular, \(X=\{a,b,c\}\) denotes the generating set of axes.

\subsection{General tools}\label{subsec:tools}

The following lemmas hold for every
\(A=A(\alpha,\beta,\gamma,\psi)\).

\begin{lemma}\label{lem:axis}
	Let \(I\lhd A\) and \(x\in X\). Then either \(x\in I\) or \((x,I)=0\).
\end{lemma}

\begin{proof}
	Let \(u\in I\). By Proposition~\ref{prop:frobenius-basic}, we can write
	\(u=(x,u)x+u_0+u_{1/2}\) with \(u_\lambda\in A_\lambda(x)\). Then
	\(xu=(x,u)x+\frac12u_{1/2}\) and \(x(xu)=(x,u)x+\frac14u_{1/2}\), so
	\[
	2x(xu)-xu=(x,u)\,x\in I .
	\]
	Hence, if \((x,u)\neq0\) for some \(u\in I\), then \(x\in I\).
\end{proof}

\begin{corollary}\label{cor:axis}
	Let \(I\lhd A\). If \(I\) contains none of \(a,b,c\), then
	\(I\subseteq A^\perp\). Consequently, every ideal of \(A\) not contained
	in \(A^\perp\) contains the block \(I_x\) of some \(x\in X\).
\end{corollary}

\begin{proof}
	By Lemma~\ref{lem:axis}, \((x,I)=0\) for every \(x\in X\). The subspace
	\(S:=\{y\in A\mid (y,I)=0\}\) is a subalgebra: if \(y,z\in S\) and
	\(u\in I\), then \((yz,u)=(y,zu)=0\), since \(zu\in I\). As \(S\)
	contains \(a,b,c\), we get \(S=A\), that is, \(I\subseteq A^\perp\). The
	second statement follows, since an ideal containing \(x\) contains
	\(I_x\).
\end{proof}

Corollary~\ref{cor:axis} gives a direct proof of
Lemma~\ref{lem:R-equals-perp} for the algebras \(A(\alpha,\beta,\gamma,\psi)\),
and it generalizes Lemma~\ref{lem:c-stable-radical-criterion}.

\begin{lemma}\label{lem:connect}
	Let \(I\lhd A\), and let \(x,y\in X\) with \(x\in I\) and
	\((x,y)\neq0\). Then \(y\in I\).
\end{lemma}

\begin{proof}
	By Table~\ref{tab:axes} and Remark~\ref{rem:permutation},
	\(y(xy)=\frac12\bigl((x,y)\,y+xy\bigr)\).\footnote{See
		\url{https://github.com/karwanabdalla-math/3-generated-axial-algebras-ideals/blob/main/check_Section_6_1.g}.}
	Since \(x\in I\), also \(xy\in I\) and \(y(xy)\in I\), so
	\((x,y)\,y=2y(xy)-xy\in I\).
\end{proof}

Let \(\Gamma\) be the graph on \(X=\{a,b,c\}\) in which \(x\neq y\) are
adjacent if \((x,y)\neq0\).

\begin{corollary}\label{cor:connected}
	If \(\Gamma\) is connected, then every proper ideal of \(A\) is contained
	in \(A^\perp\).
\end{corollary}

\begin{proof}
	Let \(I\) be an ideal with \(I\not\subseteq A^\perp\). By
	Corollary~\ref{cor:axis}, \(I\) contains one of \(a,b,c\), and by
	Lemma~\ref{lem:connect} and the connectivity of \(\Gamma\), it contains
	all three. Hence \(I=A\).
\end{proof}

\begin{lemma}\label{lem:scalar-filtration}
	Let \(0=F_0\subset F_1\subset\dots\subset F_m\) be ideals of \(A\) such
	that, for each \(i\) and each \(x\in X\), the map induced by \(\ad_x\) on
	\(F_i/F_{i-1}\) is a scalar. Then every minimal ideal of \(A\) contained
	in \(F_m\) is \(1\)-dimensional, spanned by a common eigenvector of
	\(\ad_a,\ad_b,\ad_c\).
\end{lemma}

\begin{proof}
	Let \(M\subseteq F_m\) be a minimal ideal, and let \(i\) be minimal with
	\(M\subseteq F_i\). Then \(M\cap F_{i-1}\) is an ideal properly
	contained in \(M\), so \(M\cap F_{i-1}=0\), and the natural map
	\(M\to F_i/F_{i-1}\) is injective and commutes with \(\ad_x\) for
	\(x\in X\). Hence each \(\ad_x\) acts on \(M\) as a scalar, so every
	subspace of \(M\) is stable under \(a,b,c\), and is therefore an ideal by
	Proposition~\ref{lem:ideal-criterion}. By minimality, \(\dim M=1\).
\end{proof}

\subsection{The remaining algebras}\label{subsec:remaining}

\begin{proposition}\label{prop:seven}
	Assume \(\alpha,\beta,\gamma\in\{0,1\}\). Up to a permutation of the
	generators (Remark~\ref{rem:permutation}), the algebra \(A\) is
	non-simple if and only if \((\alpha,\beta,\gamma,\psi)\) is one of the
	following seven quadruples, and then \(A^\perp\) has the stated
	dimension, over every field of characteristic different from \(2\):
	\begin{center}
		\captionof{table}{The seven non-simple algebras with
			$\alpha,\beta,\gamma\in\{0,1\}$, up to a permutation of the
			generators, with their values of $\Theta$ and $\Sigma$, the
			dimension of the Frobenius radical, and the reference for
			their lattice of ideals.}
		\label{tab:seven-nonsimple}
		\renewcommand{\arraystretch}{1.3}
		\begin{tabular}{ccccl}
			\hline
			$(\alpha,\beta,\gamma,\psi)$ & $\Theta$ & $\Sigma$ & $\dim A^\perp$ & lattice of ideals \\ \hline
			$(0,0,0,-\tfrac12)$ & $0$ & $-\tfrac14$ & $5$ & Corollary~\ref{cor:hidden}(a) \\
			$(0,1,1,\tfrac12)$ & $0$ & $-\tfrac14$ & $5$ & Corollary~\ref{cor:hidden}(a) \\
			$(0,1,1,0)$ & $1$ & $0$ & $3$ & Corollary~\ref{cor:hidden}(b), Section~\ref{subsec:char3} \\
			$(1,1,1,-1)$ & $4$ & $0$ & $3$ & Corollary~\ref{cor:hidden}(b), Section~\ref{subsec:char3} \\
			$(0,0,0,0)$ & $-1$ & $0$ & $6$ & Section~\ref{subsec:0000} \\
			$(0,0,1,0)$ & $0$ & $0$ & $7$ & Section~\ref{subsec:0010} \\
			$(1,1,1,1)$ & $0$ & $0$ & $8$ & Section~\ref{subsec:1111} \\
			\hline
		\end{tabular}
	\end{center}
\end{proposition}

\begin{proof}
	Up to permutation, \((\alpha,\beta,\gamma)\) is one of \((0,0,0)\),
	\((0,0,1)\), \((0,1,1)\) and \((1,1,1)\). In these four cases,
	\[
	\Theta\Sigma=(2\psi+1)\psi^2,\qquad 2\psi\cdot\psi^2,\qquad
	(2\psi-1)\psi^2,\qquad 2(\psi-1)^2(\psi+1),
	\]
	respectively, so by Proposition~\ref{prop:simplicity} the non-simple
	algebras are exactly those in the table. The listed values of \(\psi\)
	are distinct within each case, since \(\operatorname{char}\mathbb{F}\neq2\), and
	the values of \(\Theta\) and \(\Sigma\) follow by substitution; note that
	\(\Theta=4\neq0\) for \((1,1,1,-1)\), also in characteristic~\(3\).
	Finally, \(\dim A^\perp\) is the corank of the Gram matrix
	\cite[Table~5]{gorshkov2020primitive}. For each row, \(64\) times the Gram
	matrix has integer entries and its nonzero elementary divisors are powers
	of \(2\), so its rank is the same over \(\mathbb Q\) and over every field
	of characteristic different from \(2\).\footnote{See
		\url{https://github.com/karwanabdalla-math/3-generated-axial-algebras-ideals/blob/main/check_Section_6_2.g}
		and
		\url{https://github.com/karwanabdalla-math/3-generated-axial-algebras-ideals/blob/main/check_hidden_toric.g}.}
\end{proof}

\begin{lemma}\label{lem:Fn}
	Let \(A\) be a primitive axial algebra of Jordan type \(\frac12\) with
	generating set \(X\), and suppose that \(A/A^\perp\cong\F^n\) as algebras.
	Then \((x,y)\in\{0,1\}\) for any two primitive axes \(x,y\) of \(A\). In
	particular, \(A\) contains no toric line.
\end{lemma}

\begin{proof}
	Write \(\bar u\) for the image of \(u\in A\) in \(\bar A:=A/A^\perp\cong\F^n\),
	and let \(\epsilon_1,\dots,\epsilon_n\) be the primitive idempotents of
	\(\F^n\). Let \(x\) be a primitive axis of \(A\). Since \(A^\perp\) is an
	ideal, it is invariant under the semisimple operator \(\ad_x\), so each
	eigenspace of \(\ad_{\bar x}\) on \(\bar A\) is the image of the
	corresponding eigenspace of \(\ad_x\) on \(A\). In particular,
	\(\bar A_1(\bar x)\) is the image of \(A_1(x)=\F x\), so
	\(\dim\bar A_1(\bar x)\leq1\). On the other hand, \(\bar x\) is an
	idempotent of \(\F^n\), so \(\bar x=\sum_{i\in S}\epsilon_i\) for some
	\(S\subseteq\{1,\dots,n\}\), and \(\bar A_1(\bar x)\) is spanned by the
	\(\epsilon_i\) with \(i\in S\). Hence \(\bar x\) is \(0\) or one of the
	\(\epsilon_i\).
	
	Applying this to the elements of \(X\), whose images generate
	\(\bar A=\F^n\), we see that every \(\epsilon_i\) is the image of some
	\(z\in X\). The Frobenius form induces a form on \(\bar A\), and
	\((\epsilon_i,\epsilon_j)=(\epsilon_i^2,\epsilon_j)=(\epsilon_i,\epsilon_i\epsilon_j)=0\)
	for \(i\neq j\), while \((\epsilon_i,\epsilon_i)=(z,z)=1\). Hence
	\((x,y)=(\bar x,\bar y)\in\{0,1\}\) for any two primitive axes \(x,y\).
\end{proof}

\begin{proposition}\label{prop:no-toric}
	Let \((\alpha,\beta,\gamma,\psi)\) be \((0,0,0,0)\), \((0,0,1,0)\) or
	\((1,1,1,1)\). Then \(A/A^\perp\) is isomorphic to \(\F^3\), \(\F^2\) or
	\(\F\), respectively. Consequently, \((x,y)\in\{0,1\}\) for any two
	primitive axes \(x,y\) of \(A\), and \(A\) contains no toric line.
\end{proposition}

\begin{proof}
	By Proposition~\ref{prop:seven}, \(\dim A/A^\perp\) is \(3\), \(2\) and
	\(1\), respectively. In the first case \(ab,ac,bc\in A^\perp\), in the
	second \(c-a,ab\in A^\perp\), and in the third \(b-a,c-a\in
	A^\perp\).\footnote{See
		\url{https://github.com/karwanabdalla-math/3-generated-axial-algebras-ideals/blob/main/check_Section_6_2.g}.}
	Since \(a,b,c\) are idempotents, pairwise orthogonal for the form in the
	first case, and \(a,b\) are orthogonal in the second, the images of the
	axes span \(A/A^\perp\) and are pairwise orthogonal idempotents, so
	\(A/A^\perp\cong\F^k\) with \(k=3,2,1\). The rest is
	Lemma~\ref{lem:Fn}. 
\end{proof}

In particular, these three algebras have no \(3\)-dimensional simple
subalgebra to split off, so the method of Sections~\ref{sec:module}
and~\ref{sec:main-theorem} cannot be applied to them, even in principle;
this is why we treat them directly.

\begin{remark}\label{rem:dividing-line}
	Table~\ref{tab:comparison-BG} compares the seven non-simple algebras of
	Proposition~\ref{prop:seven} with \cite[Table~1]{bildanov2025three}, which
	treats the case of a quadratically closed field; the rows of
	\cite{bildanov2025three} are stated up to permutation of \(a,b,c\). 	The quotients \(A/R(A)\) in the first four rows are those of
	\cite[Theorem~2.1]{bildanov2025three}; the last three are given by
	Proposition~\ref{prop:no-toric}, over every field.
	\begin{center}
		\captionof{table}{Comparison of the seven non-simple
			algebras of Proposition~\ref{prop:seven} with the
			classification of Bildanov and Gorshkov.}
		\label{tab:comparison-BG}
		\renewcommand{\arraystretch}{1.25}
		\begin{tabular}{cccccc}
			\hline
			$(\alpha,\beta,\gamma,\psi)$ & $\dim A^\perp$ & $A/R(A)$
			& row of \cite[Table~1]{bildanov2025three} & toric line
			& ideals \\ \hline
			$(0,0,0,-\tfrac12)$ & $5$ & $M_2(\mathbb F)^+$ & $A_7$ & hidden
			& Corollary~\ref{cor:hidden}(a) \\
			$(0,1,1,\tfrac12)$ & $5$ & $M_2(\mathbb F)^+$ & $A_7$ & hidden
			& Corollary~\ref{cor:hidden}(a) \\
			$(0,1,1,0)$ & $3$ & $H(M_3(\mathbb F),j)$ & $A_8$ & hidden
			& Theorem~\ref{thm:irreducible} \\
			$(1,1,1,-1)$ & $3$ & $H(M_3(\mathbb F),j)$ & $A_9$ & hidden
			& Theorem~\ref{thm:irreducible} \\
			$(1,1,1,1)$ & $8$ & $\mathbb F$ & $A_1$ & none & Theorem~\ref{thm:1111} \\
			$(0,0,1,0)$ & $7$ & $\mathbb F^2$ & $A_2$ & none & Theorem~\ref{thm:0010} \\
			$(0,0,0,0)$ & $6$ & $\mathbb F^3$ & $A_3$ & none & Theorem~\ref{thm:0000} \\
			\hline
		\end{tabular}
	\end{center}
	
	Thus, among these seven algebras, the presence of a toric line is
	determined by the semisimple quotient \(A/R(A)\): there is a toric line
	exactly when \(A/R(A)\) is not a direct sum of copies of \(\F\), in
	accordance with Corollary~\ref{cor:characterisation}.
\end{remark}

By Corollary~\ref{cor:hidden}, the lattices of ideals of the first four
algebras are known, except for \((0,1,1,0)\) and \((1,1,1,-1)\) in
characteristic~\(3\). In the rest of this section we treat the algebras
\((0,0,0,0)\), \((0,0,1,0)\) and \((1,1,1,1)\), over every field of
characteristic different from \(2\), and then the two remaining
algebras in characteristic~\(3\).

\subsection{The algebra \texorpdfstring{\((0,0,0,0)\)}{(0,0,0,0)}}
\label{subsec:0000}

In this subsection \(\alpha=\beta=\gamma=\psi=0\). Then the Gram matrix
\cite[Table~5]{gorshkov2020primitive} is \(\operatorname{diag}(1,1,1,0,
\dots,0)\), so
\[
R:=A^\perp=\langle ab,\ ac,\ bc,\ p,\ q,\ r\rangle .
\]
Put
\[
u_1:=p+q-r,\qquad u_2:=p-q+r,\qquad u_3:=-p+q+r,
\qquad \mathcal U:=\langle p,q,r\rangle=\langle u_1,u_2,u_3\rangle,
\]
so that \(p=\frac12(u_1+u_2)\), \(q=\frac12(u_1+u_3)\) and
\(r=\frac12(u_2+u_3)\). For \([\lambda:\mu]\in\mathbb P^1(\F)\), define
the \(3\)-dimensional subspaces
\[
\begin{aligned}
	N^{ab}_{[\lambda:\mu]}&:=\F(\mu\,ab+\lambda u_1)\oplus\F u_2\oplus\F u_3,\\
	N^{ac}_{[\lambda:\mu]}&:=\F(\mu\,ac+\lambda u_2)\oplus\F u_1\oplus\F u_3,\\
	N^{bc}_{[\lambda:\mu]}&:=\F(\mu\,bc+\lambda u_3)\oplus\F u_1\oplus\F u_2 .
\end{aligned}
\]
Note that \(N^{ab}_{[1:0]}=N^{ac}_{[1:0]}=N^{bc}_{[1:0]}=\mathcal U\).

\begin{theorem}\label{thm:0000}
	Let \((\alpha,\beta,\gamma,\psi)=(0,0,0,0)\).
	\begin{enumerate}
		\item[\textup{(a)}] The ideals of \(A\) contained in \(R=A^\perp\) are
		exactly:
		\begin{itemize}
			\item the eight subspaces \(\sum_{i\in S}\mathbb{F} u_i\), \(S\subseteq\{1,2,3\}\),
			among them \(0\) and \(\mathcal U\);
			\item the ideals \(N^{ab}_{[\lambda:\mu]}\), \(N^{ac}_{[\lambda:\mu]}\) and
			\(N^{bc}_{[\lambda:\mu]}\), \([\lambda:\mu]\in\mathbb P^1(\mathbb{F})\), of
			dimension \(3\);
			\item \(\mathcal U+\mathbb{F} ab\), \(\mathcal U+\mathbb{F} ac\) and \(\mathcal U+\mathbb{F} bc\),
			of dimension \(4\);
			\item \(\mathcal U+\langle ab,ac\rangle\), \(\mathcal U+\langle ab,bc\rangle\)
			and \(\mathcal U+\langle ac,bc\rangle\), of dimension \(5\);
			\item \(R\), of dimension \(6\).
		\end{itemize}
		\item[\textup{(b)}] The ideals of \(A\) not contained in \(R\) are exactly
		the three blocks
		\[
		I_a=\langle a,ab,ac\rangle+\mathcal U,\qquad
		I_b=\langle b,ab,bc\rangle+\mathcal U,\qquad
		I_c=\langle c,ac,bc\rangle+\mathcal U,
		\]
		of dimension \(6\), the ideals \(R+\mathbb{F} a\), \(R+\mathbb{F} b\) and \(R+\mathbb{F} c\), of
		dimension \(7\), the ideals \(R+\langle a,b\rangle\),
		\(R+\langle a,c\rangle\) and \(R+\langle b,c\rangle\), of dimension \(8\),
		and \(A\) itself.
	\end{enumerate}
\end{theorem}

\subsubsection{The action of the axes on \(R\)}

By Table~\ref{tab:axes}, \(a,b,c\) act on \(u_1,u_2,u_3\) by the scalars
\[
u_1:\ (\tfrac12,\tfrac12,0),\qquad
u_2:\ (\tfrac12,0,\tfrac12),\qquad
u_3:\ (0,\tfrac12,\tfrac12),
\]
respectively, and on \(ab,ac,bc\) by\footnote{All computations of this
	subsection are verified in
	\url{https://github.com/karwanabdalla-math/3-generated-axial-algebras-ideals/blob/main/check_Section_6_3.g}.}
\[
\begin{aligned}
	a\,ab&=\tfrac12ab, & b\,ab&=\tfrac12ab, & c\,ab&=r=\tfrac12(u_2+u_3),\\
	a\,ac&=\tfrac12ac, & b\,ac&=q=\tfrac12(u_1+u_3), & c\,ac&=\tfrac12ac,\\
	a\,bc&=p=\tfrac12(u_1+u_2), & b\,bc&=\tfrac12bc, & c\,bc&=\tfrac12bc .
\end{aligned}
\]
In particular, each \(\mathbb{F} u_i\) is an ideal, and modulo \(\mathcal U\), the
classes of \(ab\), \(ac\) and \(bc\) are common eigenvectors of \(a,b,c\),
with the same three triples of eigenvalues as \(u_1\), \(u_2\) and
\(u_3\), respectively. Let \(\pi\colon R\to R/\mathcal U\) be the quotient
map, and write \((x-\lambda)v:=xv-\lambda v\).

\begin{lemma}\label{lem:0000-coordinate}
	Let \(I\subseteq R\) be an ideal.
	\begin{enumerate}
		\item[\textup{(i)}] \(I\cap\mathcal U=\sum_{i\in S}\mathbb{F} u_i\) for some
		\(S\subseteq\{1,2,3\}\), and \(\pi(I)\) is spanned by a subset of
		\(\{\pi(ab),\pi(ac),\pi(bc)\}\).
		\item[\textup{(ii)}] If \(\pi(ab)\in\pi(I)\), then \(u_2,u_3\in I\).
		Similarly, \(\pi(ac)\in\pi(I)\) implies \(u_1,u_3\in I\), and
		\(\pi(bc)\in\pi(I)\) implies \(u_1,u_2\in I\).
	\end{enumerate}
\end{lemma}

\begin{proof}
	(i) On \(\mathcal U\) and on \(R/\mathcal U\), the operators induced by
	\(a,b,c\) are simultaneously diagonal, with three distinct triples of
	eigenvalues on the basis vectors. An invariant subspace of such a family
	is the sum of its intersections with the joint eigenspaces, which are
	spanned by single basis vectors.
	
	(ii) Suppose \(I\) contains \(v=ab+x_1u_1+x_2u_2+x_3u_3\). By the formulas
	above,
	\[
	(a-\tfrac12)v=-\tfrac12x_3u_3,\qquad
	(b-\tfrac12)v=-\tfrac12x_2u_2,\qquad
	cv=\tfrac12(1+x_2)u_2+\tfrac12(1+x_3)u_3 .
	\]
	These three vectors lie in \(I\cap\mathcal U\), which by (i) is spanned by
	some of the \(u_i\). If \(u_2\notin I\), then the \(u_2\)-coefficients of
	all three vectors vanish, so \(x_2=0\) and \(1+x_2=0\), a contradiction.
	Hence \(u_2\in I\), and in the same way \(u_3\in I\). The other two
	statements follow by applying the permutations of
	Remark~\ref{rem:permutation}, which preserve the parameters \((0,0,0,0)\).
\end{proof}

\subsubsection{Ideals contained in \(R\)}

\begin{proof}[Proof of Theorem~\textup{\ref{thm:0000}(a)}]
	The listed subspaces are ideals. Indeed, the \(\mathbb{F} u_i\) are ideals, and for
	\(v=\mu\,ab+\lambda u_1\) the formulas above give
	\(av=bv=\frac12v\) and \(cv=\frac\mu2(u_2+u_3)\), so
	\(N^{ab}_{[\lambda:\mu]}\) is stable under \(a,b,c\), hence an ideal by
	Proposition~\ref{lem:ideal-criterion}; by symmetry, so are
	\(N^{ac}_{[\lambda:\mu]}\) and \(N^{bc}_{[\lambda:\mu]}\). The remaining
	subspaces in the list are sums of these, for example
	\(\mathcal U+\mathbb{F} ab=N^{ab}_{[0:1]}+\mathbb{F} u_1\) and
	\(\mathcal U+\langle ab,ac\rangle=N^{ab}_{[0:1]}+N^{ac}_{[0:1]}\).
	
	Conversely, let \(I\subseteq R\) be an ideal, and use
	Lemma~\ref{lem:0000-coordinate}. If \(\pi(I)=0\), then
	\(I\subseteq\mathcal U\) is one of the eight coordinate subspaces. If
	\(\dim\pi(I)\geq2\), then Lemma~\ref{lem:0000-coordinate}(ii) gives
	\(\mathcal U\subseteq I\), so \(I\) is \(\mathcal U\) plus the span of two
	or three of \(ab,ac,bc\). Finally, let \(\dim\pi(I)=1\), say
	\(\pi(I)=\mathbb{F}\pi(ab)\) by symmetry. Then \(u_2,u_3\in I\). If \(u_1\in I\),
	then \(I=\mathcal U+\mathbb{F} ab\). Otherwise
	\(I\cap\mathcal U=\langle u_2,u_3\rangle\), and \(I\) contains a unique
	element of the form \(ab+\lambda u_1\) modulo \(\langle u_2,u_3\rangle\),
	so \(I=N^{ab}_{[\lambda:1]}\).
\end{proof}

\subsubsection{Ideals not contained in \(R\)}

\begin{lemma}\label{lem:0000-outside}
	Let \(I\lhd A\) with \(I\not\subseteq R\), and let \(S\) be the set of
	\(x\in\{a,b,c\}\) with \(x\in I\). Then \(S\neq\emptyset\),
	\(I=\langle S\rangle\oplus(I\cap R)\), and \(I\cap R\supseteq I_x\cap R\)
	for every \(x\in S\). Moreover \(I_a=\langle a,ab,ac\rangle+\mathcal U\),
	and similarly for \(I_b\) and \(I_c\).
\end{lemma}

\begin{proof}
	Since \(A=\langle a,b,c\rangle\oplus R\), every \(u\in I\) can be written
	as \(u=\lambda a+\mu b+\nu c+r'\) with \(r'\in R\). As \(a,b,c\) are
	pairwise orthogonal and orthogonal to \(R\), we have \((a,u)=\lambda\),
	\((b,u)=\mu\) and \((c,u)=\nu\). By Lemma~\ref{lem:axis}, every axis with
	a nonzero coefficient lies in \(I\). Hence \(u-r'\in\langle S\rangle\),
	so \(I=\langle S\rangle\oplus(I\cap R)\), and \(S\neq\emptyset\) because
	\(I\not\subseteq R\). For \(x\in S\), we have \(I_x\subseteq I\), so
	\(I_x\cap R\subseteq I\cap R\).
	
	The ideal \(I_a\) contains \(a\), \(ba=ab\), \(ca=ac\), \(b(ac)=q\),
	\(c(ab)=r\), and \(4\,aq-q+r=p\), so it contains
	\(\langle a,ab,ac\rangle+\mathcal U\). This subspace is stable under
	\(a,b,c\) by Table~\ref{tab:axes}, so it equals \(I_a\). The cases of
	\(b\) and \(c\) follow by symmetry.
\end{proof}

\begin{proof}[Proof of Theorem~\textup{\ref{thm:0000}(b)}]
	By Lemma~\ref{lem:0000-outside}, an ideal \(I\not\subseteq R\) has the
	form \(\langle S\rangle\oplus K\), where \(S\subseteq\{a,b,c\}\) is
	nonempty and \(K=I\cap R\) is an ideal containing
	\(K_S:=\sum_{x\in S}(I_x\cap R)\). Conversely, for such \(S\) and \(K\),
	the subspace \(\langle S\rangle\oplus K\) is an ideal by
	Proposition~\ref{lem:ideal-criterion}, since \(yx\in\mathbb{F} x+(I_x\cap R)\) for
	\(x\in S\) and \(y\in\{a,b,c\}\).
	
	If \(S=\{a\}\), then \(K_S=\langle ab,ac\rangle+\mathcal U\), and by
	part~(a) the ideals of \(R\) containing it are \(K_S\) and \(R\); this
	gives \(I_a\) and \(R+\mathbb{F} a\). If \(|S|\geq2\), then \(K_S=R\), which gives
	\(R+\langle S\rangle\). The cases \(S=\{b\}\) and \(S=\{c\}\) follow by
	symmetry.
\end{proof}

\begin{remark}\label{rem:0000}
	In contrast with Corollary~\ref{cor:blocks}, the algebra \((0,0,0,0)\) has
	ideals that neither contain \(A^\perp\) nor are contained in it, for
	example the blocks \(I_a,I_b,I_c\); and it has \(7\)-dimensional ideals,
	unlike the algebras of Theorem~\ref{thm:complete-ideal-classification}.
	Over a finite field with \(q\) elements, Theorem~\ref{thm:0000} gives
	\(3q+25\) ideals, including \(0\) and \(A\); for \(q=5\) and \(q=7\) this
	agrees with a direct enumeration by the MeatAxe in GAP. 	The same phenomenon occurs exactly once more, for the block \(I_b\)
	of \((0,0,1,0)\), and nowhere else in the classification; see
	Proposition~\ref{prop:blocks} and Remark~\ref{rem:blocks}.
\end{remark}

\subsection{The algebra \texorpdfstring{\((0,0,1,0)\)}{(0,0,1,0)}}
\label{subsec:0010}

In this subsection \((\alpha,\beta,\gamma,\psi)=(0,0,1,0)\), so \((a,c)=1\)
and \((a,b)=(b,c)=0\). Put \(R:=A^\perp\), and define
\[
\begin{gathered}
	w:=\tfrac12(a+c)-ab-ac-bc+p+q+r,\qquad v:=p-q+r,\\
	e_1:=-ab-bc+p+q+r,\qquad e_2:=p-\tfrac12bc,\qquad
	g:=ac+2bc-c-p-q-r .
\end{gathered}
\]
Then \(w,v,e_1,e_2,g,ab,bc\) is a basis of \(R\), over every field of
characteristic different from \(2\).\footnote{All computations of this
	subsection are verified in
	\url{https://github.com/karwanabdalla-math/3-generated-axial-algebras-ideals/blob/main/check_Section_6_4.g}.}
Put
\[
F_1:=\F w\oplus\F v,\qquad E:=\langle e_1,e_2\rangle,\qquad
F_2:=F_1\oplus E,\qquad H:=\langle ab,bc\rangle,
\]
and, for \(\ell=[\lambda:\mu]\in\mathbb P^1(\F)\),
\[
e_\ell:=\lambda e_1+\mu e_2,\qquad h_\ell:=\lambda\,ab-(2\lambda+\mu)\,p,
\qquad N_\ell:=\F v\oplus\F e_\ell\oplus\F h_\ell .
\]

\begin{theorem}\label{thm:0010}
	Let \((\alpha,\beta,\gamma,\psi)=(0,0,1,0)\).
	\begin{enumerate}
		\item[\textup{(a)}] The ideals of \(A\) contained in \(R=A^\perp\) are
		exactly the following, where \(\varepsilon\in\{0,1\}\),
		\(\ell\in\mathbb P^1(\F)\), and \(H_0\) runs over the subspaces of \(H\):
		\[
		\varepsilon\F w,\qquad
		\varepsilon\F w\oplus\F v,\qquad
		\varepsilon\F w\oplus\F v\oplus\F e_\ell,\qquad
		\varepsilon\F w\oplus N_\ell,
		\]
		\[
		\varepsilon\F w\oplus\F v\oplus E\oplus H_0,\qquad
		F_2\oplus\F g\oplus H_0 .
		\]
		\item[\textup{(b)}] The ideals of \(A\) not contained in \(R\) are exactly
		\[
		I_b=\F b\oplus\F v\oplus E\oplus H\ (6),\qquad
		\F b\oplus\F w\oplus\F v\oplus E\oplus H\ (7),\qquad
		R+\F b\ (8),\qquad
		I_a=I_c=R+\F a\ (8),
		\]
		and \(A\) itself.
	\end{enumerate}
\end{theorem}

Here \(\varepsilon\F w\) means \(0\) if \(\varepsilon=0\) and \(\F w\) if
\(\varepsilon=1\). Over a finite field with \(q\) elements, the theorem
gives \(7q+22\) ideals, including \(0\) and \(A\), with
\(1,2,q+2,2q+3,2q+3,q+3,q+3,2,2,1\) ideals of dimensions \(0,\dots,9\);
for \(q=3,5,7\) this agrees with a direct enumeration by the MeatAxe in
GAP.

\subsubsection{The action of the axes on \(R\)}

The action of the generating axes on $R$ is given in
Table~\ref{tab:action-R-0010}, using Table~\ref{tab:axes}.
\begin{center}
	\captionof{table}{The action of the generating axes
		$a,b,c$ on the radical $R$ in the case
		$(\alpha,\beta,\gamma,\psi)=(0,0,1,0)$.}
	\label{tab:action-R-0010}
	\renewcommand{\arraystretch}{1.25}
	\begin{tabular}{c|ccc}
		\hline
		$x$ & $ax$ & $bx$ & $cx$ \\ \hline
		$w$ & $0$ & $0$ & $0$ \\
		$v$ & $\tfrac12v$ & $0$ & $\tfrac12v$ \\
		$e_1$ & $0$ & $\tfrac12e_1-\tfrac12v$ & $0$ \\
		$e_2$ & $0$ & $\tfrac12e_2-\tfrac14v$ & $\tfrac14v$ \\
		$g$ & $\tfrac12g+w-\tfrac12e_1+e_2$ & $0$ & $\tfrac12g-\tfrac12v+e_2$ \\
		$ab$ & $\tfrac12ab$ & $\tfrac12ab$ & $\tfrac12ab+\tfrac12v+\tfrac12e_1-e_2$ \\
		$bc$ & $\tfrac12bc+e_2$ & $\tfrac12bc$ & $\tfrac12bc$ \\
		\hline
	\end{tabular}
\end{center}

In fact \(yw=0\) for every basis vector \(y\) of \(A\), so \(Aw=0\). Thus
\(F_1\) and \(F_2\) are ideals, and \(a,b,c\) act on \(w\), \(v\), on
\(F_2/F_1\), and on the classes of \(g\) and of \(H\) in \(R/F_2\), by the
scalars
\[
w:\ (0,0,0),\qquad v:\ (\tfrac12,0,\tfrac12),\qquad
E:\ (0,\tfrac12,0),\qquad g:\ (\tfrac12,0,\tfrac12),\qquad
H:\ (\tfrac12,\tfrac12,\tfrac12).
\]
For \(x\in\{a,b,c\}\), \(\lambda\in\F\) and \(u\in A\), we write
\((x-\lambda)u:=xu-\lambda u\). For an ideal \(I\subseteq R\), put
\[
E_I:=\{e\in E\mid e+s\in I\text{ for some }s\in F_1\},
\]
a subspace of \(E\). Since \(w\) and \(v\) have different eigenvalues,
\(I\cap F_1\) is one of \(0\), \(\F w\), \(\F v\), \(F_1\).

\begin{lemma}\label{lem:0010-E}
	Let \(I\subseteq R\) be an ideal, and let \(e+s\in I\) with
	\(0\neq e\in E\) and \(s\in F_1\). Then \(v\in I\); if moreover
	\(w\notin I\), then \(e\in I\).
\end{lemma}

\begin{proof}
	Write \(e=xe_1+ye_2\) and \(s=s_1w+s_2v\). By Table~\ref{tab:action-R-0010},
	\[
	a(e+s)=\tfrac12s_2v,\qquad
	c(e+s)=(\tfrac14y+\tfrac12s_2)v,\qquad
	(b-\tfrac12)(e+s)=-(\tfrac12x+\tfrac14y+\tfrac12s_2)v-\tfrac12s_1w,
	\]
	and these lie in \(I\cap F_1\). If \(v\notin I\), their \(v\)-coefficients
	vanish, which gives \(s_2=0\), then \(y=0\), then \(x=0\), a
	contradiction. Hence \(v\in I\). If \(w\notin I\), then \(s_1=0\), and
	\(e=(e+s)-s_2v\in I\).
\end{proof}

\begin{lemma}\label{lem:0010-top}
	Let \(I\subseteq R\) be an ideal, and let \(z\in E\) and \(s\in F_1\).
	\begin{enumerate}
		\item[\textup{(i)}] If \(g+z+s\in I\), then \(F_2\subseteq I\).
		\item[\textup{(ii)}] If \(h+z+s\in I\) with \(0\neq h\in H\), then
		\(v\in I\) and \(E_I\neq0\). If moreover \(E_I=\F e_\ell\) with
		\(\ell=[\lambda:\mu]\), then \(h+z\in\F h_\ell+\F e_\ell\).
	\end{enumerate}
\end{lemma}

\begin{proof}
	Write \(z=y_1e_1+y_2e_2\) and \(s=s_1w+s_2v\).
	
	(i) Let \(u=g+z+s\). By Table~\ref{tab:action-R-0010},
	\[
	\begin{aligned}
		(a-\tfrac12)u&=(1-\tfrac12s_1)w-\tfrac12(1+y_1)e_1+(1-\tfrac12y_2)e_2,\\
		(c-\tfrac12)u&=-\tfrac12s_1w+(\tfrac14y_2-\tfrac12)v
		-\tfrac12y_1e_1+(1-\tfrac12y_2)e_2,\\
		bu&=\tfrac12y_1e_1+\tfrac12y_2e_2-(\tfrac12y_1+\tfrac14y_2)v .
	\end{aligned}
	\]
	These lie in \(I\cap F_2\), so their \(E\)-components lie in \(E_I\). The
	difference of the first two gives \(e_1\in E_I\), and the second and third
	give \((1-\frac12y_2)e_2\in E_I\) and \(\frac12y_2e_2\in E_I\), so
	\(e_2\in E_I\). Thus \(E_I=E\), and \(v\in I\) by
	Lemma~\ref{lem:0010-E}. Suppose \(w\notin I\). Then \(E\subseteq I\) by
	Lemma~\ref{lem:0010-E}, so the first line gives
	\((1-\frac12s_1)w\in I\), hence \(s_1=2\), and then the second line gives
	\(-w\in I\), a contradiction. Hence \(w\in I\), and
	\(F_2=\F w\oplus\F v\oplus E\subseteq I\).
	
	(ii) Let \(u=h+z+s\) with \(h=x_1\,ab+x_2\,bc\). By Table~\ref{tab:action-R-0010},
	\[
	\begin{aligned}
		(a-\tfrac12)u&=-\tfrac12s_1w-\tfrac12y_1e_1+(x_2-\tfrac12y_2)e_2,\\
		(c-\tfrac12)u&=-\tfrac12s_1w+(\tfrac12x_1+\tfrac14y_2)v
		+\tfrac12(x_1-y_1)e_1-(x_1+\tfrac12y_2)e_2 .
	\end{aligned}
	\]
	If both \(E\)-components vanished, then \(y_1=0\), \(x_1=0\), \(y_2=0\) and
	\(x_2=0\), so \(h=0\). Hence \(E_I\neq0\), and \(v\in I\) by
	Lemma~\ref{lem:0010-E}. Now let \(E_I=\F e_\ell\). Then both
	\(E\)-components are multiples of \(\lambda e_1+\mu e_2\), that is,
	\[
	-\tfrac12\mu y_1=\lambda(x_2-\tfrac12y_2),\qquad
	\tfrac12\mu(x_1-y_1)=-\lambda(x_1+\tfrac12y_2).
	\]
	Subtracting gives \((\lambda+\frac12\mu)x_1+\lambda x_2=0\), so
	\(h\) is a multiple of \(\lambda\,ab-(\lambda+\frac12\mu)\,bc\), which is
	the \(H\)-component of \(h_\ell=\lambda\,ab-(2\lambda+\mu)(e_2+\frac12bc)\).
	For fixed \(h\), the first equation is a nontrivial linear equation in
	\((y_1,y_2)\), whose solutions form a coset of \(\F(\lambda,\mu)\), and
	it is satisfied by the \(E\)-component of the corresponding multiple of
	\(h_\ell\). Hence \(h+z\in\F h_\ell+\F e_\ell\).
\end{proof}

\subsubsection{Ideals contained in \(R\)}

\begin{proof}[Proof of Theorem~\textup{\ref{thm:0010}(a)}]
	The listed subspaces are ideals. Indeed, \(\F w\) and \(\F v\) are ideals,
	and By Table~\ref{tab:action-R-0010}, \(a,b,c\) map \(E\) into \(E+\F v\), \(H\) into
	\(H+E+\F v\), and \(g\) into \(\F g+F_2\). Hence
	\(\F v\oplus E_0\) is an ideal for every subspace \(E_0\leq E\), and so are
	\(\F v\oplus E\oplus H_0\) and \(F_2\oplus\F g\oplus H_0\) for every
	subspace \(H_0\leq H\). For \(N_\ell\), the table gives
	\[
	ae_\ell=0,\quad be_\ell=\tfrac12e_\ell-(\tfrac12\lambda+\tfrac14\mu)v,\quad
	ce_\ell=\tfrac14\mu v,
	\]
	\[
	ah_\ell=\tfrac12h_\ell,\quad bh_\ell=\tfrac12h_\ell+\tfrac14(2\lambda+\mu)v,
	\quad ch_\ell=\tfrac12h_\ell-\tfrac14\mu v+\tfrac12e_\ell,
	\]
	so \(N_\ell\) is an ideal. Adding the ideal \(\F w\) gives the remaining
	ones.
	
	Conversely, let \(I\subseteq R\) be an ideal. The image of \(I\) in
	\(R/F_2\) is invariant under \(a,b,c\), which act on the class of \(g\)
	and on the image of \(H\) with different eigenvalues; hence it is the
	direct sum of its intersections with these two pieces.
	
	If the image contains the class of \(g\), then \(F_2\subseteq I\) by
	Lemma~\ref{lem:0010-top}(i), and \(I=F_2\oplus\F g\oplus H_0\) for some
	\(H_0\leq H\).
	
	If the image is \(0\), then \(I\subseteq F_2\). If \(E_I=0\), then
	\(I\subseteq F_1\), and \(I\) is one of \(0,\F w,\F v,F_1\). If
	\(E_I\neq0\), then \(v\in I\) and \(E_I\subseteq I\) by
	Lemma~\ref{lem:0010-E} (if \(w\in I\), the second statement is clear), so
	\(I=\varepsilon\F w\oplus\F v\oplus E_I\), where \(E_I=\F e_\ell\) or
	\(E_I=E\).
	
	Finally, suppose the image is \(H_0\neq0\) and does not contain the class
	of \(g\). By Lemma~\ref{lem:0010-top}(ii), \(v\in I\) and \(E_I\neq0\),
	and as before \(E_I\subseteq I\). If \(E_I=E\), then for every
	\(h\in H_0\) some \(h+s_1w\) lies in \(I\); if \(w\notin I\), then
	\((b-\frac12)(h+s_1w)=-\frac12s_1w\) forces \(s_1=0\). Hence
	\(I=\varepsilon\F w\oplus\F v\oplus E\oplus H_0\). If \(E_I=\F e_\ell\),
	then \(H_0\) is the line spanned by the \(H\)-component of \(h_\ell\), and
	by Lemma~\ref{lem:0010-top}(ii), \(I\) contains \(h_\ell+s_1w\) for some
	\(s_1\); as \((b-\frac12)(h_\ell+s_1w)=\frac14(2\lambda+\mu)v
	-\frac12s_1w\), either \(w\in I\) or \(s_1=0\). Hence
	\(I=\varepsilon\F w\oplus N_\ell\).
\end{proof}

\subsubsection{Ideals not contained in \(R\)}

\begin{proof}[Proof of Theorem~\textup{\ref{thm:0010}(b)}]
	We have \(A=\langle a,b\rangle\oplus R\). Let \(I\lhd A\) with
	\(I\not\subseteq R\), and let \(u=\lambda a+\mu b+r'\in I\) with
	\(r'\in R\). Since \((a,b)=0\) and \(a,b\perp R\), we have \((a,u)=\lambda\)
	and \((b,u)=\mu\). By Lemma~\ref{lem:axis}, \(a\in I\) if \(\lambda\neq0\),
	and \(b\in I\) if \(\mu\neq0\). Hence \(I=\langle S\rangle\oplus(I\cap R)\),
	where \(S\) is the nonempty set of \(x\in\{a,b\}\) with \(x\in I\).
	
	If \(a\in I\), then \(c\in I\) by Lemma~\ref{lem:connect}, since
	\((a,c)=1\). Then \(I\) contains \(ab\), \(ac\), \(bc\), \(p=a(bc)\),
	\(q=b(ac)\) and \(r=c(ab)\), so \(R+\F a\subseteq I\), and \(I\) is
	\(R+\F a\) or \(A\). By the same argument, \(I_c=I_a=R+\F a\).
	
	If \(S=\{b\}\), then \(I\) contains \(ab=ba\), \(bc=cb\), \(p=a(bc)\),
	\(r=c(ab)\) and \(q=4\,bp-p+r\). The subspace
	\(\langle b,ab,bc,p,q,r\rangle=\F b\oplus\F v\oplus E\oplus H\) is stable
	under \(a,b,c\) by Table~\ref{tab:axes}, so it equals \(I_b\), and
	\(I=\F b\oplus K\), where \(K=I\cap R\) is an ideal containing
	\(K_b:=\F v\oplus E\oplus H\). By part~(a), \(K\) is \(K_b\),
	\(\F w\oplus K_b\) or \(R\). Conversely, \(\F b\oplus K\) is an ideal for
	each of these \(K\), by Proposition~\ref{lem:ideal-criterion}, since
	\(ab,bc\in K_b\).
\end{proof}

\subsection{The algebra \texorpdfstring{\((1,1,1,1)\)}{(1,1,1,1)}}
\label{subsec:1111}

In this subsection \(\alpha=\beta=\gamma=\psi=1\). The graph \(\Gamma\) is
complete, so every proper ideal of \(A\) is contained in \(A^\perp\) by
Corollary~\ref{cor:connected}. Define
\[
\begin{gathered}
	P_a:=p-\tfrac12(ab+ac),\qquad P_b:=q-\tfrac12(ab+bc),\qquad
	P_c:=r-\tfrac12(ac+bc),\qquad w:=P_a+P_b+P_c,\\
	\kappa_a:=bc-\tfrac12(b+c),\qquad \kappa_b:=ac-\tfrac12(a+c),\qquad
	\kappa_c:=ab-\tfrac12(a+b),
\end{gathered}
\]
so that \(\kappa_x\) is attached to the pair of axes different from \(x\),
and put
\[
\mathcal P:=\langle P_a,P_b,P_c\rangle,\qquad
K:=\langle\kappa_a,\kappa_b,\kappa_c\rangle,\qquad
D:=\{t_aa+t_bb+t_cc\mid t_a+t_b+t_c=0\}.
\]
For \(d=t_aa+t_bb+t_cc\in D\) and \(\{x,y,z\}=\{a,b,c\}\), set
\[
\rho_x(d):=t_y\kappa_z+t_z\kappa_y,
\qquad
\Delta(d):=\Bigl\{\textstyle\sum_xs_x\kappa_x\in K\Bigm|
t_a^2s_a+t_b^2s_b+t_c^2s_c=0\Bigr\}.
\]
For \(m=\mu_aP_a+\mu_bP_b+\mu_cP_c\in\mathcal P\), set
\(\delta_a:=\mu_b-\mu_c\), \(\delta_b:=\mu_c-\mu_a\),
\(\delta_c:=\mu_a-\mu_b\), and
\[
\kappa_m:=\delta_b\delta_c\,\kappa_a+\delta_a\delta_c\,\kappa_b
+\delta_a\delta_b\,\kappa_c,\qquad
u_m:=\kappa_m-2\delta_b\delta_c\,P_a,\qquad
M_m:=\F w\oplus\F m\oplus\F u_m .
\]
Note that \(m\notin\F w\) if and only if \((\delta_a,\delta_b,\delta_c)
\neq0\).

\begin{theorem}\label{thm:1111}
	Let \((\alpha,\beta,\gamma,\psi)=(1,1,1,1)\). Then
	\(A^\perp=\mathcal P\oplus K\oplus D\), of dimension \(8\), and the nonzero
	proper ideals of \(A\) are exactly those listed in Table~\ref{tab:ideals-1111}, where \(m\) runs over
	\(\mathcal P\setminus\F w\) and \(d\) over \(D\setminus\{0\}\):
\begin{center}
	\captionof{table}{The nonzero proper ideals of
		$A(1,1,1,1)$ classified by dimension.}
	\label{tab:ideals-1111}
	\renewcommand{\arraystretch}{1.3}
	\begin{tabular}{cl}
		\hline
		dimension & ideals \\ \hline
		1 & $\F w$ \\
		2 & $\F w\oplus\F m$ \\
		3 & $\mathcal P$, \quad $M_m$ \\
		4 & $\mathcal P\oplus K_0$, \quad $K_0\leq K$, $\dim K_0=1$ \\
		5 & $\mathcal P\oplus K_0$, \quad $K_0\leq K$, $\dim K_0=2$ \\
		6 & $\mathcal P\oplus K$, \quad
		$Q_d:=\mathcal P\oplus\Delta(d)\oplus\F\bigl(d+2\rho_a(d)\bigr)$ \\
		7 & $\mathcal P\oplus K\oplus\F d$ \\
		8 & $A^\perp$ \\
		\hline
	\end{tabular}
\end{center}
	In particular, every nonzero ideal of \(A\) contains \(w\), and
	\(A/A^\perp\cong\F\).
\end{theorem}

The ideals \(\F w\oplus\F m\) and \(M_m\) depend only on the line spanned
by the image of \(m\) in \(\mathcal P/\F w\), and \(Q_d\) and
\(\mathcal P\oplus K\oplus\F d\) only on the line \(\F d\). Hence, over a
finite field with \(q\) elements, there are
\[
1,\ 1,\ q+1,\ q+2,\ q^2+q+1,\ q^2+q+1,\ q+2,\ q+1,\ 1,\ 1
\]
ideals of dimensions \(0,\dots,9\); for \(q=3,5,7,11\) this agrees with a
direct enumeration by the MeatAxe in GAP. Note the symmetry of these
numbers.

\subsubsection{The action of the axes on \(A^\perp\)}

\begin{lemma}\label{lem:1111-action}
	The vectors \(P_a,P_b,P_c,\kappa_a,\kappa_b,\kappa_c,b-a,c-a\) form a basis
	of \(A^\perp\) over every field of characteristic different from \(2\),
	and \(Aw=0\). For \(\{x,y,z\}=\{a,b,c\}\) and \(d\in D\),
	\[
	xP_x=\tfrac12P_x,\qquad xP_y=\tfrac12P_y-\tfrac14w,\qquad
	x\kappa_x=P_x,\qquad x\kappa_y=0,\qquad xd=\tfrac12d+\rho_x(d).
	\]
\end{lemma}

\begin{proof}
	This follows from Table~\ref{tab:axes}.\footnote{All computations of this
		subsection are verified in
		\url{https://github.com/karwanabdalla-math/3-generated-axial-algebras-ideals/blob/main/check_Section_6_5.g};
		the last formula symbolically in \(t_a,t_b,t_c\).} For example,
	\(a\kappa_a=a(bc)-\frac12(ab+ac)=P_a\),
	\(a\kappa_c=\frac12(a+ab)-\frac12a-\frac12ab=0\), and
	\(a(b-a)=ab-a=\kappa_c+\frac12(b-a)=\frac12(b-a)+\rho_a(b-a)\).
\end{proof}

In particular, \(xw=0\), so \(\F w\), \(\mathcal P\) and
\(\mathcal P\oplus K\) are ideals, and on the factors of
\[
0\subset\F w\subset\mathcal P\subset\mathcal P\oplus K\subset A^\perp
\]
the axes \(a,b,c\) act by the scalars \((0,0,0)\), \((\frac12,\frac12,
\frac12)\), \((0,0,0)\) and \((\frac12,\frac12,\frac12)\), respectively.
For \(\pi=\sum_y\pi_yP_y\in\mathcal P\), the lemma gives
\[
x\pi=\tfrac12\pi-\tfrac14S_x(\pi)\,w,\qquad
S_x(\pi):=\textstyle\sum_{y\neq x}\pi_y .
\]
We also use the following elementary facts. A vector
\(\sum_yv_yP_y\) lies in \(\F m+\F w\) if and only if
\(v_a\delta_a+v_b\delta_b+v_c\delta_c=0\), since this is the determinant
of the coefficient vectors of \(\sum v_yP_y\), \(m\) and \(w\). For
\(d\neq0\), the subspace \(\Delta(d)\) is a plane, spanned by
\(\rho_a(d)-\rho_b(d)\) and \(\rho_a(d)-\rho_c(d)\): both lie in
\(\Delta(d)\) since \(t_a+t_b+t_c=0\), and the \(2\times2\) minors of
their coefficient vectors are \(-2t_a^2,-2t_b^2,-2t_c^2\), not all zero.

\subsubsection{The minimal ideal}

\begin{lemma}\label{lem:1111-minimal}
	Every nonzero ideal of \(A\) contains \(w\).
\end{lemma}

\begin{proof}
	Since \(A\ni w\), let \(I\neq0\) be a proper ideal, so \(I\subseteq A^\perp\).
	By Lemma~\ref{lem:scalar-filtration}, applied to the filtration above,
	\(I\) contains a common eigenvector \(u\) of \(a,b,c\). Write
	\(u=\pi+\kappa+d\) with \(\pi\in\mathcal P\),
	\(\kappa=\sum_xs_x\kappa_x\in K\) and \(d\in D\).
	
	If \(d\neq0\), the \(D\)-component of \(xu\) is \(\frac12d\), so
	\(xu=\frac12u\) for all \(x\), and the \(K\)-component of
	\((x-\frac12)u\) is \(\rho_x(d)-\frac12\kappa=0\). Then
	\(\rho_a(d)=\rho_b(d)=\rho_c(d)\), contradicting \(\dim\Delta(d)=2\).
	
	If \(d=0\neq\kappa\), the \(K\)-component of \(xu\) is \(0\), so
	\(xu=0\) for all \(x\), that is,
	\(s_xP_x+\frac12\pi-\frac14S_x(\pi)w=0\). For \(x=a\), the coefficients
	of \(P_b\) and \(P_c\) give \(\pi_b=\pi_c\); by symmetry
	\(\pi_a=\pi_b=\pi_c\), and then the coefficient of \(P_x\) gives
	\(s_x=0\), a contradiction.
	
	Hence \(u=\pi\in\mathcal P\), and
	\((\frac12-\lambda_x)\pi=\frac14S_x(\pi)w\), where \(xu=\lambda_xu\). If
	\(\pi\notin\F w\), then \(S_a(\pi)=S_b(\pi)=S_c(\pi)=0\), which gives
	\(\pi=0\). Hence \(u\in\F w\), and \(w\in I\).
\end{proof}

\subsubsection{Forcing lemmas}

For an ideal \(I\) with \(w\in I\subseteq A^\perp\), let
\(I_{\mathcal P}:=I\cap\mathcal P\), let \(I_K\) be the image of
\(I\cap(\mathcal P\oplus K)\) in \(K\), and let \(I_D\) be the image of
\(I\) in \(D\), with respect to \(A^\perp=\mathcal P\oplus K\oplus D\).

\begin{lemma}\label{lem:1111-K}
	Let \(w\in I\subseteq A^\perp\) be an ideal, and let
	\(\pi+\sum_xs_x\kappa_x\in I\) with \(\pi\in\mathcal P\). Then
	\(s_xP_x+\frac12\pi\in I_{\mathcal P}\) for every \(x\). Consequently:
	\begin{enumerate}
		\item[\textup{(i)}] if \(I_{\mathcal P}=\F w\), then \(I_K=0\);
		\item[\textup{(ii)}] if \(I_{\mathcal P}=\F w\oplus\F m\), then
		\(I_K\subseteq\F\kappa_m\).
	\end{enumerate}
\end{lemma}

\begin{proof}
	By Lemma~\ref{lem:1111-action}, \(x(\pi+\sum s_y\kappa_y)
	=s_xP_x+\frac12\pi-\frac14S_x(\pi)w\), and \(w\in I\). Hence
	\(s_xP_x-s_yP_y\in I_{\mathcal P}\) for all \(x,y\). In case (i), the
	vector \(s_xP_x-s_yP_y\) is a multiple of \(w\) with a zero coefficient,
	so \(s_x=0\) for all \(x\). In case (ii), the criterion above gives
	\(s_a\delta_a=s_b\delta_b=s_c\delta_c\). If all \(\delta_x\neq0\), this
	means that \((s_a,s_b,s_c)\) is a multiple of
	\((\delta_b\delta_c,\delta_a\delta_c,\delta_a\delta_b)\). If, say,
	\(\delta_a=0\), then \(\delta_b=-\delta_c\neq0\), so \(s_b=s_c=0\) and
	\(\kappa_m=\delta_b\delta_c\kappa_a\neq0\). In both cases
	\(\sum s_x\kappa_x\in\F\kappa_m\).
\end{proof}

\begin{lemma}\label{lem:1111-D}
	Let \(w\in I\subseteq A^\perp\) be an ideal, and let
	\(d+\kappa+\pi\in I\) with \(0\neq d\in D\), \(\kappa\in K\) and
	\(\pi\in\mathcal P\). Then \(\mathcal P\oplus\Delta(d)\subseteq I\), and
	\(\kappa\equiv2\rho_a(d)\) modulo \(I_K\).
\end{lemma}

\begin{proof}
	By Lemma~\ref{lem:1111-action}, the \(K\)-component of
	\((x-\frac12)(d+\kappa+\pi)\in I\cap(\mathcal P\oplus K)\) is
	\(\rho_x(d)-\frac12\kappa\). Hence \(\rho_x(d)-\frac12\kappa\in I_K\) for
	all \(x\), so \(\kappa\equiv2\rho_a(d)\) modulo \(I_K\), and
	\(\Delta(d)\subseteq I_K\). As \(\dim\Delta(d)=2\),
	Lemma~\ref{lem:1111-K} gives \(I_{\mathcal P}=\mathcal P\). Hence
	\(\mathcal P\subseteq I\), so \(I_K\subseteq I\), and
	\(\Delta(d)\subseteq I\).
\end{proof}

\subsubsection{Proof of Theorem~\ref{thm:1111}}

The decomposition of \(A^\perp\) is Lemma~\ref{lem:1111-action}, and
\(A/A^\perp\cong\F\) since \(b-a,c-a\in A^\perp\). By
Corollary~\ref{cor:connected} and Lemma~\ref{lem:1111-minimal}, every
nonzero proper ideal \(I\) satisfies \(w\in I\subseteq A^\perp\).

\emph{The listed subspaces are ideals.} By Lemma~\ref{lem:1111-action},
\(a,b,c\) map \(\mathcal P\) into itself, \(K\) into \(\mathcal P\), and
\(d\) into \(\frac12d+K\). This shows that \(\F w\oplus\F m\),
\(\mathcal P\oplus K_0\) and \(\mathcal P\oplus K\oplus\F d\) are ideals.
For \(Q_d\), we have
\(x(d+2\rho_a(d))\in\frac12(d+2\rho_a(d))+(\rho_x(d)-\rho_a(d))
+\mathcal P\subseteq Q_d\). For \(M_m\), the lemma gives
\(au_m=0\), and, using \(m-\mu_cw=\delta_aP_b-\delta_bP_a\) and
\(m-\mu_bw=\delta_cP_a-\delta_aP_c\),
\[
bu_m=\delta_c(m-\mu_cw)+\tfrac12\delta_b\delta_cw,\qquad
cu_m=-\delta_b(m-\mu_bw)+\tfrac12\delta_b\delta_cw,
\]
which lie in \(M_m\); together with \(xm\in\F m+\F w\) and \(xw=0\), this
shows that \(M_m\) is an ideal.

\emph{There are no other ideals.} Let \(w\in I\subseteq A^\perp\) be an
ideal.

If \(I_D=0\) and \(I_K=0\), then \(I\subseteq\mathcal P\) contains \(w\),
so \(I\) is \(\F w\), \(\F w\oplus\F m\) or \(\mathcal P\).

If \(I_D=0\neq I_K\), then \(I_{\mathcal P}\neq\F w\) by
Lemma~\ref{lem:1111-K}(i). If \(I_{\mathcal P}=\mathcal P\), then
\(I=\mathcal P\oplus I_K\). If \(I_{\mathcal P}=\F w\oplus\F m\), then
\(I_K=\F\kappa_m\) by Lemma~\ref{lem:1111-K}(ii), so \(I\) contains
\(\kappa_m+\pi\) for some \(\pi\in\mathcal P\), and by
Lemma~\ref{lem:1111-K}, \(\pi\equiv-2\delta_b\delta_cP_a\) modulo
\(I_{\mathcal P}\). Hence \(u_m\in I\), and \(I=M_m\).

If \(I_D\neq0\), then \(\mathcal P\oplus\Delta(d)\subseteq I\) for every
nonzero \(d\in I_D\), by Lemma~\ref{lem:1111-D}. If \(I_D=D\), then
\(I\supseteq\Delta(b-a)+\Delta(c-a)=K\), since these planes are defined by
the different equations \(s_a+s_b=0\) and \(s_a+s_c=0\); hence
\(I=A^\perp\). If \(I_D=\F d\), then \(I_K\) is \(\Delta(d)\) or \(K\), and
by Lemma~\ref{lem:1111-D}, \(I\) contains \(d+2\rho_a(d)\) modulo
\(\mathcal P\oplus I_K\). Hence \(I=Q_d\) or
\(I=\mathcal P\oplus K\oplus\F d\). \qed

\subsection{The algebras \texorpdfstring{\((0,1,1,0)\)}{(0,1,1,0)} and
	\texorpdfstring{\((1,1,1,-1)\)}{(1,1,1,-1)}}
\label{subsec:char3}

For \(\operatorname{char}\F\neq3\), the lattices of ideals of these two
algebras are given by Corollary~\ref{cor:hidden}(b). In
characteristic~\(3\), the method of Section~\ref{subsec:hidden} does not
apply (Remark~\ref{rem:hidden-char3}). We now give a direct argument,
which works over every field of characteristic different from \(2\).

For \((0,1,1,0)\), the graph \(\Gamma\) has the edges \(\{a,c\}\) and
\(\{b,c\}\), and for \((1,1,1,-1)\) it is complete; in both cases it is
connected. For \(x\in X\), write \(L_x:=\ad_x|_{A^\perp}\).

\begin{theorem}\label{thm:irreducible}
	Let \((\alpha,\beta,\gamma,\psi)\) be \((0,1,1,0)\) or \((1,1,1,-1)\), over
	any field of characteristic different from \(2\). Then \(A^\perp\) is the
	unique nonzero proper ideal of \(A\). Explicitly,
	\[
	A^\perp=
	\begin{cases}
		\langle ab,\ q-p,\ r\rangle, & (\alpha,\beta,\gamma,\psi)=(0,1,1,0),\\[1mm]
		\langle ab+ac+2p,\ ab+bc+2q,\ ac+bc+2r\rangle, &
		(\alpha,\beta,\gamma,\psi)=(1,1,1,-1).
	\end{cases}
	\]
\end{theorem}

\begin{proof}
	In both cases, the three displayed vectors lie in \(A^\perp\), and they
	are linearly independent over every field of characteristic different
	from \(2\); since \(\dim A^\perp=3\) by Proposition~\ref{prop:seven}, they
	form a basis of \(A^\perp\).\footnote{All computations of this subsection
		are verified in
		\url{https://github.com/karwanabdalla-math/3-generated-axial-algebras-ideals/blob/main/check_Section_6_6}.}
	By Corollary~\ref{cor:connected}, every proper ideal lies in \(A^\perp\),
	and by Proposition~\ref{lem:ideal-criterion}, the ideals contained in
	\(A^\perp\) are the subspaces invariant under \(L_a,L_b,L_c\). We show
	that only \(0\) and \(A^\perp\) are invariant, by showing that
	\(L_a,L_b,L_c\) generate the full algebra \(\operatorname{End}(A^\perp)\).
	
	\smallskip
	\emph{The algebra \((0,1,1,0)\).} In the basis \(d_1=ab\), \(d_2=q-p\),
	\(d_3=r\), Table~\ref{tab:axes} gives
	\[
	\begin{aligned}
		ad_1&=\tfrac12d_1, & ad_2&=\tfrac14(d_1+d_2-d_3), & ad_3&=\tfrac14(d_1-d_2+d_3),\\
		bd_1&=\tfrac12d_1, & bd_2&=\tfrac14(-d_1+d_2+d_3), & bd_3&=\tfrac14(d_1+d_2+d_3),\\
		cd_1&=d_3, & cd_2&=\tfrac12d_2, & cd_3&=\tfrac12d_3 .
	\end{aligned}
	\]
	The nine operators
	\[
	1,\ L_a,\ L_b,\ L_c,\ L_aL_c,\ L_bL_c,\ L_cL_a,\ L_cL_b,\ L_aL_cL_b
	\]
	are linearly independent: the \(9\times9\) matrix of their coordinates has
	determinant \(\pm2^{-14}\).
	
	\smallskip
	\emph{The algebra \((1,1,1,-1)\).} In the basis \(e_1=ab+ac+2p\),
	\(e_2=ab+bc+2q\), \(e_3=ac+bc+2r\), Table~\ref{tab:axes} gives
	\[
	\begin{aligned}
		ae_1&=\tfrac12e_1, & ae_2&=\tfrac14(3e_1+e_2-e_3), & ae_3&=\tfrac14(3e_1-e_2+e_3),\\
		be_1&=\tfrac14(e_1+3e_2-e_3), & be_2&=\tfrac12e_2, & be_3&=\tfrac14(-e_1+3e_2+e_3),\\
		ce_1&=\tfrac14(e_1-e_2+3e_3), & ce_2&=\tfrac14(-e_1+e_2+3e_3), & ce_3&=\tfrac12e_3 .
	\end{aligned}
	\]
	The nine operators
	\[
	1,\ L_a,\ L_b,\ L_c,\ L_aL_b,\ L_aL_c,\ L_bL_a,\ L_bL_c,\ L_cL_a
	\]
	are linearly independent: the \(9\times9\) matrix of their coordinates has
	determinant \(\pm2^{-8}\).
	
	\smallskip
	In both cases all coefficients lie in \(\mathbb Z[\frac12]\) and the
	determinant is a power of \(2\) up to sign, so the nine operators are
	linearly independent over every field of characteristic different from
	\(2\). Since \(\dim\operatorname{End}(A^\perp)=9\), they span
	\(\operatorname{End}(A^\perp)\), and the only subspaces of \(A^\perp\)
	invariant under \(L_a,L_b,L_c\) are \(0\) and \(A^\perp\).
\end{proof}

\begin{proposition}\label{prop:char3-toric}
	Let \(\operatorname{char}\F=3\), and let \((\alpha,\beta,\gamma,\psi)\) be
	\((0,1,1,0)\) or \((1,1,1,-1)\). Put
	\[
	y:=
	\begin{cases}
		-(a+b+q+r), & (\alpha,\beta,\gamma,\psi)=(0,1,1,0),\\
		-(a+b+c)+ac-(p+q+r), & (\alpha,\beta,\gamma,\psi)=(1,1,1,-1).
	\end{cases}
	\]
	Then \(y\) is a primitive axis of Jordan type \(\frac12\), \((c,y)=-1\), and
	\(a,c,y\) generate \(A\). In particular, \(\langle\!\langle c,y\rangle\!\rangle\)
	is a toric line contained in the generating triple \((a,c,y)\).
\end{proposition}

\begin{proof}
	The algebra \(A\) is defined over the prime field \(\mathbb F_3\), and so is
	\(y\). Over \(\mathbb F_3\), a direct computation shows that \(y\) is an
	idempotent, that \(\ad_y\) is semisimple with eigenvalues \(1,0,\frac12\),
	that its \(1\)-eigenspace is \(\mathbb F_3y\), that its eigenspaces satisfy
	the Jordan fusion law, that \((c,y)=-1\), and that \(a,c,y\) generate
	\(A\).\footnote{See
		\url{https://github.com/karwanabdalla-math/3-generated-axial-algebras-ideals/blob/main/check_Section_5_6.g}.}
	All these properties are preserved under extension of scalars from
	\(\mathbb F_3\) to \(\F\), since they are expressed by dimensions of kernels
	and of spans, and by inclusions of subspaces. Finally, \(-1\notin\{0,1\}\)
	in characteristic \(3\), so the line \(\langle\!\langle c,y\rangle\!\rangle\)
	is toric.
\end{proof}

By Remark~\ref{rem:hidden-char3}, the axis \(y\) does not lie in the
closure \([\{a,b,c\}]\), so this generating triple is not obtained from
\((a,b,c)\) by Miyamoto involutions.

\begin{proposition}\label{prop:simple-toric}
	Every simple algebra \(A=A(\alpha,\beta,\gamma,\psi)\) contains a toric line.
\end{proposition}

\begin{proof}
	If one of \(\alpha,\beta,\gamma\) lies outside \(\{0,1\}\), two of the
	generators span a toric line. So assume \(\alpha,\beta,\gamma\in\{0,1\}\).
	For \(x\in\{a,b,c\}\), let \(\{y,z\}\) be the other two generators. By
	Lemma~\ref{lem:change-triple}, \((x,y,\tau_x(z))\) is a generating triple
	with \((y,\tau_x(z))=k_x-4\psi\), where \(k_x:=(y,z)+4(x,y)(x,z)\). We are
	done unless \(4\psi\in\{k_x,k_x-1\}\) for all three \(x\). Up to
	permutation, \((k_a,k_b,k_c)\) is \((0,0,0)\), \((0,1,0)\), \((1,1,4)\) and
	\((5,5,5)\) for \((\alpha,\beta,\gamma)=(0,0,0)\), \((0,0,1)\), \((0,1,1)\)
	and \((1,1,1)\), respectively, so this happens only for
	\[
	\psi\in\{0,-\tfrac14\},\qquad \psi=0,\qquad
	\psi\in\{0,\tfrac14\}\ \text{(only if }\operatorname{char}\F=3),\qquad
	\psi\in\{1,\tfrac54\},
	\]
	respectively; the condition for \((0,1,1)\) is
	\(4\psi\in\{1,0\}\cap\{4,3\}\), which is empty unless
	\(\operatorname{char}\F=3\). The values \(\psi=0\), and \(\psi=1\) for
	\((1,1,1)\), give \(\Sigma=0\), so \(A\) is not simple. In the remaining
	cases \((0,0,0,-\frac14)\), \((0,1,1,\frac14)\) and \((1,1,1,\frac54)\),
	we have \(\psi^2-\alpha\beta\gamma=\frac1{16},\frac1{16},\frac9{16}\),
	which is a square, and nonzero because \(A\) is simple. Hence
	\(A\cong M_3(\F)^+\) by \cite[Theorem~2]{gorshkov2020primitive}.\footnote{A
		cross-check of this case analysis over \(\mathbb F_p\), \(p\leq19\), is in
		\url{https://github.com/karwanabdalla-math/3-generated-axial-algebras-ideals/blob/main/check_Section_6_6.g}.}
	
	In \(M_3(\F)^+\), with \(X\circ Y=\frac12(XY+YX)\), the trace form
	\(\operatorname{tr}(X\circ Y)\) is a Frobenius form, and for an idempotent
	\(E\) the \(1\)-eigenspace of \(\ad_E\) is \(EM_3(\F)E\), of dimension
	\((\operatorname{rank}E)^2\). Hence the primitive axes \(a,b,c\)
	correspond to idempotents of rank one, which have trace \(1\), and by the
	uniqueness in Proposition~\ref{prop:frobenius-basic} the normalized form
	is \((X,Y)=\operatorname{tr}(X\circ Y)\). Every idempotent of rank one is a
	primitive axis of Jordan type \(\frac12\), by its Peirce decomposition
	\cite{jacobson1968}. Let \(E:=E_{11}\) and \(E':=vw^{\mathsf T}\) with
	\(v=(1,1,0)^{\mathsf T}\) and \(w=(\lambda,1-\lambda,0)^{\mathsf T}\), where
	\(\lambda\in\F\setminus\{0,1\}\). Then \(w^{\mathsf T}v=1\), so \(E'\) is an
	idempotent of rank one, and \((E,E')=\operatorname{tr}(EE')=\lambda\notin\{0,1\}\).
	Hence \(\langle\!\langle E,E'\rangle\!\rangle\) is a toric line.
\end{proof}

\begin{corollary}\label{cor:characterisation}
	Let \(A=A(\alpha,\beta,\gamma,\psi)\), over any field of characteristic
	different from \(2\). Then \(A\) contains a toric line if and only if
	\(A/A^\perp\) is not isomorphic to \(\F^n\) for any \(n\). Moreover, if
	\(A\) is not simple and contains a toric line, it has a toric generating triple.
\end{corollary}

\begin{proof}
	If \(A/A^\perp\cong\F^n\), then \(A\) contains no toric line by
	Lemma~\ref{lem:Fn}. Conversely, suppose \(A/A^\perp\not\cong\F^n\). If \(A\)
	is simple, it contains a toric line by Proposition~\ref{prop:simple-toric}.
	Otherwise, if some pair of generators spans a toric line, there is
	nothing to prove; if not, then \(\alpha,\beta,\gamma\in\{0,1\}\), and \(A\)
	is one of the seven algebras of Proposition~\ref{prop:seven}, up to
	permutation. The three algebras of Proposition~\ref{prop:no-toric} are
	excluded, since \(A/A^\perp\cong\F^n\) for them. The remaining four contain
	a toric line inside a generating triple: by Lemma~\ref{lem:change-triple}
	and Table~\ref{tab:hidden} when \(\operatorname{char}\F\neq3\), and by
	Proposition~\ref{prop:char3-toric} for \((0,1,1,0)\) and \((1,1,1,-1)\) when
	\(\operatorname{char}\F=3\). Note that \(\alpha'=2\) in the first two rows
	of Table~\ref{tab:hidden}, so these rows apply in every characteristic.
\end{proof}

\section{Summary and questions}\label{sec:summary}

Combining Theorem~\ref{thm:main}, Corollary~\ref{cor:hidden},
Proposition~\ref{prop:seven} and Theorems~\ref{thm:0000},
\ref{thm:0010}, \ref{thm:1111} and~\ref{thm:irreducible}, we obtain the
lattice of ideals of \(A(\alpha,\beta,\gamma,\psi)\) for all parameter
values.

\begin{theorem}\label{thm:summary}
	Let \(\F\) be a field of characteristic different from \(2\), and let
	\((\alpha,\beta,\gamma,\psi)\in\F^4\).
	\begin{enumerate}
		\item[\textup{(i)}] If one of \(\alpha,\beta,\gamma\) lies outside
		\(\{0,1\}\), then, after a permutation of the generators and an extension
		of scalars as in Remark~\ref{rem:splitting}, the ideals of \(A\) are
		described by Theorem~\ref{thm:main}, and by Proposition~\ref{rem:descent}
		over \(\F\) itself.
		\item[\textup{(ii)}] If \(\alpha,\beta,\gamma\in\{0,1\}\), then \(A\) is
		simple unless, up to a permutation of the generators,
		\((\alpha,\beta,\gamma,\psi)\) is one of the seven quadruples in
		Table~\ref{tab:summary}, and in these cases its ideals are as described in
		the results listed there, over \(\F\) itself.
	\end{enumerate}
\end{theorem}

\begin{table}[ht]
	\centering
	\renewcommand{\arraystretch}{1.3}
	\begin{tabular}{ccccc}
		\hline
		\((\alpha,\beta,\gamma,\psi)\) & \(\dim A^\perp\) &
		ideals & number over \(\mathbb F_q\) & reference\\
		\hline
		\((0,1,1,0)\) & 3 & \(0\subset A^\perp\subset A\) & 3
		& Theorem~\ref{thm:irreducible}\\
		\((1,1,1,-1)\) & 3 & \(0\subset A^\perp\subset A\) & 3
		& Theorem~\ref{thm:irreducible}\\
		\((0,0,0,-\frac12)\) & 5 & \(6\) ideals & 6
		& Corollary~\ref{cor:hidden}(a)\\
		\((0,1,1,\frac12)\) & 5 & \(6\) ideals & 6
		& Corollary~\ref{cor:hidden}(a)\\
		\((0,0,0,0)\) & 6 & three \(\mathbb P^1\)-families
		& \(3q+25\) & Theorem~\ref{thm:0000}\\
		\((0,0,1,0)\) & 7 & \(\mathbb P^1\)-families
		& \(7q+22\) & Theorem~\ref{thm:0010}\\
		\((1,1,1,1)\) & 8 & \(\mathbb P^1\)- and \(\mathbb P^2\)-families
		& \(2q^2+6q+12\) & Theorem~\ref{thm:1111}\\
		\hline
	\end{tabular}
	\caption{The non-simple algebras whose generating triple is not toric. The fourth column gives the total number of ideals,
		including \(0\) and \(A\), over a field with \(q\) elements.}
	\label{tab:summary}
\end{table}

\begin{remark}\label{rem:scheme}
	Regard the Gram matrix \(G\) of \(A(\alpha,\beta,\gamma,\psi)\) as a
	symmetric matrix over \(\F[\alpha,\beta,\gamma,\psi]\), so that
	\(\det G=\frac1{1024}\Sigma^3\Theta^6\)
	(Proposition~\ref{prop:simplicity}). Both \(\Sigma\) and \(\Theta\) are
	irreducible. For \(f\in\{\Sigma,\Theta\}\), the local ring at the generic
	point of \(V(f)\) is a discrete valuation ring, and the Smith normal form
	of \(G\) over it shows that the order of vanishing of \(\det G\) along
	\(V(f)\) is at least the corank of \(G\) at the generic point of \(V(f)\).
	By Theorem~\ref{thm:main}, this corank is \(3\) along \(V(\Sigma)\)
	(case~(S1)) and \(5\) along \(V(\Theta)\) (case~(S3)), while the orders of
	vanishing are \(3\) and \(6\). Thus the degeneration along \(V(\Sigma)\)
	is as small as possible, whereas along \(V(\Theta)\) the determinant has
	one unit of excess multiplicity.
	
	Moreover, by Theorem~\ref{thm:main} and Proposition~\ref{prop:seven}, the
	corank of \(G\), that is, \(\dim A^\perp\), takes only the values
	\(0,3,5,6,7,8\). Writing \(I_t(G)\) for the ideal of \(t\times t\) minors of
	\(G\), we have \(\dim A^\perp\geq k\) if and only if all elements of
	\(I_{10-k}(G)\) vanish. Since the coranks \(1\) and \(2\) never occur, the
	zero sets of \(I_9(G)\), \(I_8(G)\) and \(I_7(G)\) coincide. We do not
	pursue the scheme structure of these loci here; see the questions
	below.
\end{remark}

\subsection{Blocks}\label{subsec:blocks}

Recall that the block \(I_x\) of \(x\in X\) is the ideal generated by
\(x\) (Definition~\ref{def:axial-radical}). Every ideal of \(A\) is
invariant under the Miyamoto involutions \(\tau_x\), \(x\in X\) (proof
of Proposition~\ref{lem:ideal-criterion}), so \(g(I_x)=I_x\) for every
\(g\) in the Miyamoto group \(G=\langle\tau_x\mid x\in X\rangle\), and
hence \(I_{g(x)}=g(I_x)=I_x\). Since every axis of the closure \([X]\) is
of the form \(g(x)\) with \(g\in G\) and \(x\in X\) (again by the proof of
Proposition~\ref{lem:ideal-criterion}), the axes of \([\{a,b,c\}]\) have at
most three distinct blocks, namely \(I_a\), \(I_b\) and \(I_c\).

\begin{lemma}\label{lem:blocks-summands}
	Let \(A\) be a primitive axial algebra of Jordan type \(\frac12\)
	generated by a set \(X\) of axes, with normalized Frobenius form. Then
	\(\bar A:=A/A^\perp\) is a direct sum of simple algebras, and for every
	\(x\in X\) the image of \(I_x\) in \(\bar A\) is the simple summand
	containing the image \(\bar x\) of \(x\). In particular, the distinct
	subspaces \(I_x+A^\perp\), \(x\in X\), are the preimages of the simple
	summands of \(\bar A\), and \(I_x\supseteq A^\perp\) if and only if
	\(I_x\) is such a preimage.
\end{lemma}

\begin{proof}
	By \cite[Theorem~1.1]{mamontov2026radicals},
	\(R(A)\subseteq J(A)\subseteq A^\perp\), where \(J(A)\) is the
	intersection of the maximal ideals of \(A\). Since \(R(A)=A^\perp\)
	(Lemma~\ref{lem:R-equals-perp}), we get \(J(A)=A^\perp\), and hence
	\(J(\bar A)=0\). The algebra \(\bar A\) is generated by the images
	\(\bar x\), \(x\in X\), which are nonzero because \((x,x)=1\); they are
	axes of Jordan type \(\frac12\), and they are primitive, since
	\(\bar A_1(\bar x)\) is the image of \(A_1(x)=\F x\) (see the proof of
	Lemma~\ref{lem:Fn}). The image of \(I_x\) is an ideal of \(\bar A\)
	containing \(\bar x\), and the preimage of any ideal of \(\bar A\)
	containing \(\bar x\) is an ideal of \(A\) containing \(x\); hence the
	image of \(I_x\) is the block of \(\bar x\) in \(\bar A\). By
	\cite[Proposition~8.2]{mamontov2026radicals}, the blocks of \(\bar A\) are
	simple and \(\bar A\) is their direct sum. This proves the first claim,
	and the remaining claims follow, since the preimage of the image of
	\(I_x\) is \(I_x+A^\perp\).
\end{proof}

\begin{proposition}\label{prop:blocks}
	Let \(A=A(\alpha,\beta,\gamma,\psi)\) over a field of characteristic
	different from \(2\). Up to a permutation of the generators, the blocks
	of \(A\) are as follows.
	\begin{enumerate}
		\item[\textup{(i)}] If \(\alpha\notin\{0,1\}\) and
		\(\beta=\gamma=\psi=0\), that is, in case \textup{(S2)} of
		Theorem~\ref{thm:main}, then \(I_a=I_b=J\), of dimension \(8\), and
		\(I_c=W\), of dimension \(6\). Both contain \(A^\perp\), and
		\(J/A^\perp\cong B\) and \(W/A^\perp\cong\F\) are the two simple
		summands of \(A/A^\perp\cong B\oplus\F\).
		\item[\textup{(ii)}] If \((\alpha,\beta,\gamma,\psi)=(0,0,1,0)\), then
		\(I_a=I_c=A^\perp+\F a\), of dimension \(8\), which contains
		\(A^\perp\), and \(I_b=\F b\oplus\F v\oplus E\oplus H\), of dimension
		\(6\), with \(\dim(I_b\cap A^\perp)=5<7=\dim A^\perp\).
		\item[\textup{(iii)}] If \((\alpha,\beta,\gamma,\psi)=(0,0,0,0)\), then
		\(I_x=\langle x,xy,xz\rangle+\mathcal U\) for \(\{x,y,z\}=\{a,b,c\}\),
		of dimension \(6\). Each \(I_x\cap A^\perp\) is a hyperplane of
		\(A^\perp\), so no block contains \(A^\perp\); moreover
		\(I_x\cap I_y=\F xy+\mathcal U\) and \(I_a\cap I_b\cap I_c=\mathcal U\).
		\item[\textup{(iv)}] In all other cases, \(I_a=I_b=I_c=A\).
	\end{enumerate}
	In every case, two blocks are either equal or incomparable, and the
	number of distinct blocks equals the number of simple summands of
	\(A/A^\perp\).
\end{proposition}

\begin{proof}
	(iv) In all other cases, every proper ideal of \(A\) is contained in
	\(A^\perp\): by Theorem~\ref{thm:main} and Proposition~\ref{rem:descent}
	in cases \textup{(S0)}, \textup{(S1)}, \textup{(S3)} and \textup{(S4)},
	by Corollary~\ref{cor:hidden} and Theorem~\ref{thm:irreducible} for the
	four algebras of Section~\ref{sec:hidden}, and by
	Corollary~\ref{cor:connected} for \((1,1,1,1)\). Since \((x,x)=1\), no
	axis lies in \(A^\perp\), so \(I_x=A\).
	
	(i) This is the proof of Corollary~\ref{cor:blocks}, together with
	\(A^\perp=D_1\oplus U\) and the quotients \(W/A^\perp\) and
	\(J/A^\perp\) computed in Section~\ref{subsec:comparison}.
	
	(ii) This is Theorem~\ref{thm:0010}(b), with
	\(I_b\cap A^\perp=\F v\oplus E\oplus H\).
	
	(iii) This is Lemma~\ref{lem:0000-outside}, with
	\(I_x\cap A^\perp=\langle xy,xz\rangle+\mathcal U\); the intersections
	follow from the displayed bases.
	
	For the last statement, the number of simple summands of \(A/A^\perp\)
	is \(2\) in (i), since \(A/A^\perp\cong B\oplus\F\); it is \(2\) and
	\(3\) in (ii) and (iii), since \(A/A^\perp\cong\F^2\) and \(\F^3\)
	(Proposition~\ref{prop:no-toric}); and in (iv), \(A/A^\perp\) is simple
	by Lemma~\ref{lem:blocks-summands}, since \(I_a=A\).\footnote{The blocks
		in all cases are computed directly in
		\url{https://github.com/karwanabdalla-math/3-generated-axial-algebras-ideals/blob/main/check_blocks.g}.}
\end{proof}

\begin{remark}\label{rem:blocks}
	\begin{enumerate}
		\item By Proposition~\ref{prop:blocks}, a block fails to contain
		\(A^\perp\) only for \((0,0,0,0)\) and for the block \(I_b\) of
		\((0,0,1,0)\), that is, only for algebras with
		\(A/A^\perp\cong\F^n\), \(n\geq2\). In both cases the
		block in question belongs to an axis \(x\) orthogonal to the other
		two, with \(\psi=0\). This also happens for \(c\) in case
		\textup{(S2)}, but there \(\dim A^\perp=5\) and the \(6\)-dimensional
		block \(I_c=W\) contains \(A^\perp\). These blocks are the source
		of the ideals of Section~\ref{sec:no-toric} that are not comparable
		with \(A^\perp\).
		\item Mamontov, Shpectorov and Zhelyabin ask whether the domination
		relation between blocks can be non-symmetric
		\cite[Question~9.3]{mamontov2026radicals}. By
		Proposition~\ref{prop:blocks}, it is symmetric for every
		\(3\)-generated primitive axial algebra
		\(A(\alpha,\beta,\gamma,\psi)\) of Jordan type \(\frac12\).
	\end{enumerate}
\end{remark}

\subsection{Three-generated algebras with given parameters}
\label{subsec:algebras}

A \emph{marked} \(3\)-generated algebra is a primitive axial algebra
\(\bar A\) of Jordan type \(\frac12\) together with an ordered generating
triple \((a',b',c')\) of primitive axes; two marked algebras are
isomorphic if some algebra isomorphism maps one triple to the other. Its
\emph{parameters} are \((a',b')\), \((b',c')\), \((a',c')\) and
\((a',b'c')\), for the normalized Frobenius form of \(\bar A\).

\begin{corollary}\label{cor:algebras}
	Let \((\alpha,\beta,\gamma,\psi)\in\F^4\) and
	\(A=A(\alpha,\beta,\gamma,\psi)\). Then \(I\mapsto(A/I,(a+I,b+I,c+I))\)
	is a bijection from the set of ideals of \(A\) contained in
	\(A^\perp\) onto the set of isomorphism classes of marked
	\(3\)-generated primitive axial algebras of Jordan type \(\frac12\) with
	parameters \((\alpha,\beta,\gamma,\psi)\).
\end{corollary}

\begin{proof}
	Let \(I\subseteq A^\perp\) be an ideal and \(\bar A=A/I\). Since \(I\) is
	invariant under each \(\ad_x\), \(x\in\{a,b,c\}\), the operator
	\(\ad_{x+I}\) is semisimple, its eigenspaces are the images of those of
	\(\ad_x\), and so \(x+I\) is an axis of Jordan type \(\frac12\) with
	\(\bar A_1(x+I)\) the image of \(\F x\). Moreover \(x\notin I\), since
	\((x,x)=1\) and \(I\subseteq A^\perp\); hence \(x+I\) is a primitive
	axis, and these three axes generate \(\bar A\). The form of \(A\)
	vanishes on \(I\), so it induces a Frobenius form on \(\bar A\) with
	\((x+I,x+I)=1\); by the uniqueness in
	Proposition~\ref{prop:frobenius-basic}, this is the normalized form of
	\(\bar A\), and the parameters are \((\alpha,\beta,\gamma,\psi)\).
	
	Conversely, let \((\bar A,(a',b',c'))\) be a marked algebra with these
	parameters. By \cite[Theorem~1 and Propositions~5 and~6]{gorshkov2020primitive},
	there is a surjective homomorphism \(\pi\colon A\to\bar A\) with
	\(\pi(a)=a'\), \(\pi(b)=b'\) and \(\pi(c)=c'\). Its kernel contains none
	of \(a,b,c\), since axes are nonzero, so
	\(\ker\pi\subseteq R(A)=A^\perp\) (Lemma~\ref{lem:R-equals-perp}), and
	\(\bar A\cong A/\ker\pi\) as marked algebras. Finally, if
	\(A/I\cong A/I'\) as marked algebras, then composing with the
	projections gives two homomorphisms \(A\to A/I'\) that agree on
	\(a,b,c\), hence are equal; comparing kernels gives \(I=I'\).
\end{proof}

\begin{remark}\label{rem:algebras}
	\begin{enumerate}
		\item By Corollary~\ref{cor:algebras}, the number of marked algebras
		with given parameters is the number of ideals contained in
		\(A^\perp\).Over \(\F_q\), by Theorem~\ref{thm:main}, Corollary~\ref{cor:hidden},
		Proposition~\ref{rem:descent} and Theorems~\ref{thm:0000},
		\ref{thm:0010}, \ref{thm:1111} and \ref{thm:irreducible}, the numbers
		of marked algebras are given in Table~\ref{tab:marked-algebras}.
		
		\begin{center}
			\captionof{table}{The number of isomorphism classes
				of marked algebras over $\mathbb{F}_q$ with given
				parameters.}
			\label{tab:marked-algebras}
			\begin{tabular}{lc}
				\hline
				Case or parameters & Number of marked algebras \\
				\hline
				(S0) & $1$ \\
				(S1) & $2$ \\
				(S2) & $q+4$ \\
				(S3), $\psi^2-\alpha\beta\gamma$ a square & $5$ \\
				(S3), $\psi^2-\alpha\beta\gamma$ a non-square & $3$ \\
				(S4) & $8$ \\
				$(0,1,1,0)$ and $(1,1,1,-1)$ & $2$ \\
				$(0,0,0,-\tfrac12)$ and $(0,1,1,\tfrac12)$ & $5$ \\
				$(0,0,0,0)$ & $3q+15$ \\
				$(0,0,1,0)$ & $7q+17$ \\
				$(1,1,1,1)$ & $2q^2+6q+11$ \\
				\hline
			\end{tabular}
		\end{center}
		 Over an infinite field there are infinitely many in
		case \textup{(S2)} and for these three algebras, whereas the
		results of \cite{bildanov2025three} describe one of them, the
		semisimple quotient \(A/A^\perp\).
		\item Distinct ideals may give isomorphic algebras once the marking is
		forgotten. For example, for \((0,0,0,-\frac12)\) and
		\((0,1,1,\frac12)\) the transposition \((a\ b)\) is an automorphism of
		\(A\) interchanging \(I_1\) and \(I_2\) (Corollary~\ref{cor:hidden}),
		so \(A/I_1\cong A/I_2\) as algebras. Classifying the algebras up to
		isomorphism, without the marking, is Question~4 below.
	\end{enumerate}
\end{remark}

We conclude with some questions suggested by this work.
\begin{enumerate}
	\item Does every toric line of \(A\) lie in a generating triple, that is,
	for every toric line \(L\), is there an axis \(z\) with
	\(\langle\!\langle L,z\rangle\!\rangle=A\)? By
	Corollary~\ref{cor:characterisation}, every non-simple \(A\) with a toric
	line has one in a generating triple, and by
	Remark~\ref{rem:toric-generating} the answer is yes for every line
	\(\langle\!\langle d_\xi,d_\eta\rangle\!\rangle\) inside a toric line of a
	generating triple. An affirmative answer would make ``\(A\) has a toric
	line'' exactly the dichotomy between Sections~\ref{sec:module}--\ref{sec:hidden}
	and Section~\ref{sec:no-toric}, by principle rather than by enumeration.
	\item For \((1,1,1,1)\), the numbers of ideals of each dimension are
	symmetric (Theorem~\ref{thm:1111}). Is the lattice of ideals self-dual,
	and is there a natural reason for this?
	\item Describe the scheme structure of the degeneracy loci of the Gram
	matrix, that is, of the ideals \(I_t(G)\) of minors in
	Remark~\ref{rem:scheme}. In particular, how do \(I_9(G)\), \(I_8(G)\)
	and \(I_7(G)\) differ, and what is the meaning of the excess
	multiplicity along \(\Theta=0\)?
	\item Decide which of the algebras \(A/I\), \(I\subseteq A^\perp\), of
	Corollary~\ref{cor:algebras} are isomorphic once the generating triple
	is forgotten, also across different parameter values. Together with the
	simple algebras, this would classify all \(3\)-generated primitive axial
	algebras of Jordan type \(\frac12\) up to isomorphism. Which of the
	families of ideals are single orbits of \(\Aut(A)\)?
\end{enumerate}

\section*{Use of AI tools}
The authors used Claude (Anthropic) as an assistant during the
preparation of this paper, mainly for help with the presentation:
editing and drafting parts of the text, checking cross-references and
notation, and writing and checking the GAP files for the explicit
computations. All results and proofs were checked by the authors, who are
responsible for all the mathematical content of the paper.

\section*{Statements and Declarations}

\noindent\textbf{Funding.}
This work was carried out as part of Karwan Radha Abdalla's
PhD project at the University of Sulaimani, whose support
he gratefully acknowledges.

\medskip

\noindent\textbf{Competing interests.}
The authors declare that they have no competing interests.

\medskip

\noindent\textbf{Code availability.}
The GAP scripts used for the computational verification
of the results in this paper are publicly available at
\url{https://github.com/karwanabdalla-math/3-generated-axial-algebras-ideals}.

\end{document}